\documentclass[12pt,reqno]{amsart}
\usepackage[a4paper,margin=30mm]{geometry}
\usepackage{amsmath,amssymb,amsthm,mathtools}
\usepackage{amsfonts}
\usepackage{amsmath,amssymb}
\usepackage{latexsym,mathrsfs}
\usepackage[T1]{fontenc}
\usepackage{lmodern}
\usepackage{graphicx}
\usepackage{cite}
\usepackage[colorlinks=true,citecolor=blue,linkcolor=blue,urlcolor=blue]{hyperref}
\newtheorem{theorem}{Theorem}[section]
\newtheorem{proposition}[theorem]{Proposition}
\newtheorem{lemma}[theorem]{Lemma}
\newtheorem{corollary}[theorem]{Corollary}
\theoremstyle{definition}
\newtheorem{example}[theorem]{Example}

\numberwithin{equation}{section}
\newcommand{\dimA}{\dim_{\mathrm A}}
\newcommand{\dimqA}{\dim_{\mathrm{qA}}}
\newcommand{\dimH}{\dim_{\mathrm H}}
\newcommand{\dimB}{\dim_{\mathrm B}}
\newcommand{\spec}{\dim_{\mathrm A}^{\theta}}
\newcommand{\osc}{\operatorname{osc}}
\newcommand{\Lip}{\operatorname{Lip}}
\newcommand{\dist}{\operatorname{dist}}
\newcommand{\RP}{\mathbb {RP}^{1}}

\title{Assouad spectra and slices of Weierstrass and Takagi graphs}

\author{Bilel Selmi}
 \address{Analysis, Probability and Fractals Laboratory LR18ES17, Department of Mathematics, Faculty of Sciences of Monastir, University of Monastir, Monastir,  5000, Tunisia}
 \email{bilel.selmi@fsm.rnu.tn}
 \author[Binyan Yu]{Binyan Yu$^{*}$}
 \address{School of Mathematics and Statistics, Nanjing University of Science and Technology, Nanjing, 210094, China}
 \email{yubinyan@njust.edu.cn}
 \thanks{$^{*}$Corresponding author: Binyan Yu.}
\begin{document}

\begin{abstract}
Let $\Gamma$ be the graph of a Weierstrass or Takagi function $f$
on $[0,1]$, with integer base $b\ge2$ and amplitude $b^{-1}<a<1$.
Write $\alpha=-\log_b a$ and let $D=2-\alpha$ and $A$ denote the
box and Assouad dimensions of $\Gamma$, respectively. We prove that
the ordinary and upper Assouad spectra satisfy
\[
 \dim_{\mathrm A}^{\theta}\Gamma
 =\overline{\dim}_{\mathrm A}^{\theta}\Gamma
 =\begin{cases}
 D+\dfrac{\theta(1-\alpha)}{\alpha(1-\theta)}(A-D),
 &0<\theta<\alpha,\\[4pt]
 A,&\alpha\le\theta<1.
 \end{cases}
\]
In particular, the quasi-Assouad dimension equals $A$.
The same formulae hold for
series with a $1$-periodic Lipschitz generator satisfying a
positive-difference condition.

We characterise $A$ via level sets and finite cell counts. For each
Lipschitz $g$, the level sets of $G=f+g$ have Assouad
dimension $A-1$ and Hausdorff dimension at most $D-1$ for a residual
set of heights in the interior of $G([0,1])$. In several ranges
where $A=D$, the graph of $G$ has positive finite $D$-dimensional
Hausdorff measure, and $\mathscr H^{1-\alpha}(G^{-1}(y))$ is
comparable to the occupation density of $G$ at $y$.

For Weierstrass graphs, $A=D$ for fixed $a$ and sufficiently large
$b$, or fixed $b$ and $a$ sufficiently close to $1$. For Takagi
graphs, $A$ equals one plus the maximum Hausdorff dimension of a
line slice for every integer base. We prove $A=D$ for $a\ge8/9$,
and for $a\ge6/7$ when $b\ge3$. If $b=2^hB$ with $B$ odd and $h\ge2$,
equality also holds on a dense $G_\delta$ subset of $[2^{1-h},1)$.
For each even $b\ge6$, we construct an explicit $a$ with $A>D$.
\end{abstract}
\maketitle

\enlargethispage{2pt}
\tableofcontents

\section{Introduction}
For an integer $b\ge2$ and $a\in(b^{-1},1)$, let
\[
 W_{a,b}(x)=\sum_{n=0}^{\infty}a^n\cos(2\pi b^n x)
 \quad\text{and}\quad T_{a,b}(x)=\sum_{n=0}^{\infty}a^n\dist(b^n x,\mathbb Z).
\]
Both functions are continuous and $1$-periodic. Let $\Gamma_W$ and
$\Gamma_T$ denote their graphs over $[0,1]$, and set
$\alpha=-\log_b a\in(0,1)$ and $D=2-\alpha$. Both graphs have the box
dimension $D$~\cite[Section~17.11]{Fraser}. This determines the
growth exponent of the covering number of the whole graph but leaves
open how the covering numbers vary from one neighbourhood to another.
Fraser~\cite[Question~17.11.1]{Fraser} asked for the Assouad
dimensions, quasi-Assouad dimensions and ordinary Assouad spectra
of these graphs.
For each integer $b\ge2$, Bara\'nski, B\'ar\'any and
Romanowska~\cite{BBR} proved that $\dimH\Gamma_W=D$ for all
$a$ sufficiently close to $1$. Shen~\cite{Shen} established
this equality throughout $b^{-1}<a<1$. Thus, for this family, determining when
$\dimA\Gamma_W=D$ amounts to asking when the Hausdorff and
Assouad dimensions coincide.

When $b>2$ is an integer and $ab$ is a root of a Littlewood polynomial, Yu~\cite[Theorem~1.1 and Remark~1.2]{Yu} obtained lower bounds for the Assouad dimension of $\Gamma_T$ and its Assouad spectrum at one value of $\theta$. For some pairs $(a,b)$, these bounds exceed $D$. For $b=2$, Anttila, B\'ar\'any and K\"aenm\"aki \cite[Theorems~1.1 and 5.1]{ABK}
expressed \(\dimA\Gamma_T\) in terms of the maximum Hausdorff dimension of a line
slice and proved that \(\dimA\Gamma_T\) is strictly less than \(2\). Their general self-affine theorem uses the weak bounded neighborhood condition, which allows graph pieces to meet \cite[Theorem~4.1]{ABK}. 
Chrontsios-Garitsis \cite[Theorems~1.1--1.3]{CG} proved that the Assouad dimensions of both families of graphs are strictly less than $2$ throughout the range $b^{-1}<a<1$, using a positive-difference condition and uniform counts of intervals near a prescribed height. In the range $0<a\le b^{-1}$, Jiang~\cite[Corollary~1.3]{Jiang} proved that $\dimA\Gamma_T=1$.

For the graph of an $\alpha$-H\"older function, Chrontsios-Garitsis and Tyson \cite[Theorem~1.1]{CGT} proved the upper bound $(2-\alpha-\theta)/(1-\theta)$ for its upper Assouad spectrum when $0<\theta<\alpha$. Their sharpness construction modifies a graph and therefore does not determine the spectra of the original Weierstrass or Takagi graph. Moreover, Feng and Fraser~\cite[Theorem~2.3(ii)]{FF} showed that a
Baire-typical function in the little $\alpha$-H\"older space
has a graph whose ordinary Assouad spectrum attains this bound
for $0<\theta<\alpha$ and equals $2$ for $\alpha\le\theta<1$.

For spectrum parameters sufficiently close to $1$, Fraser and Rutar \cite[Theorem~D]{FR} obtained lower bounds for the spectra of dominated rectangular self-affine systems in terms of symbolic fibres. They proved equality under the asymptotically weak separation condition on the principal projection. Furthermore, Garc\'ia and Hare \cite[Theorem~6]{GH} gave lower bounds for the quasi-Assouad dimension using quantitative convergence of tangents.

At the level of the Assouad dimension itself, Yu et al.
\cite[Theorems~1.1--1.2]{YSLL2026} recently offered nontrivial lower bounds for the Assouad spectra and dimension of graphs of H\"older and count-H\"older
continuous functions in terms
of level sets, including Weierstrass-type functions and some self-affine functions like fractal interpolation functions. 

Our approach is to study a family of level sets obtained by
rescaling the graph. On each $b$-adic interval, the tail of the
series reproduces the original function after rescaling, and the
partial sum contributes a Lipschitz correction. The Lipschitz
constants are uniformly bounded, and the limiting corrections form
a compact family. Under the positive-difference condition, we show
that the maximum Hausdorff dimension of a level set of the limiting corrected
functions is $A-1$, where $A$ is the Assouad dimension of the graph.
We then obtain matching local covering bounds for both spectra.
The argument requires no estimate on the rate of convergence to a
weak tangent of Hausdorff dimension $A$.

\begin{theorem}\label{thm:original}
Let $b\ge2$ be an integer, $b^{-1}<a<1$, and let $\Gamma$ be either $\Gamma_W$ or $\Gamma_T$. Put $A=\dimA\Gamma$. Then $\dimqA\Gamma=A$, and for every $0<\theta<1$,
\begin{equation}\label{eq:spectrum-main}
 \dim_{\mathrm A}^{\theta}\Gamma
 =\overline{\dim}_{\mathrm A}^{\theta}\Gamma
 =\begin{cases}
 \displaystyle D+\frac{\theta(1-\alpha)}{\alpha(1-\theta)}(A-D),&0<\theta<\alpha,\\[5pt]
 A,&\alpha\le\theta<1.
 \end{cases}
\end{equation}
\end{theorem}

Since $A<2$ by \cite[Theorems~1.1 and 1.3]{CG}, the first branch of \eqref{eq:spectrum-main} is strictly below the general H\"older bound for $0<\theta<\alpha$. If $A=D$, both spectra are identically $D$.
If $A>D$, both spectra exceed $D$ throughout $(0,1)$,
increase strictly on $(0,\alpha)$ and equal $A$
on $[\alpha,1)$.

\begin{figure}[htbp]
\centering
\IfFileExists{figures/spectrum-comparison.pdf}{\includegraphics[width=\linewidth]{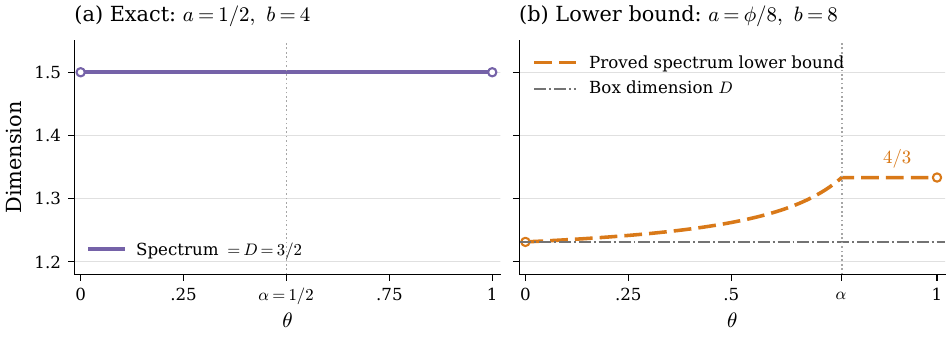}}{\fbox{\small Figure file unavailable in this review copy.}}
\caption{Takagi spectra in two parameter regimes. In (a), $a=1/2$ and $b=4$, so both spectra equal $D=3/2$ by Theorems~\ref{thm:original} and~\ref{thm:base-four-T}. In (b), $\phi=(1+\sqrt5)/2$, $a=\phi/8$ and $b=8$. The dashed curve shows the lower bound from Example~\ref{ex:golden}, obtained by replacing $A$ with $4/3$ in \eqref{eq:spectrum-main}. The exact spectrum for this pair remains undetermined here. The grey line is $D=1+\log_8\phi$. Dotted vertical lines mark $\theta=\alpha$, and open endpoints indicate that $\theta=0,1$ are excluded.}
\label{fig:spectrum-comparison}
\end{figure}

Figure~\ref{fig:spectrum-comparison} shows the exact Takagi spectrum
for one pair $(a,b)$ and a lower bound for another.

Our next result gives a slice formula for the Takagi graph.

\begin{theorem}\label{thm:slices}
For every integer $b\ge2$ and $b^{-1}<a<1$,
\begin{equation}\label{eq:slice-main}
 \dimA\Gamma_T
 =1+\max_{\ell}\dimH(\Gamma_T\cap\ell)
 =1+\max_{\ell}\dimA(\Gamma_T\cap\ell),
\end{equation}
where both maxima are over affine lines in $\mathbb R^2$.
\end{theorem}

For weakly dominated planar self-affine sets, Anttila and
Rutar~\cite{AR} relate the Assouad dimension of the set to that
of a projection and the maximal Hausdorff dimension of fibres of
weak tangents in a backward Furstenberg direction. In
\eqref{eq:slice-main}, both maxima are attained by slices of
the original Takagi graph.

For $b=2$, the formula~\eqref{eq:slice-main} follows
from~\cite[Theorems~1.1 and 5.1]{ABK}. Our proof applies
\cite[Theorem~4.1]{ABK} to the graph of $T_{a,b}$ over $[0,1/2]$
and works for every integer $b\ge2$, including odd bases.
For the Weierstrass graph, the level sets of the limiting corrected
functions correspond to intersections with Lipschitz curves.

Leclerc, Sabri and Sahlsten~\cite[Theorem~1.2(2)]{LSS} proved
Fourier decay for Weierstrass functions generated by a nonconstant
real analytic $1$-periodic function. Their estimate is uniform in
an additional integer Fourier mode. For each fixed amplitude and
generator, the decay exponent tends to infinity as $b\to\infty$.
For sufficiently large $b$, we use this estimate to bound the
occupation densities uniformly over all limiting corrections to
$W_{a,b}$.

\begin{theorem}\label{thm:large-W}
For every $a\in(0,1)$, there is an integer $B(a)>a^{-1}$ such that, for every integer $b\ge B(a)$,
\[
 \dimA\Gamma_W=\dimqA\Gamma_W=2+\log_ba.
\]
Both Assouad spectra are constant with this value on $0<\theta<1$.
\end{theorem}

We do not optimise $B(a)$ or give a numerical value for it.
Uniformity in the additional Fourier mode is crucial here.
A bound on the occupation density of $W_{a,b}$ alone would
not control the entire family of fibres in Theorem~\ref{thm:general}.

For each fixed integer base $b\ge2$, we also obtain the same dimension when $a$ is sufficiently close to $1$.

\begin{theorem}\label{thm:near-one-W}
For every integer $b\ge2$, there is an explicit constant $\alpha_b\in(0,1)$ such that, whenever $b^{-\alpha_b}\le a<1$,
\[
 \dimA\Gamma_W=\dimqA\Gamma_W=2+\log_ba.
\]
Both Assouad spectra are constant with this value. For $b=2$, one may take $\alpha_2=1/12000000$.
\end{theorem}

The constants \(\alpha_b\) are given explicitly in
Section~\ref{subsec:near-one} and have not been optimised. For the cosine generator, we verify the separation condition needed for the induction in \cite[proof of Lemma~2.4]{LSS}. We then prove a contraction estimate in frequency-dependent $C^1$ norms directly at the fixed base $b$, without the large-base hypothesis of \cite[Theorem~2.5]{LSS}.

The affine representation of $T_{a,b}$ over $[0,1/2]$ gives an
interval of amplitudes on which $A=D$ for every integer base $b\ge2$.

\begin{theorem}\label{thm:near-one-T}
For every integer $b\ge2$ and $8/9\le a<1$,
\[
 \dimA\Gamma_T=\dimqA\Gamma_T=2+\log_ba.
\]
Both Assouad spectra are constant with this value on $0<\theta<1$. If $b\ge3$, the same conclusions hold for $6/7\le a<1$.
\end{theorem}

The proof uses pairs of affine phases with close slopes and discrete averaging over the even and odd inverse branches of a folded interval map. For bases divisible by $4$, we also obtain the following exact dimensions.

\begin{theorem}\label{thm:base-four-T}
Let $B,h,p,r$ be positive integers with $B$ odd, $h\ge2$, $\gcd(p,r)=1$ and $r\le p<hr$. Put $b=2^hB$ and $a=2^{p/r-h}$. Then
\[
 \dimA\Gamma_T=\dimqA\Gamma_T=2+\log_ba.
\]
Both the ordinary and upper Assouad spectra are constant with this value on $0<\theta<1$.
\end{theorem}

We condition on all but a periodically selected family of independent binary digit coordinates in the base-$b$ expansion. A valuation on $\mathbb Q(2^{p/r}B)$ bounds the exact multiplicities of the resulting finite sums, and an algebraic norm extends this bound to intervals of exponentially small length. The resulting convolution system is not uniquely ergodic. In Section~\ref{sec:base-four}, we use Shmerkin's inverse theorem for the decay of $L^p$ norms under convolution~\cite[Theorem~2.1]{Shmerkin2019} and adapt his argument in \cite[Sections~4.3--5.2]{Shmerkin2019} to prove the required uniform convolution estimate.

For every even $b\ge6$, we next construct an amplitude $a$ for
which the Assouad dimension of $\Gamma_T$ exceeds its box dimension.

\begin{theorem}\label{thm:resonant-T}
For every even integer $b\ge6$, let $q_b$ be the unique root in $(1,(1+\sqrt5)/2)$ of
\[
 q^3+(b-1)q^2-(b-1)q-b=0,
\]
and set $a=q_b/b$. Then
\[
 \dimA\Gamma_T\ge1+\frac{\log(b/2)}{3\log b}
 >1+\frac{\log q_b}{\log b}=D.
\]
Consequently, $\dimqA\Gamma_T>D$ and both spectra are strictly greater than $D$ for every $0<\theta<1$.
\end{theorem}

The proof places a self-similar subset in a line slice. A related construction in Example~\ref{ex:rational-resonance} gives the same strict inequality for $a=(28s)^{-1}$ and $b=42s$, where $s\ge1$ is an integer, so $ab=3/2$. Both constructions give lower bounds for $\dimA\Gamma_T$. We do not determine its exact value for these parameters.

Our results answer two questions about Takagi graphs posed by
Chrontsios-Garitsis~\cite[Section~7]{CG}.
The first asks whether the line-slice formula of Anttila, B\'ar\'any
and K\"aenm\"aki~\cite{ABK} extends from the dyadic case to all
integer bases. Theorem~\ref{thm:slices} gives an affirmative answer,
including for odd bases. The second asks whether the Assouad dimension
of the Takagi graph strictly exceeds its upper box dimension for every
$ab>1$ in the above parameter range. Theorem~\ref{thm:near-one-T}
answers this question in the negative by giving intervals of amplitudes
on which the two dimensions coincide. Theorem~\ref{thm:base-four-T}
gives further parameters with equality, while
Theorem~\ref{thm:resonant-T} exhibits strict inequality at every even
base $b\ge6$ for a suitable choice of $a$.

The fibre formula maximises the Hausdorff dimension over both
corrections and heights. For the Assouad dimension of level sets,
we can fix the perturbation and vary only the height.
Let $f$ be the series generated by a
$1$-periodic Lipschitz function satisfying the positive-difference
condition, and put $A=\dimA\Gamma_f$. Fix a real-valued Lipschitz
function $g$ on $[0,1]$ and write $G=f+g$.
Proposition~\ref{prop:residual-levels} gives
\[
 \dimA\Gamma_f
 =1+\max_{y\in G([0,1])}\dimA G^{-1}(y).
\]
There is a dense $G_\delta$ set of heights $y$ in the interior
of $G([0,1])$ at which this maximum is attained and
$\dimH G^{-1}(y)\le 1-\alpha$. Thus, if $A>D$, then
\[
 \dimH G^{-1}(y)
 \le 1-\alpha
 < A-1
 =\dimA G^{-1}(y)
\]
for every $y$ in this set.

For $f=W_{a,b}$ in the ranges of Theorems~\ref{thm:large-W}
and~\ref{thm:near-one-W}, and for $f=T_{a,b}$ in the range of
Theorem~\ref{thm:near-one-T}, the Fourier decay estimates give
uniform bounds on occupation densities. In these cases,
Proposition~\ref{prop:critical-measures} yields
\[
 0<\mathscr H^D(\Gamma_G)<\infty
\quad \mathrm{and}\quad
 \mathscr H^{1-\alpha}(G^{-1}(y))
 \asymp p_g(y),
\]
where $p_g$ is the continuous density of the occupation
measure $G_*(\mathscr L^1|_{[0,1]})$.
The comparison constants are uniform over Lipschitz
perturbations with a prescribed Lipschitz bound.
Combining these two propositions, we obtain
\[
 \dimH G^{-1}(y)
 =\dimB G^{-1}(y)
 =\dimA G^{-1}(y)
 =1-\alpha
\]
whenever $p_g(y)>0$. The set of such heights is
relatively open and dense in $G([0,1])$.

The rest of this paper is organized as follows. Section~\ref{sec:dimensions} recalls the definitions and the basic
dimension inequalities. In Sections~\ref{sec:states}--\ref{sec:spectra}
we prove the general fibre and spectrum formulae and deduce
Theorem~\ref{thm:original}. Section~\ref{sec:concentration} relates
$A$ to finite cell counts, derives certified upper bounds for the
two original generators when $a$ is computable, and studies level
sets of fixed perturbations. Section~\ref{sec:large-W} treats the
Weierstrass graph. Sections~\ref{sec:affine}--\ref{sec:periodic-slices}
establish the Takagi slice formula and identify parameters for
which $A=D$ or $A>D$. Section~\ref{sec:near-one-T} also gives the
critical Hausdorff measure estimates for both families.
Finally, Section~\ref{sec:gap} concludes with a quantitative bound below $2$.

\section{Covering numbers and Assouad spectra}\label{sec:dimensions}

Let $E\subset\mathbb R^d$ be a nonempty bounded set. We write
$B(z,r)$ for the closed Euclidean ball with centre $z$ and radius
$r>0$, and $N_r(E)$ for the least number of such balls needed
to cover $E$. The lower and upper box dimensions
of $E$ are given by
\[
 \underline{\dim}_{\mathrm B}E
 =\liminf_{r\downarrow0}\frac{\log N_r(E)}{-\log r}
 \quad\text{and}\quad
 \overline{\dim}_{\mathrm B}E
 =\limsup_{r\downarrow0}\frac{\log N_r(E)}{-\log r}.
\]
When these values coincide, we denote their common value by $\dimB E$.
We write $\dimH E$ for the Hausdorff dimension of $E$ and refer to
Falconer~\cite{Falconer} for background on these dimensions.
By convention, we assign dimension zero to the empty set.

The Assouad dimension and its spectra describe how many balls of
radius $r$ are needed to cover the part of $E$ inside a ball of
radius $R$. They differ in the relation imposed on the two scales.
The \emph{Assouad dimension} $\dimA E$ is the infimum of all $s\ge0$
for which there exists a constant $C>0$ such that
\[
 N_r\bigl(E\cap B(z,R)\bigr)\le C\left(\frac{R}{r}\right)^s
\]
for every $z\in E$ and all $0<r<R<1$~\cite{Assouad1983,Fraser}.
Since $E$ is bounded, the restriction $R<1$ does not affect the
value of $\dimA E$. We will also use the invariance of the Hausdorff
and Assouad dimensions under bi-Lipschitz maps and their stability
under finite unions.

For $0<\theta<1$, the \emph{ordinary Assouad spectrum}
$\spec E$, introduced by Fraser and Yu~\cite{FY}, is defined by
taking the same infimum with $r=R^{1/\theta}$. The
\emph{upper Assouad spectrum} $\overline{\dim}_{\mathrm A}^{\theta}E$
allows all $0<r\le R^{1/\theta}$. In both definitions the estimate
must hold uniformly for $z\in E$ and $0<R<1$, with $C$ allowed to
depend on $\theta$. Chrontsios-Garitsis and Tyson~\cite{CGT}
call the upper spectrum the \emph{regularised Assouad spectrum}.

Following L\"u and Xi~\cite{LX}, let $h_E(\varepsilon)$ be the
infimum of the exponents $s\ge0$ for which the same estimate holds
uniformly for $z\in E$ and $0<r\le R^{1+\varepsilon}<1$, where
$\varepsilon>0$. Then
\[
 \overline{\dim}_{\mathrm A}^{\theta}E=h_E(\theta^{-1}-1)
 \quad\text{and}\quad
 \dimqA E=\lim_{\varepsilon\downarrow0}h_E(\varepsilon),
\]
where the second identity defines the \emph{quasi-Assouad dimension}.
The limit exists because $h_E$ is nonincreasing in $\varepsilon$
and bounded above by $\dimA E$.

For every $0<\theta<1$ we have
\begin{equation}\label{eq:comparison}
 \dimH E\le\overline{\dim}_{\mathrm B}E\le\spec E
 \le\overline{\dim}_{\mathrm A}^{\theta}E\le\dimqA E\le\dimA E.
\end{equation}
The inequalities from $\overline{\dim}_{\mathrm B}E$ to $\dimA E$ can be found in \cite{FHHTY}. In particular, the ordinary spectrum is
bounded above by the upper spectrum since the latter allows all
$0<r\le R^{1/\theta}$.

Additionally, Fraser et al.~\cite[Theorem~2.1 and Corollary~2.2]{FHHTY}
showed that the ordinary spectrum determines both the upper
spectrum and the quasi-Assouad dimension. More precisely,
\[
 \overline{\dim}_{\mathrm A}^{\theta}E
 =\sup_{0<\theta'\le\theta}\dim_{\mathrm A}^{\theta'}E
 \quad\text{and}\quad
 \lim_{\theta\uparrow1}\dim_{\mathrm A}^{\theta}E=\dimqA E.
\]
In particular, if the ordinary spectrum is nondecreasing, the
supremum is attained at $\theta'=\theta$ and the two spectra
coincide. This is the case for the graphs in~\eqref{eq:spectrum-main}.

\section{Periodic generators and Lipschitz corrections}\label{sec:states}

The Weierstrass and Takagi series share a rescaling property.
On a $b$-adic interval, the tail gives a rescaled copy of the
original function, while the initial terms contribute a Lipschitz
correction. We describe this decomposition for a general periodic
Lipschitz generator.

Let $b\ge2$ be an integer, $b^{-1}<a<1$, and let $\varphi:\mathbb R\to\mathbb R$ be $1$-periodic and Lipschitz. Throughout Sections~\ref{sec:states}--\ref{sec:spectra}, for $x\in\mathbb R$ and integers $m\ge1$, put
\[
 f(x)=\sum_{j=0}^{\infty}a^j\varphi(b^jx),\quad
 P_m(x)=\sum_{j=0}^{m-1}a^j\varphi(b^jx)\quad\text{and}\quad
 \kappa=\frac{\Lip(\varphi)}{ab-1}.
\]
Here $f$ is continuous and $1$-periodic since the series converges uniformly. Write $$\Gamma_f=\{(x,f(x)):0\le x\le1\}$$ and set $q=ab>1$, $\alpha=-\log_ba\in(0,1)$ and $D=2-\alpha$. Following \cite{CG}, we assume the \emph{positive-difference condition}: there are integers $m_0\ge1$ and $1\le k<b^{m_0}$, and a real number $t\in[0,1-kb^{-m_0}]$, such that, with $h=kb^{-m_0}$,
\begin{equation}\label{eq:PD}
 |P_{m_0}(t+h)-P_{m_0}(t)|>\kappa h.
\end{equation}

For trigonometric polynomial generators, Kaplan, Mallet-Paret
and Yorke~\cite{KMPY} obtained a dichotomy between $C^1$
regularity of $f$ and the box dimension $D$ of its graph.
For real analytic periodic generators, Ren and Shen~\cite{RS}
proved that either $f$ is real analytic or $\dimH\Gamma_f=D$.
In our Lipschitz setting, \eqref{eq:PD} yields
$\osc_I f\ge c|I|^\alpha$ with the same $c>0$ for every
closed interval $I\subset[0,1]$ of positive length
(see Lemma~\ref{lem:local-box}). This local bound is used at both
scales in the spectrum estimates.

For integers $n\ge1$ and $0\le j<b^n$, define $g_{n,j}:[0,1]\to\mathbb R$ by
\begin{equation}\label{eq:finite-state}
 g_{n,j}(u)=a^{-n}\left[P_n\left(\frac{j+u}{b^n}\right)-P_n\left(\frac j{b^n}\right)\right].
\end{equation}
Let $\Omega=\{0,\ldots,b-1\}^{\mathbb N}$, with its product topology. For $\omega=(\omega_i)_{i\ge1}\in\Omega$ and $l\ge1$, put $j_l(\omega)=\sum_{i=1}^l\omega_i b^{i-1}$, so that $\omega_1$ is the least significant digit. Define $g_\omega:[0,1]\to\mathbb R$ by
\begin{equation}\label{eq:infinite-state}
 g_\omega(u)=\sum_{l=1}^{\infty}a^{-l}
 \left[\varphi\left(\frac{j_l(\omega)+u}{b^l}\right)
       -\varphi\left(\frac{j_l(\omega)}{b^l}\right)\right].
\end{equation}
Each summand of \eqref{eq:infinite-state} vanishes at $u=0$ and has
Lipschitz constant at most $\Lip(\varphi)q^{-l}$. Hence, its supremum
norm is at most $\Lip(\varphi)q^{-l}$, and
\[
 \sum_{l=1}^{\infty}\Lip(\varphi)q^{-l}
 =\frac{\Lip(\varphi)}{q-1}=\kappa<\infty.
\]
The Weierstrass $M$-test gives uniform and absolute convergence
in~\eqref{eq:infinite-state}. Thus $g_\omega$ is continuous.
Summing the bounds on the Lipschitz constants yields
$\Lip(g_\omega)\le\kappa$.
By periodicity and a change of index, the sum of the first $n$ terms
in \eqref{eq:infinite-state} equals $g_{n,j_n(\omega)}$ for every
$n\ge1$. Indeed, for $1\le l\le n$ the integers $j_n(\omega)$ and
$j_l(\omega)$ agree modulo $b^l$ since
\[
 j_n(\omega)-j_l(\omega)
 =\sum_{i=l+1}^{n}\omega_i b^{i-1}
 =b^l\sum_{i=l+1}^{n}\omega_i b^{i-l-1}.
\]
Therefore,
\[
 \varphi\left(\frac{j_n(\omega)+u}{b^l}\right)
 =\varphi\left(\frac{j_l(\omega)+u}{b^l}\right)\quad\text{and}\quad
 \varphi\left(\frac{j_n(\omega)}{b^l}\right)
 =\varphi\left(\frac{j_l(\omega)}{b^l}\right),
\]
and the first $n$ terms of \eqref{eq:infinite-state} coincide with
$g_{n,j_n(\omega)}$.
For $\omega\in\Omega$ and $y\in\mathbb R$, define the compact fibre
\[
 E_{\omega,y}=\{u\in[0,1]:f(u)+g_\omega(u)=y\}.
\]

The proof of the following theorem is completed in Section~\ref{sec:spectra}.

\begin{theorem}\label{thm:general}
Under \eqref{eq:PD}, we have
\begin{equation}\label{eq:fibre-main}
 \dimA\Gamma_f=\dimqA\Gamma_f
 =1+\max_{\omega\in\Omega,\,y\in\mathbb R}\dimH E_{\omega,y},
\end{equation}
and both spectra of $\Gamma_f$ are given by \eqref{eq:spectrum-main},
with $\Gamma_f$ in place of $\Gamma$.
\end{theorem}

To use the fibres in~\eqref{eq:fibre-main} at finite scales, we
need to compare $g_\omega$ with the correction on a single
$b$-adic interval. The error bound below is of order $q^{-n}$,
which becomes $a^n q^{-n}=b^{-n}$ in the original graph coordinates.

\begin{lemma}\label{lem:states}
The family $\{g_\omega:\omega\in\Omega\}$ is compact in the uniform topology. Its members have Lipschitz constant at most $\kappa$, and for every $n\ge1$,
\begin{equation}\label{eq:state-tail}
 \|g_\omega-g_{n,j_n(\omega)}\|_\infty\le\kappa q^{-n}.
\end{equation}
Every uniform accumulation point of functions $g_{n_i,j_i}$ with $n_i\to\infty$ belongs to this family. For every $n\ge1$, $0\le j<b^n$ and $u\in[0,1]$, we have
\begin{equation}\label{eq:cell}
 f\left(\frac{j+u}{b^n}\right)
 =P_n\left(\frac{j}{b^n}\right)+a^n[f(u)+g_{n,j}(u)].
\end{equation}
\end{lemma}
\begin{proof}
Changing the index in \eqref{eq:finite-state} gives
\[
 g_{n,j}(u)=\sum_{l=1}^{n}a^{-l}
 \left[\varphi\left(\frac{j+u}{b^l}\right)-\varphi\left(\frac j{b^l}\right)\right].
\]
Since $\varphi$ is $1$-periodic, the $l$th summand depends on $j$ only
through $j\bmod b^l$; it vanishes at $u=0$ and has Lipschitz constant at
most $\Lip(\varphi)q^{-l}$. Consequently,
\[
 \Lip(g_{n,j})\le\kappa(1-q^{-n})\quad\text{and}\quad
 \sum_{l=n+1}^{\infty}\Lip(\varphi)q^{-l}=\kappa q^{-n}.
\]
If two digit sequences agree in their first $n$ digits, the corresponding functions differ uniformly by at most $2\kappa q^{-n}$. Thus $\omega\mapsto g_\omega$ is continuous on the compact space $\Omega$, so its image is compact.

Let $g_{n_i,j_i}$ converge uniformly to $g$, where $n_i\to\infty$. Choose $\omega^{(i)}\in\Omega$ with $j_{n_i}(\omega^{(i)})=j_i$. By \eqref{eq:state-tail},
\[
 \|g_{\omega^{(i)}}-g\|_\infty
 \le\kappa q^{-n_i}+\|g_{n_i,j_i}-g\|_\infty,
\]
where the right-hand side tends to \(0\) as \(i\to\infty\).
Thus \(g_{\omega^{(i)}}\to g\) uniformly. The family
\(\{g_\omega:\omega\in\Omega\}\) is compact and hence closed
in \(C([0,1])\), so \(g=g_\omega\) for some \(\omega\in\Omega\).

Finally, periodicity gives
\[
 \sum_{l=n}^{\infty}a^l\varphi\bigl(b^{l-n}(j+u)\bigr)=a^nf(u).
\]
Here we used that $j\in\mathbb Z$ and that $f$ is $1$-periodic, so
$f(j+u)=f(u)$.
Splitting the series for $f$ at $n$ and using \eqref{eq:finite-state} proves \eqref{eq:cell}.
\end{proof}

\begin{figure}[htbp]
\centering
\IfFileExists{figures/finite-corrections.pdf}{\includegraphics[width=\linewidth]{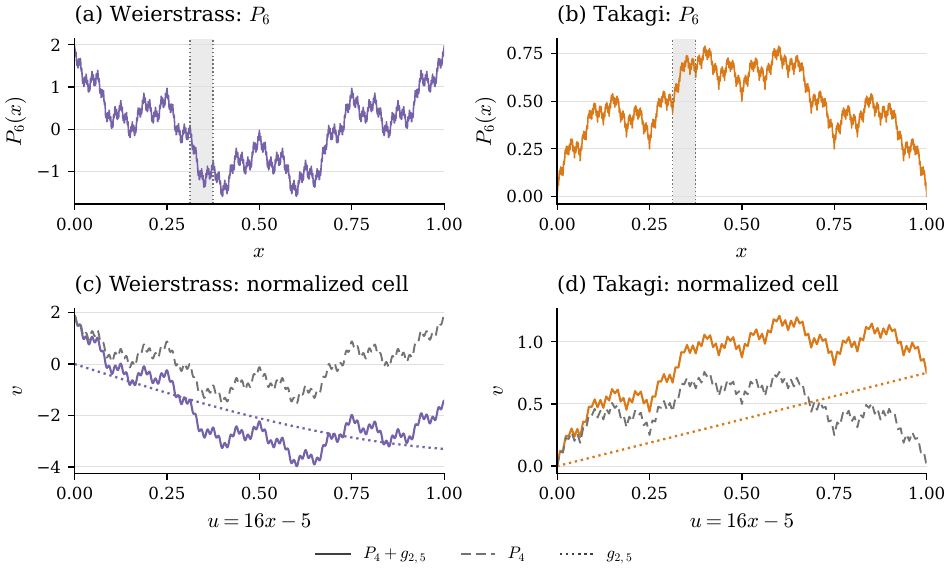}}{\fbox{\small Figure file unavailable in this review copy.}}
\caption{Finite partial sums for $a=1/2$ and $b=4$. The upper row shows $P_6$ for the cosine and tent generators. The shaded cell is $I_{2,5}=[5/16,6/16]$. In the lower row, $u=16x-5$ and $v=4(P_6(x)-P_2(5/16))$. The solid curve represents $v=P_4(u)+g_{2,5}(u)$. The dashed and dotted curves represent $P_4(u)$ and $g_{2,5}(u)$, respectively. For the tent generator, $g_{2,5}(u)=3u/4$.}
\label{fig:finite-corrections}
\end{figure}

Figure~\ref{fig:finite-corrections} shows finite partial sums and the correction on one cell for the two original generators.

\section{Oscillation and covering estimates}\label{sec:oscillation}

To estimate the spectra, we need covering bounds for graph pieces
over intervals of varying lengths. We obtain such bounds from
the oscillation of $f$, with constants independent of the location
and length of the interval.

For a real-valued function $v$ on a set $E$, write $\osc_Ev=\sup_{x,x'\in E}|v(x)-v(x')|$.

\begin{lemma}\label{lem:local-box}
There are constants $H,c,c_1,C_1>0$ such that, for $x,x'\in[0,1]$,
\[
 |f(x)-f(x')|\le H|x-x'|^\alpha.
\]
For every closed interval $I\subset[0,1]$ of positive length,
\begin{equation}\label{eq:oscillation}
 \osc_I f\ge c|I|^\alpha.
\end{equation}
If $J\subset[0,1]$ is a closed interval of length $h>0$ and $0<r\le h/20$, then
\begin{equation}\label{eq:local-box}
 c_1h r^{-D}\le N_r(\operatorname{graph}(f|_J))\le C_1h r^{-D}.
\end{equation}
In particular, $\dimB\Gamma_f=D>1$.
\end{lemma}
\begin{proof}
Set $M=\|\varphi\|_\infty$. For $0<d=|x-x'|\le1$, choose $m\ge0$ with $b^{-m}\le d<b^{-m+1}$. Splitting the series gives
\[
 |f(x)-f(x')|\le\Lip(\varphi)d\sum_{j=0}^{m-1}q^j
 +\frac{2M}{1-a}a^m\le Hd^\alpha.
\]
Here $a^m\le d^\alpha$ and $dq^m\le ba^m$.

For $t,h$ as in \eqref{eq:PD}, $b^jh\in\mathbb Z$ for $j\ge m_0$, so the corresponding tail differences cancel. Thus
\[
 \eta=|f(t+h)-f(t)|-\kappa h
 =|P_{m_0}(t+h)-P_{m_0}(t)|-\kappa h>0.
\]
For every $g$ with $\Lip(g)\le\kappa$,
\[
 \osc_{[0,1]}(f+g)\ge |f(t+h)-f(t)|-\kappa h=\eta.
\]
For a level-$m$ cell $J=[jb^{-m},(j+1)b^{-m}]$, it follows from \eqref{eq:cell} that
\[
 \osc_Jf=a^m\osc_{[0,1]}(f+g_{m,j})\ge\eta a^m.
\]
Given an interval $I$ of positive length, choose $m$ with $b^{-m}\le|I|/2<b^{-m+1}$. Since $|I|\ge2b^{-m}$, it contains a full level-$m$ cell. Hence,
\[
 \osc_If\ge\eta b^{-m\alpha}\ge\eta(2b)^{-\alpha}|I|^\alpha,
\]
which yields \eqref{eq:oscillation}.

For the upper bound in \eqref{eq:local-box}, partition $J$ into intervals $J_i$ of length at most $r$ with $1\le i\le N$ and $N\le h/r+1$. For each $i$, the H\"older bound gives
\[
 \operatorname{graph}(f|_{J_i})\subset
 J_i\times\left[\inf_{J_i}f,\sup_{J_i}f\right]\quad\text{and}\quad \osc_{J_i}f\le Hr^\alpha.
\]
Note that each rectangle can be covered by at most $Cr^{\alpha-1}$ radius-$r$ balls, so
\[
 N_r(\operatorname{graph}(f|_J))
 \le\sum_{i=1}^N N_r(\operatorname{graph}(f|_{J_i}))
 \le CNr^{\alpha-1}\le C_1hr^{-D}.
\]
For the lower bound, write $J=[u,u+h]$ and put $N'=\lfloor h/(4r)\rfloor\ge h/(8r)$. For $0\le i<N'$, let
\[
 I_i=[u+4ir,u+(4i+1)r]\subset J.
\]
These intervals have length $r$ and gaps of length $3r$, so a radius-$r$ ball meets at most one such strip. By \eqref{eq:oscillation}, in each strip the continuous graph has a vertical projection of length at least $cr^\alpha$. Therefore,
\[
 N_r(\operatorname{graph}(f|_J))\ge N'\frac{cr^\alpha}{2r}
 \ge\frac{c}{16}h r^{-D}.
\]
Taking $J=[0,1]$ gives the asserted box dimension.
\end{proof}

\section{A fibre of maximal Hausdorff dimension}\label{sec:tangent}

The use of magnified pieces of a set to study its dimension
goes back to Furstenberg's work on microsets~\cite{Furstenberg}.
Here we use a weak tangent of maximal Hausdorff dimension to
select a single correction $g_\omega$ and a single height $y$.

\begin{lemma}\label{lem:maximal-fibre}
There are $\omega\in\Omega$ and $y\in\mathbb R$ such that
$\dimH E_{\omega,y}\ge\dimA\Gamma_f-1$.
\end{lemma}
\begin{proof}
Let $A=\dimA\Gamma_f$. By \cite[Theorem~5.1.3]{Fraser}, there are $R_i>0$ with $\lim_{i\to\infty}R_i=0$, vectors $z_i\in\mathbb R^2$, and a compact set $K$ such that
\[
 K=\lim_{i\to\infty}\widetilde K_i,\quad
 \widetilde K_i=((\Gamma_f-z_i)R_i^{-1})\cap[0,1]^2\quad\text{and}\quad \dimH K=A,
\]
where the limit is in the Hausdorff metric.

For each $i$, choose $n_i$ with $b^{-n_i}\le R_i<b^{-n_i+1}$. For $0\le j<b^{n_i}$, put
\[
 J_{i,j}=[jb^{-n_i},(j+1)b^{-n_i}]\quad\text{and}\quad
 K_{i,j}=((\operatorname{graph}(f|_{J_{i,j}})-z_i)R_i^{-1})\cap[0,1]^2.
\]
The horizontal window has width \(R_i<bb^{-n_i}\), so at most \(b+2\)
of these compact sets are nonempty. Passing to a subsequence, we
may assume that exactly \(M\) pieces are nonempty for each \(i\).
Label them \(K_{i,j_{i,1}},\ldots,K_{i,j_{i,M}}\). Passing to a
further subsequence, we may assume that these pieces converge in the
Hausdorff metric to \(K_1,\ldots,K_M\), respectively. Since
$\widetilde K_i=\bigcup_{l=1}^M K_{i,j_{i,l}}$, we have
\[
 K=\bigcup_{l=1}^M K_l\quad\text{and}\quad A=\max_{1\le l\le M}\dimH K_l.
\]
Fix $l$ with $\dimH K_l=A$ and write $j_i=j_{i,l}$.

Write $z_i=((z_i)_x,(z_i)_y)$. Set $\lambda_i=R_i b^{n_i}$ and $c_i=b^{n_i}(z_i)_x-j_i$, and define
\[
 y_i=\frac{(z_i)_y-P_{n_i}(j_ib^{-n_i})}{a^{n_i}}.
\]
Since the cell meets the horizontal window, $-b\le c_i\le1$, and $1\le\lambda_i<b$. Every $(X_i,Y_i)\in K_{i,j_i}$ corresponds to $u_i=c_i+\lambda_iX_i\in[0,1]$. Then, \eqref{eq:cell} gives
\begin{equation}\label{eq:tangent-state}
 f(u_i)+g_{n_i,j_i}(u_i)=y_i+R_i a^{-n_i}Y_i.
\end{equation}
Choose one point in each nonempty $K_{i,j_i}$. Since $0\le Y_i\le1$, $\|g_{n_i,j_i}\|_\infty\le\kappa$ and $R_i a^{-n_i}\le bq^{-n_i}$, we obtain
\[
 |y_i|\le\|f\|_\infty+\kappa+bq^{-n_i}.
\]
By Lemma~\ref{lem:states}, a further subsequence satisfies
 $\lambda_i\to\lambda\in[1,b]$, $c_i\to c$, $y_i\to y$ and $g_{n_i,j_i}\to g_\omega$ uniformly for some $\omega\in\Omega$.

For every $(X,Y)\in K_l$, choose $(X_i,Y_i)\in K_{i,j_i}$ converging to $(X,Y)$. Then $u_i\to c+\lambda X\in[0,1]$ and $R_i a^{-n_i}Y_i\to0$. By uniform convergence of $g_{n_i,j_i}$ and continuity of $f$, letting $i\to\infty$ in \eqref{eq:tangent-state} yields
\[
 f(c+\lambda X)+g_\omega(c+\lambda X)=y.
\]
Consequently,
\[
 K_l\subset\lambda^{-1}(E_{\omega,y}-c)\times[0,1]\quad\text{and}\quad
 A=\dimH K_l\le1+\dimH E_{\omega,y}.
\]
For the product inequality, fix $v>\dimH(\lambda^{-1}(E_{\omega,y}-c))$, $\delta\in(0,1)$ and $\epsilon>0$. Cover the first factor by intervals of lengths $d_j\in(0,\delta/\sqrt2]$, $j\ge1$, such that $\sum_{j=1}^{\infty}d_j^v<\epsilon$. Each rectangle above such an interval is covered by at most
\(C/d_j\) squares of side \(d_j\). Since \(\sqrt2\,d_j\le\delta\),
these squares have diameter at most \(\delta\), and the total
\((v+1)\)-dimensional cost is at most
\[
\sum_{j=1}^{\infty}\frac{C}{d_j}(\sqrt2d_j)^{v+1}
\le C_v\sum_{j=1}^{\infty}d_j^v
<C_v\epsilon.
\]
Letting \(\delta,\epsilon\to0\) shows that
\(\lambda^{-1}(E_{\omega,y}-c)\times[0,1]\) has Hausdorff
dimension at most \(v+1\). Since \(\lambda>0\), the map
\(u\mapsto\lambda^{-1}(u-c)\) is bi-Lipschitz, so the first
factor has Hausdorff dimension \(\dimH E_{\omega,y}\).
Letting \(v\) decrease to this value proves the bound.
\end{proof}

\section{Bounds for the Assouad spectra}\label{sec:spectra}

In this section, we first show how a fibre of positive Hausdorff dimension gives
a lower bound for the ordinary spectrum. The two cases arise
from comparing the covering radius $R^{1/\theta}$ with the
horizontal scale $R^{1/\alpha}$ at which the oscillation of $f$
is comparable to $R$.

\begin{lemma}\label{lem:fibre-lower}
Let $d=\dimH E_{\omega,y}>0$ and $0<s<d$. Then
\[
 \dim_{\mathrm A}^{\theta}\Gamma_f\ge
 \frac{D-\theta(s+\alpha^{-1}(1-s))}{1-\theta}
\]
for every $0<\theta<\alpha$, and $\dim_{\mathrm A}^{\theta}\Gamma_f\ge1+s$ for every $\alpha\le\theta<1$.
\end{lemma}
\begin{proof}
Write $E=E_{\omega,y}$. Since
\[
 E\setminus\{0,1\}=\bigcup_{k=3}^{\infty}E\cap[k^{-1},1-k^{-1}],
\]
countable stability gives $\varepsilon>0$ such that $E'=E\cap[\varepsilon,1-\varepsilon]$ has dimension greater than $s$. Since \(\dimH E'>s\), the \(s\)-dimensional Hausdorff content of \(E'\),
namely
\[
\mathscr H^s_\infty(E')
=\inf\left\{\sum_{j=1}^{\infty}(\operatorname{diam}U_j)^s:
E'\subset\bigcup_{j=1}^{\infty}U_j\right\},
\]
is positive. Because \(E'\) is compact, a maximal \(\delta\)-separated set
\(\{u_i\}_{i=1}^N\) in \(E'\) is finite and satisfies
\[
 E'\subset\bigcup_{i=1}^N[u_i-\delta,u_i+\delta]\quad\text{and}\quad
 0<\mathscr H^s_\infty(E')\le N(2\delta)^s.
\]
Thus $N\ge c_s\delta^{-s}$ with $c_s>0$ independent of $\delta$.

Put $R_n=b^{-n}$ and $j_n=j_n(\omega)$. For $u\in[0,1]$, let
\[
 p_n(u)=\left((j_n+u)R_n,f((j_n+u)R_n)\right).
\]
Fix $u_0\in E'$ and put $z_n=p_n(u_0)\in\Gamma_f$. For $u,v\in E$, the equality $f(u)+g_\omega(u)=f(v)+g_\omega(v)$ and equations~\eqref{eq:state-tail} and \eqref{eq:cell} give
\[
 \left|f((j_n+u)R_n)-f((j_n+v)R_n)\right|
 =a^n\left|(g_{n,j_n}-g_\omega)(u)-(g_{n,j_n}-g_\omega)(v)\right|
 \le2\kappa R_n.
\]
Since their horizontal difference is at most $R_n$, we have
\begin{equation}\label{eq:cluster}
 |p_n(u)-p_n(v)|\le C_0R_n,
\end{equation}
where $C_0=\sqrt{1+4\kappa^2}$.

First, fix $0<\theta<\alpha$. Choose $m_n$ with $a^{m_n}\le R_n<a^{m_n-1}$ and put $h_n=b^{-m_n}$. Then
\[
 b^{-1}R_n^{1/\alpha}<h_n\le R_n^{1/\alpha}\quad\text{and}\quad
 \lim_{n\to\infty}\frac{h_n}{R_n}=0.
\]
Take a maximal \(4h_n/R_n\)-separated set \(\{u_i\}_{i=1}^{N_n}\)
in \(E'\) whose size satisfies $N_n\ge c_s4^{-s}(R_n/h_n)^s$. Let $J_{n,i}$ be the interval of length $h_n/2$ centred at $x_{n,i}=(j_n+u_i)R_n$. For large $n$, all these intervals lie in the level-$n$ cell, and gaps between them exceed $3h_n$. For $x\in J_{n,i}$, the H\"older bound gives
\[
 |(x,f(x))-p_n(u_i)|\le \frac{h_n}{4}+H\left(\frac{h_n}{4}\right)^\alpha\le(H+1)R_n
\]
for large \(n\). Together with \eqref{eq:cluster}, this yields
\[
 \bigcup_{i=1}^{N_n}\operatorname{graph}(f|_{J_{n,i}})
 \subset B(z_n,LR_n)
\]
for a fixed $L>C_0+H+3$. Set $\rho_n=LR_n$ and $r_n=\rho_n^{1/\theta}$. Since \(\theta<\alpha\), we have \(r_n/h_n\to0\), so \(r_n\le h_n/40\)
for large \(n\). The horizontal projection of a ball of radius
\(r_n\) meets at most one interval \(J_{n,i}\). We can therefore
sum the lower bounds from~\eqref{eq:local-box} over these intervals
to obtain
\begin{align*}
 N_{r_n}(\Gamma_f\cap B(z_n,\rho_n))
 &\ge\sum_{i=1}^{N_n}\frac{c_1}{2}\,h_nr_n^{-D}\\
 &\ge \frac{c_1c_s4^{-s}}{2}\,R_n^s h_n^{1-s}r_n^{-D}\\
 &\ge \frac{c_1c_s4^{-s}}{2}\,b^{-(1-s)}
 L^{-[s+(1-s)/\alpha]}
 \rho_n^{s+(1-s)/\alpha}r_n^{-D}\\
 &=\frac{c_1c_s4^{-s}}{2}\,b^{-(1-s)}
 L^{-[s+(1-s)/\alpha]}
 \left(\frac{\rho_n}{r_n}\right)^{[D-\theta\{s+(1-s)/\alpha\}]/(1-\theta)}.
\end{align*}
Since $\rho_n/r_n$ tends to infinity, this proves the bound for $0<\theta<\alpha$.

Now fix $\alpha\le\theta<1$, choose $L>C_0+3$, and put $\rho_n=LR_n$ and $r_n=\rho_n^{1/\theta}$. Take a maximal $4r_n/R_n$-separated set $\{u_i\}_{i=1}^{M_n}$ in $E'$, so $M_n\ge c_s4^{-s}(R_n/r_n)^s$. Let $I_{n,i}$ be the interval of length $r_n/2$ centred at $x_{n,i}=(j_n+u_i)R_n$. Since $r_n/R_n\to0$, these intervals lie inside the level-$n$ cell for large $n$ and have gaps exceeding $3r_n$. By \eqref{eq:oscillation},
 $\osc_{I_{n,i}}f\ge c_2r_n^\alpha$ where $c_2=c2^{-\alpha}$.
Set $H_n=\min\{R_n,c_2r_n^\alpha/2\}$ and define
\[
 S_{n,i}=\left\{(x,f(x)):x\in I_{n,i},\ |f(x)-f(x_{n,i})|\le H_n\right\}.
\]
Since \(f(x_{n,i})\in[\inf_{I_{n,i}}f,\sup_{I_{n,i}}f]\), we have
\[
 \max\left\{\sup_{I_{n,i}}f-f(x_{n,i}),\ 
 f(x_{n,i})-\inf_{I_{n,i}}f\right\}
 \ge\frac12\osc_{I_{n,i}}f\ge \frac12c_2r_n^\alpha\ge H_n.
\]
By continuity, the vertical projection of $S_{n,i}$ has length at least $H_n$. On this set, $|x-x_{n,i}|\le r_n/4$ and $|f(x)-f(x_{n,i})|\le R_n$. For large $n$, \eqref{eq:cluster} yields
\[
 S_{n,i}\subset\Gamma_f\cap B(p_n(u_i),2R_n)
 \subset\Gamma_f\cap B(z_n,\rho_n)\quad\text{and}\quad
 N_{r_n}(S_{n,i})\ge \frac{H_n}{2r_n}.
\]
The horizontal projection of a ball of radius \(r_n\) meets at most
one interval \(I_{n,i}\), so the ball meets at most one set \(S_{n,i}\). Since $\rho_n<1$ for large $n$ and $\alpha/\theta\le1$,
\[
 r_n^\alpha=\rho_n^{\alpha/\theta}\ge\rho_n
 \quad \mathrm{and} \quad H_n\ge\min\left\{1,\frac{c_2L}{2}\right\}R_n,
\]
which includes $\theta=\alpha$ where $r_n^\alpha=\rho_n$. Consequently,
\[
 N_{r_n}(\Gamma_f\cap B(z_n,\rho_n))
 \ge\sum_{i=1}^{M_n}\frac{H_n}{2r_n}
 \ge c_s4^{-s}L^{-(s+1)}\,\min\left\{\frac{1}{2},\frac{c_2L}{4}\right\}\left(\frac{\rho_n}{r_n}\right)^{1+s},
\]
proving the bound for $\alpha\le\theta<1$.
\end{proof}

For $\alpha\le\theta<1$, the upper bound $\dimA\Gamma_f$ in
\eqref{eq:comparison} suffices. For $0<\theta<\alpha$, we first
use the Assouad dimension to count the intervals of length
comparable to $R^{1/\alpha}$ whose graphs meet $B(z,R)$. We then
apply~\eqref{eq:local-box} on each interval at the finer scale $r$.

\begin{lemma}\label{lem:intrinsic-upper}
Let $A=\dimA\Gamma_f$. For every $0<\theta<\alpha$,
\[
 \overline{\dim}_{\mathrm A}^{\theta}\Gamma_f
 \le\frac{D-\theta(A-1+\alpha^{-1}(2-A))}{1-\theta}.
\]
\end{lemma}
\begin{proof}
Fix $t>A$ and $z\in\Gamma_f$. For sufficiently small $R>0$, choose $m$ with $a^m\le R<a^{m-1}$ and put $h=b^{-m}$. Let $\mathscr C$ be the level-$m$ cells in $[0,1]$ whose graphs meet $B(z,R)$, and set $M=\#\mathscr C$. For each $J\in\mathscr C$, the H\"older bound and \eqref{eq:oscillation} give
\[
 \operatorname{graph}(f|_J)\subset B(z,C_2R)\quad\text{and}\quad
 \osc_J f\ge ch^\alpha\ge caR
\]
with a fixed \(C_2>1+H\) where \(H\) is the H\"older constant of \(f\) from
Lemma~\ref{lem:local-box}. Choose a minimal cover \(B_1,\ldots,B_N\) of
\(\Gamma_f\cap B(z,C_2R)\) by radius-\(h\) balls, so that
\(N=N_h(\Gamma_f\cap B(z,C_2R))\). For each selected
\(J\in\mathscr C\), the vertical projection of
\(\operatorname{graph}(f|_J)\) has length at least \(caR\), while
each radius-\(h\) ball has vertical projection of length at most
\(2h\). Hence, at least \(caR/(2h)\) of the balls must meet
\(\operatorname{graph}(f|_J)\). On the other hand, the horizontal
projection of a radius-\(h\) ball has length \(2h\) and the cells
\(J\in\mathscr C\) form a grid of mesh \(h\), so such a ball
can meet \(J\times\mathbb R\) for at most four cells
\(J\in\mathscr C\). 
For small $R$, we have $h<C_2R<1$, and the definition of the Assouad dimension gives
a constant \(C_t>0\) such that
\[
 \begin{aligned}
 \frac{caMR}{2h}
 \le\sum_{J\in\mathscr C}\#\{1\le k\le N:B_k\cap\operatorname{graph}(f|_J)\ne\varnothing\}
 \le4N_h(\Gamma_f\cap B(z,C_2R))
 \le C_t\left(\frac{R}{h}\right)^t.
 \end{aligned}
\]
Thus $$M\le \frac{2C_t}{ca}\left(\frac{R}{h}\right)^{t-1}.$$
For $0<r\le h/20$, applying the upper bound
in~\eqref{eq:local-box} to each $J\in\mathscr C$ gives
\begin{equation}\label{eq:intrinsic-cover}
 \begin{aligned}
 N_r(\Gamma_f\cap B(z,R))
 &\le\sum_{J\in\mathscr C}N_r(\operatorname{graph}(f|_J))\\
 &\le \frac{2C_t}{ca}\left(\frac{R}{h}\right)^{t-1}C_1h r^{-D}\\
 &\le C'_t
 R^{t-1+(2-t)/\alpha}r^{-D},
 \end{aligned}
\end{equation}
where 
$C'_t=2C_1C_t\max\{1,b^{t-2}\}/ca$
and the last comparison uses \(b^{-1}R^{1/\alpha}<h\le R^{1/\alpha}\).

Fix $0<\theta<\alpha$. Every $r\le R^{1/\theta}$ satisfies $r\le h/20$ for sufficiently small $R$, uniformly in $r$. Write $u=\log R/\log r\in(0,\theta]$ and $c_t=t-1+(2-t)/\alpha$. Since $A\ge D$ by Lemma~\ref{lem:local-box} and \eqref{eq:comparison}, we have
\[
 R^{c_t}r^{-D}=\left(\frac{R}{r}\right)^{(D-c_tu)/(1-u)}\quad\text{and}\quad
 D-c_t=\frac{1-\alpha}{\alpha}(t-D)\ge0.
\]
Thus $(D-c_tu)/(1-u)$ is nondecreasing in $u$. Put $s_t=(D-\theta c_t)/(1-\theta)$. By \eqref{eq:intrinsic-cover}, there exists $R_0\in(0,1)$ such that, for every $z\in\Gamma_f$ and $0<r\le R^{1/\theta}$ with $0<R\le R_0$,
\[
 N_r(\Gamma_f\cap B(z,R))\le C'_t\left(\frac{R}{r}\right)^{s_t}.
\]
Choose a finite cover $\Gamma_f\subset\bigcup_{j=1}^{N_0}B(z_j,R_0)$ with $z_j\in\Gamma_f$. If $R_0<R<1$ and $r\le R_0^{1/\theta}$, then
\[
 N_r(\Gamma_f\cap B(z,R))\le\sum_{j=1}^{N_0}N_r(\Gamma_f\cap B(z_j,R_0))
 \le N_0C'_t\left(\frac{R_0}{r}\right)^{s_t}\le N_0C'_t\left(\frac{R}{r}\right)^{s_t}.
\]
If $R_0^{1/\theta}<r\le R^{1/\theta}$, then
$N_r(\Gamma_f\cap B(z,R))\le N_{R_0^{1/\theta}}(\Gamma_f)$.
The right-hand side is fixed and $(R/r)^{s_t}\ge1$, so the same
estimate holds after increasing the constant. Thus
$\overline{\dim}_{\mathrm A}^{\theta}\Gamma_f\le s_t$ for every
$t>A$. Letting $t\downarrow A$ proves the assertion.
\end{proof}

\begin{proof}[Proof of Theorem~\ref{thm:general}]
By Lemmas~\ref{lem:local-box} and \ref{lem:maximal-fibre}, we have $A\ge D>1$, and some fibre has Hausdorff dimension at least $A-1$. Conversely, fix a fibre of Hausdorff dimension $d>0$. For $0<s<d$ and any fixed $\alpha\le\theta<1$, it follows from Lemma~\ref{lem:fibre-lower} and \eqref{eq:comparison} that
\[
 1+s\le\dim_{\mathrm A}^{\theta}\Gamma_f\le A.
\]
Letting $s\to d$ yields $d\le A-1$. Zero-dimensional and empty fibres satisfy the same bound since
\(A-1>0\). Thus the maximum in \eqref{eq:fibre-main} is attained and equals $A-1$.

Apply Lemma~\ref{lem:fibre-lower} to a fibre attaining the maximum
and let $s\uparrow A-1$. For $0<\theta<\alpha$, the resulting
lower bound agrees with the upper bound in
Lemma~\ref{lem:intrinsic-upper}, giving
\[
 \dim_{\mathrm A}^{\theta}\Gamma_f
 =\overline{\dim}_{\mathrm A}^{\theta}\Gamma_f
 =\frac{D-\theta(A-1+\alpha^{-1}(2-A))}{1-\theta}
 =D+\frac{\theta(1-\alpha)}{\alpha(1-\theta)}(A-D).
\]
For \(\alpha\le\theta<1\), combining 
Lemma~\ref{lem:fibre-lower} and \eqref{eq:comparison} gives
\[
 A\le\dim_{\mathrm A}^{\theta}\Gamma_f
 \le\overline{\dim}_{\mathrm A}^{\theta}\Gamma_f
 \le\dimqA\Gamma_f
 \le\dimA\Gamma_f=A.
\]
Thus both spectra equal \(A\) on \([\alpha,1)\), and
\(\dimqA\Gamma_f=A\).
\end{proof}

\begin{proof}[Proof of Theorem~\ref{thm:original}]
We verify \eqref{eq:PD} for both generators. For $\varphi(x)=\dist(x,\mathbb Z)$, we have $\Lip(\varphi)=1$. Take $t=0$, $k=1$, and $h=b^{-m}$. For \(0\le j<m\), we have \(b^jh=b^{j-m}\in(0,1/2]\), so
 $\dist(b^jh,\mathbb Z)=b^{j-m}$.
Therefore,
\[
 P_m(h)-P_m(0)
 =h\sum_{j=0}^{m-1}q^j
 =h\frac{q^m-1}{q-1}>\kappa h
\]
whenever $q^m>2$. Such an $m$ exists since $q>1$.

For $\varphi(x)=\cos(2\pi x)$, we have $\Lip(\varphi)=2\pi$. With the same $t,k,h$, every term of $P_m(0)-P_m(h)$ is nonnegative, and its last term gives
\[
 P_m(0)-P_m(h)\ge a^{m-1}\left(1-\cos\frac{2\pi}{b}\right).
\]
Choose $m$ such that
\[
 q^m>\frac{2\pi a}{(q-1)(1-\cos\frac{2\pi}{b})}.
\]
The denominator is positive for every integer $b\ge2$, and $q>1$, so such an $m$ exists. For this choice,
\[
a^{m-1}\left(1-\cos\frac{2\pi}{b}\right)
 >\frac{2\pi}{q-1}b^{-m}=\kappa h.
\]
Thus \eqref{eq:PD} holds, and Theorem~\ref{thm:general} applies to both original functions.
\end{proof}

\section{Uniform concentration and finite counts}\label{sec:concentration}

We retain the setting of Theorem~\ref{thm:general} and write
$h_\omega=f+g_\omega$. The fibre formula~\eqref{eq:fibre-main}
involves the exact level sets of these functions. At a finite
scale, we consider a narrow band of heights and ask how many
$b$-adic intervals have images meeting the band, and how much
Lebesgue measure its preimage has. Maximising over the corrections
and the heights gives two formulae for $\dimA\Gamma_f$.

Both formulae rely on the same observation. After rescaling
and a vertical translation, the restriction of $h_\omega$ to
a $b$-adic interval is another member of the family. For $n\ge1$ and $0\le j<b^n$,
let $v(j,n)$ be the length-$n$ base-$b$ expansion of $j$, ordered
from least to most significant digit. If $v(j,n)\omega$ denotes
concatenation, then
\[
 j_{n+\ell}(v(j,n)\omega)=j+b^nj_\ell(\omega)
\]
for every $\ell\ge1$. Thus, for $u\in[0,1]$, \eqref{eq:infinite-state} gives
\[
 g_\omega\left(\frac{j+u}{b^n}\right)-g_\omega\left(\frac{j}{b^n}\right)
 =a^n[g_{v(j,n)\omega}(u)-g_{n,j}(u)].
\]
Combining this with \eqref{eq:cell}, we obtain
\begin{equation}\label{eq:closed-state}
 h_\omega\left(\frac{j+u}{b^n}\right)
 =P_n\left(\frac{j}{b^n}\right)+g_\omega\left(\frac{j}{b^n}\right)+a^n h_{v(j,n)\omega}(u).
\end{equation}

Let $\mathscr D_n=\{[jb^{-n},(j+1)b^{-n}]:0\le j<b^n\}$ be the family of closed $b$-adic intervals of level $n$ in $[0,1]$. Fix $C>0$ and define
\begin{equation}\label{eq:Z-definition}
 Z_n(C)=\max_{\omega,y}\#\{I\in\mathscr D_n:
 h_\omega(I)\cap[y-Ca^n,y+Ca^n]\ne\varnothing\}.
\end{equation}
The maximum is over $\omega\in\Omega$ and $y\in\mathbb R$. For $r>0$, also put
\[
 Q(r)=\max_{\omega,y}\mathscr L^1\{u\in[0,1]:|h_\omega(u)-y|\le r\},
\]
where $\mathscr L^1$ is Lebesgue measure. 

Note that both maxima above are attained. Indeed, $\|h_\omega\|_\infty\le\|f\|_\infty+\kappa$ uniformly in $\omega$, so relevant intercepts lie in a fixed compact interval for each fixed $n,C$ or $r$. For each $I\in\mathscr D_n$, the intersection condition in \eqref{eq:Z-definition} is closed in $(\omega,y)$, since $I$ is compact and $\omega\mapsto h_\omega$ is continuous in the uniform norm. Thus the function defining \(Z_n(C)\) is upper semicontinuous. If $h_{\omega_i}\to h_\omega$ uniformly and $y_i\to y$, then
\[
 \begin{aligned}
 \limsup_{i\to\infty}\mathscr L^1\{|h_{\omega_i}-y_i|\le r\}
 \le\lim_{\eta\to0}\mathscr L^1\{|h_\omega-y|\le r+\eta\}
 =\mathscr L^1\{|h_\omega-y|\le r\},
 \end{aligned}
\]
where all sets are subsets of $[0,1]$ and $\eta>0$. Therefore, the function defining \(Q(r)\) is also upper semicontinuous.

\begin{theorem}\label{thm:concentration}
Let $A=\dimA\Gamma_f$. For every $C>0$, we have $Z_{n+m}(C)\le Z_n(C)Z_m(C)$ for $n,m\ge1$, and
\begin{equation}\label{eq:height-pressure}
 A=1+\inf_{n\ge1}\frac{\log Z_n(C)}{n\log b}
  =2-\alpha\lim_{r\to0}\frac{\log Q(r)}{\log r},
\end{equation}
where the limit exists, and the infimum is independent of $C$.
\end{theorem}

\begin{proof}
For fixed $\omega,y$, let $\mathscr C_n(\omega,y)$ be the cell family in \eqref{eq:Z-definition}. Every level-$(n+m)$ cell in $\mathscr C_{n+m}(\omega,y)$ has a level-$n$ ancestor in $\mathscr C_n(\omega,y)$. For an ancestor $J=[jb^{-n},(j+1)b^{-n}]$, put
\[
 y_j=a^{-n}\left[y-P_n\left(\frac{j}{b^n}\right)-g_\omega\left(\frac{j}{b^n}\right)\right].
\]
By \eqref{eq:closed-state}, its contributing descendants correspond to level-$m$ cells whose images under $h_{v(j,n)\omega}$ meet the band $[y_j-Ca^m,y_j+Ca^m]$. Consequently,
\[
 \#\mathscr C_{n+m}(\omega,y)
 \le\sum_{J\in\mathscr C_n(\omega,y)}Z_m(C)\le Z_n(C)Z_m(C).
\]
Taking the maximum over $\omega$ and $y$ proves
submultiplicativity.
It follows that
\[
 s:=\lim_{n\to\infty}\frac{\log Z_n(C)}{n\log b}
   =\inf_{n\ge1}\frac{\log Z_n(C)}{n\log b}.
\]

For every $\omega$, the oscillation of $h_\omega$ is bounded by
\[
L=\frac{2\|\varphi\|_\infty}{1-a}+2\kappa
\]
on $[0,1]$. By~\eqref{eq:closed-state}, its oscillation on each
level-$n$ cell is at most $La^n$. Thus
\[
 \{u:|h_\omega(u)-y|\le Ca^n\}
 \subset\bigcup_{I\in\mathscr C_n(\omega,y)}I
 \subset\{u:|h_\omega(u)-y|\le(C+L)a^n\}.
\]
Since the cells have disjoint interiors, taking Lebesgue measures
and then maximising over $\omega$ and $y$ gives
\begin{equation}\label{eq:mass-count}
 Q(Ca^n)\le b^{-n}Z_n(C)\le Q((C+L)a^n).
\end{equation}
For fixed \(d_1,d_2>0\), an interval of radius \(d_1r\) can be
covered by at most \(\lfloor d_1/d_2\rfloor+1\) intervals of radius
\(d_2r\). Taking preimages under \(h_\omega\) and summing their
measures gives
\[
 Q(d_1r)\le\left(\left\lfloor\frac{d_1}{d_2}\right\rfloor+1\right)Q(d_2r).
\]
Interchanging $d_1$ and $d_2$, we obtain $K:=\max\left\{
\left\lfloor d_1/d_2 \right\rfloor, 
\left\lfloor d_2/d_1 \right\rfloor
\right\}+1\ge1$ such that
\[
 K^{-1}Q(d_2r)\le Q(d_1r)\le KQ(d_2r)
\]
for every \(r>0\). Together with \eqref{eq:mass-count}, this gives a constant $K_0$ such that
\[
 |\log Q(a^n)-\log Z_n(C)+n\log b|\le K_0
\]
for every $n\ge1$. Dividing by $n\log a$ yields
\[
 \lim_{n\to\infty}\frac{\log Q(a^n)}{n\log a}=\frac{1-s}{\alpha}.
\]
For $a^{n+1}<r\le a^n$, we have $Q(a^{n+1})\le Q(r)\le Q(a^n)$. Since $(n+1)/n\to1$, the same limit holds at arbitrary radii:
\[
 \tau=\lim_{r\to0}\frac{\log Q(r)}{\log r}=\frac{1-s}{\alpha},
\]
which also proves that $s$ is independent of $C$.

Furthermore, every exact fibre is covered by its counted level-\(n\) cells, so
 $N_{b^{-n}}(E_{\omega,y})\le Z_n(C)$.
Since this holds for every \(n\ge1\) and
\(s=\lim_{n\to\infty}\frac{\log Z_n(C)}{n\log b}\), it follows that
$$ \dimH E_{\omega,y}\le\overline{\dim}_{\mathrm B}E_{\omega,y}\le s.$$
Therefore, Theorem~\ref{thm:general} gives $A\le1+s=2-\alpha\tau$.

Conversely, fix $k\ge1$, put $\delta=a^k$, and choose $n$ with $q^{-n}\le\delta<q^{-n+1}$. Set $R=b^{-n}$. Then
 $R\le a^n\delta<qR$.
Choose $\omega,y$ attaining $Q(\delta)$ and put $S=\{u\in[0,1]:|h_\omega(u)-y|\le\delta\}$. Write $j_n=j_n(\omega)$ and let \(p_n\) be the map from the proof
of Lemma~\ref{lem:fibre-lower}. Equations~\eqref{eq:cell} and \eqref{eq:state-tail} give
\[
 \left|f\left(\frac{j_n+u}{b^n}\right)-P_n\left(\frac{j_n}{b^n}\right)-a^ny\right|
 \le(1+\kappa)a^n\delta
\]
for every $u\in S$. Fix $u_0\in S$ and put $z=p_n(u_0)$. The horizontal diameter of $p_n(S)$ is at most $R$ and its vertical diameter is at most $2q(1+\kappa)R$. Thus
\[
 p_n(S)\subset B(z,C_0R)\quad\text{and}\quad C_0=1+2q(1+\kappa).
\]

Let $\mathscr J_k=\{I\in\mathscr D_k:I\cap S\ne\varnothing\}$. Since $S\subset\bigcup_{I\in\mathscr J_k}I$, we have
\[
 \#\mathscr J_k\ge b^k\mathscr L^1(S)=b^kQ(a^k).
\]
For $I\in\mathscr J_k$, choose $u_I\in I\cap S$, and put $J_I=(j_n+I)b^{-n}$ and $h=b^{-(n+k)}$. For $x\in J_I$, the H\"older bound and $h^\alpha=a^{n+k}=a^n\delta<qR$ give
\[
 |(x,f(x))-p_n(u_I)|\le h+Hh^\alpha\le q(H+1)R
\]
for all sufficiently large
\(k\). Since $p_n(u_I)\in p_n(S)\subset B(z,C_0R)$, we obtain
\[
 \bigcup_{I\in\mathscr J_k}\operatorname{graph}(f|_{J_I})
 \subset B(z,C_1R)
\]
with a fixed $C_1>C_0+q(H+1)$. By \eqref{eq:oscillation}, each of these graph pieces has oscillation at least $ca^{n+k}\ge cR$. Observe that a radius-$h$ ball meets $J_I\times\mathbb R$ for at most four $I\in\mathscr J_k$, and its vertical projection has length at most $2h$. Consequently,
\[
 N_h(\Gamma_f\cap B(z,C_1R))
 \ge\frac{cR}{8h}\#\mathscr J_k
 \ge c_1b^kQ(a^k)R/h=c_1b^{2k}Q(a^k).
\]
For every $t>A$, applying the Assouad dimension estimate at the
scales \(h=b^{-(n+k)}\) and \(C_1R\) gives $Q(a^k)\le C_tb^{-k(2-t)}$ for all
sufficiently large \(k\). Dividing its logarithm by $k\log a<0$, we obtain
\[
 \frac{\log Q(a^k)}{k\log a}
 \ge\frac{2-t}{\alpha}+\frac{\log C_t}{k\log a}.
\]
Letting $k\to\infty$ gives $\tau\ge(2-t)/\alpha$, and letting $t\to A$ gives $A\ge2-\alpha\tau$.
\end{proof}

Each term in the infimum in~\eqref{eq:height-pressure} gives
an upper bound for $A$. Even at a fixed level $n$, however,
$Z_n(1)$ involves a maximum over all corrections and heights.
We show how to bound this maximum from above by a finite computation.

\begin{proposition}\label{prop:effective-upper}
For either original generator and computable $a$, finite computations give certified upper bounds converging to $A$. No effective convergence rate or procedure for computing lower bounds converging to $A$ is asserted.
\end{proposition}
\begin{proof}
Fix $n\ge1$ and $C=1$. For $N,\ell\ge1$, truncate the series for $f$ after $N$ terms and that for $g_\omega$ after $\ell$ terms. The finite family $H_j=P_N+g_{\ell,j}$ for $0\le j<b^\ell$ satisfies
\[
 \|h_\omega-H_{j_\ell(\omega)}\|_\infty
 \le E_{N,\ell}:=\frac{\|\varphi\|_\infty a^N}{1-a}+\kappa q^{-\ell}.
\]
Let $L_*$ be a rational upper bound for $\Lip(\varphi)(q^N-1)/(q-1)+\kappa$, hence for every $\Lip(H_j)$.
Fix a rational $\epsilon>0$ and choose a rational $\eta$ with $0<\eta\le\epsilon/(1+L_*)$. For $I\in\mathscr D_n$, choose a finite rational mesh $\mathscr G_I\subset I$ such that every point of $I$ lies within distance $\eta$ of $\mathscr G_I$. For each \(j\) and each mesh point \(x\in\mathscr G_I\), compute
rational numbers \(v_{j,x}^-\le v_{j,x}^+\) such that
\[
v_{j,x}^-\le H_j(x)\le v_{j,x}^+,
\quad\text{and}\quad
v_{j,x}^+-v_{j,x}^-\le\epsilon.
\] Put
\[
 l_{j,I}=\min_{x\in\mathscr G_I}v_{j,x}^- -L_*\eta\quad\text{and}\quad
 u_{j,I}=\max_{x\in\mathscr G_I}v_{j,x}^+ +L_*\eta.
\]
For every \(x\in I\), choose \(x'\in\mathscr G_I\) with
\(|x-x'|\le\eta\). Then
\[
H_j(x)\ge H_j(x')-L_*\eta
\ge v_{j,x'}^- -L_*\eta
\ge l_{j,I},
\]
and similarly \(H_j(x)\le u_{j,I}\). Thus
\(H_j(I)\subset[l_{j,I},u_{j,I}]\). Moreover,
\[
l_{j,I}\ge \inf_{I}H_j-\epsilon-L_*\eta
\quad\text{and}\quad
u_{j,I}\le \sup_{I}H_j+\epsilon+L_*\eta,
\]
so the interval extends beyond \(H_j(I)\) by at most
\(\epsilon+L_*\eta\le2\epsilon\) at either end.
Choose rational numbers \(E^+_{N,\ell}\ge E_{N,\ell}\) and
\(B^+_n\ge a^n\). For each \(j\) with \(0\le j<b^\ell\) and each \(I\in\mathscr D_n\),
form the interval
\[
 [l_{j,I}-E^+_{N,\ell}-B^+_n,\ 
  u_{j,I}+E^+_{N,\ell}+B^+_n].
\]
Fixing \(j\), the \(b^n\) closed intervals obtained from
\(I\in\mathscr D_n\) have \(2b^n\) endpoints. Order these endpoints
so that, in case of coincidence, left endpoints precede right
endpoints, and let \(U_j\) denote the maximum number of the
intervals containing a common point. Set $U_{N,\ell,\epsilon}=\max_{0\le j<b^\ell}U_j$.
 If \(I\) is counted for \(h_\omega\) at intercept \(y\), choose
\(x\in I\) with \(|h_\omega(x)-y|\le a^n\). For
\(j=j_\ell(\omega)\),
\[
|H_j(x)-y|
\le E_{N,\ell}+a^n
\le E^+_{N,\ell}+B^+_n.
\]
Since \(H_j(x)\in[l_{j,I},u_{j,I}]\), it follows that
\[
y\in
[l_{j,I}-E^+_{N,\ell}-B^+_n,\ 
 u_{j,I}+E^+_{N,\ell}+B^+_n].
\] Thus
\[
 Z_n(1)\le U_{N,\ell,\epsilon}\le b^n
 \quad\text{and}\quad
 A\le1+\frac{\log U_{N,\ell,\epsilon}}{n\log b}.
\]
For the tent and cosine generators all quantities admit computable outward approximations.

For fixed \(n\), take sequences \(N_i,\ell_i\to\infty\) and
\(\epsilon_i\to0\), and choose \(E_i^+\ge E_{N_i,\ell_i}\) and
\(B_i^+\ge a^n\) such that
$E_i^+-E_{N_i,\ell_i}\to0$ and 
$B_i^+-a^n\to0$. The integers \(U_{N_i,\ell_i,\epsilon_i}\) eventually equal
\(Z_n(1)\). Otherwise, along a sequence of refinements, there are a fixed family
\(\mathscr I\subset\mathscr D_n\) with \(\#\mathscr I>Z_n(1)\),
indices \(j_i\), and intercepts \(y_i\) such that \(y_i\) lies in
the inflated interval associated with \(j_i\) and \(I\) for every
\(I\in\mathscr I\). Write $H^{(i)}=P_{N_i}+g_{\ell_i,j_i}$ and choose $\omega^{(i)}$ extending the digits of $j_i$. Then
\[
 \|H^{(i)}-h_{\omega^{(i)}}\|_\infty\le E_{N_i,\ell_i}\quad\text{and}\quad
 \operatorname{dist}(y_i,H^{(i)}(I))\le E_i^++B_i^++2\epsilon_i
\]
for every $I\in\mathscr I$. Because $\{h_\omega:\omega\in\Omega\}$ is compact in $C([0,1])$ and $(y_i)$ is bounded, pass to a subsequence with $h_{\omega^{(i)}}\to h_\omega$ uniformly and $y_i\to y$. Since \(N_i,\ell_i\to\infty\) and
\(E_i^+-E_{N_i,\ell_i}\to0\), we have
\(E_{N_i,\ell_i}\to0\) and then \(E_i^+\to0\). Also,
\[
\|H^{(i)}-h_{\omega^{(i)}}\|_\infty
\le E_{N_i,\ell_i}\to0,
\]
and \(h_{\omega^{(i)}}\to h_\omega\) uniformly, so
\(H^{(i)}\to h_\omega\) uniformly. Hence,
\[
 \operatorname{dist}(y,h_\omega(I))
 =\lim_{i\to\infty}\operatorname{dist}(y_i,H^{(i)}(I))\le a^n
\]
for every $I\in\mathscr I$. Thus \(h_\omega(I)\cap[y-a^n,y+a^n]\ne\varnothing\) for every
\(I\in\mathscr I\). Since \(\#\mathscr I>Z_n(1)\), this contradicts
the definition of \(Z_n(1)\) in \eqref{eq:Z-definition}.

At stage $m\ge1$, for each $1\le n\le m$, choose
\(N_{n,m},\ell_{n,m}\) so large that
$E_{N_{n,m},\ell_{n,m}}\le 1/(2m)$.
Then choose rational numbers \(E^+_{n,m}\), \(B^+_{n,m}\) and
\(\epsilon_{n,m}\) satisfying
\[
 E_{N_{n,m},\ell_{n,m}}\le E^+_{n,m}\le 1/m,\qquad
 a^n\le B^+_{n,m}\le a^n+1/m,\qquad
 0<\epsilon_{n,m}\le 1/m.
\]
Let \(U_{n,m}\) be the resulting integer count. Using rational
enclosures for \(\log b\) with absolute error at most \(\delta_m\),
where \(\delta_m\to0\), choose a rational \(V_{n,m}\) with
\[
 1+\frac{\log U_{n,m}}{n\log b}
 \le V_{n,m}
 \le1+\frac{\log U_{n,m}}{n\log b}+\frac1m+\delta_m.
\]
Put $A_m=\min\{V_{n,k}:1\le n\le k\le m\}$,
where \(V_{n,k}\) for \(k<m\) are the values computed at stage \(k\).
Then \(A_{m+1}\le A_m\). For every fixed \(n\), we have
\(U_{n,m}=Z_n(1)\) for all sufficiently large \(m\), and the rational
approximations to \(\log b\) are chosen with error tending to \(0\) as
\(m\to\infty\). Hence, \(V_{n,m}\) tends to
\[
B_n:=1+\frac{\log Z_n(1)}{n\log b}.
\]
Since \(V_{n,k}\ge A\) for all \(n,k\), we have \(A_m\ge A\). On the
other hand, for fixed \(n\) and \(k\), once \(m\ge k\),
$A_m\le V_{n,k}$.
Thus
$\limsup_{m\to\infty}A_m\le V_{n,k}$.
Letting \(k\to\infty\) gives
\(\limsup_{m\to\infty}A_m\le B_n\). Taking the infimum over \(n\),
we obtain
\[
\limsup_{m\to\infty}A_m
\le \inf_{n\ge1}B_n
=1+\inf_{n\ge1}\frac{\log Z_n(1)}{n\log b}
=A.
\]
Combining this with \(A_m\ge A\), we conclude that
\(\lim_{m\to\infty}A_m=A\).
\end{proof}

In~\eqref{eq:Z-definition}, both the height and the correction
maximising the count may depend on $n$. We now fix an arbitrary
Lipschitz perturbation of $f$ and vary only the height. The next
proposition shows that the exponential growth rate in
\eqref{eq:height-pressure} still gives the maximal Assouad
dimension of a level set, even on a prescribed subinterval of
positive length.

\begin{proposition}\label{prop:residual-levels}
Assume \eqref{eq:PD} and put $A=\dimA\Gamma_f$.
Let $g:[0,1]\to\mathbb R$ be Lipschitz, $G=f+g$, and let
$J\subset[0,1]$ be a closed interval of positive length. Write
\[
 L_y=\{x\in J:G(x)=y\} \quad\text{and}\quad V=\operatorname{int}G(J).
\]
Then $V$ is nonempty and $\dimA L_y\le A-1$ for every $y\in G(J)$.
For each fixed $g$ and $J$, there is a dense $G_\delta$ subset
$\mathscr R$ of $V$ such that, for every $y\in\mathscr R$,
\[
 \dimA L_y=A-1 \quad\text{and}\quad
 \dimH L_y\le\underline{\dim}_{\mathrm B} L_y\le1-\alpha,
\]
where $\underline{\dim}_{\mathrm B}$ denotes the lower box dimension.
In particular, one has
\[
 \dimA\Gamma_f=1+\max_{y\in G(J)}\dimA L_y .
\]
If $A>D$, then $\dimH L_y<\dimA L_y$ for every $y\in\mathscr R$.
\end{proposition}

\begin{proof}
Set $K=\Lip(g)$ and let $c>0$ be the constant in
\eqref{eq:oscillation}. On each interval $I\subset[0,1]$,
\[
 \osc_I G\ge c|I|^\alpha-K|I|,
\]
which is positive on sufficiently short intervals of positive length.
Since $J$ contains such an interval and $G$ is continuous, $V$ is
nonempty. Throughout the proof fix $C=c/16$ and put $Z_n=Z_n(C)$.
Theorem~\ref{thm:concentration} gives
\begin{equation}\label{eq:level-count-rate}
 A-1=\inf_{n\ge1}\frac{\log Z_n}{n\log b} \quad\text{and}\quad
 Z_n\ge b^{n(A-1)}\quad(n\ge1).
\end{equation}

For $Q=[jb^{-m},(j+1)b^{-m}]\in\mathscr D_m$, define
\[
 d_Q=P_m(jb^{-m})+g(jb^{-m}) \quad\text{and}\quad
 H_Q(u)=a^{-m}\big[G((j+u)b^{-m})-d_Q\big],\quad
 0\le u\le1.
\]
With \eqref{eq:cell},
\[
 H_Q(u)=f(u)+g_{m,j}(u)
       +a^{-m}\big[g((j+u)b^{-m})-g(jb^{-m})\big].
\]
The last term has supremum norm at most $Kq^{-m}$. Suppose that
$1\le l\le m$ and that $j\equiv j_l(\omega)\pmod{b^l}$. The first
$l$ terms of the reversed sum for $g_{m,j}$ agree with those of
$g_\omega$. Each of the two remaining tails is bounded by
$\Lip(\varphi)\sum_{i>l}q^{-i}=\kappa q^{-l}$. Thus
\begin{equation}\label{eq:level-cell-approx}
 \|H_Q-h_\omega\|_\infty\le 2\kappa q^{-l}+Kq^{-m}.
\end{equation}

We first establish the upper bound for $\dimA L_y$,
uniformly in the height $y$.
Fix a block length $k\ge1$ and choose $m_0\ge1$ so large that
$(2\kappa+K)q^{-m_0}\le Ca^k$. For every cell $Q$ of level $m\ge m_0$,
choose $\omega$ with $j_m(\omega)=j$. If a level-$(m+k)$ descendant
of $Q$ meets $L_y$, the corresponding $I\in\mathscr D_k$ contains
a point $u$ with $H_Q(u)=a^{-m}(y-d_Q)$. By
\eqref{eq:level-cell-approx} with $l=m$, the interval $h_\omega(I)$
meets the band of radius $Ca^k$ about $a^{-m}(y-d_Q)$. Consequently,
at most $Z_k$ descendants meet $L_y$. This bound is uniform in $Q$
and $y$. Iterating it shows that at most $Z_k^t$ descendants of level
$m+tk$ meet $L_y$ for every integer $t\ge0$.

For $x\in L_y$ and $0<r<R<1$, take
$m=\max\{m_0,\lceil\log_b(1/R)\rceil\}$ and $\rho=b^{-m}$.
Then $\rho\le R$ and $R/\rho\le b^{m_0}$, so $[x-R,x+R]$ meets at
most $2b^{m_0}+2$ cells of level $m$. Take the least integer $t\ge0$
such that $\rho b^{-tk}\le r$. Each resulting descendant fits into a
ball of radius $r$. With $s_k=\log Z_k/(k\log b)$, we obtain
\[
 N_r(L_y\cap B(x,R))
 \le (2b^{m_0}+2)Z_k^t
 \le (2b^{m_0}+2)Z_k\left(\frac{R}{r}\right)^{s_k},
\]
since $t\le 1+\log_b(R/r)/k$. This proves $\dimA L_y\le s_k$ for
each $k$, and \eqref{eq:level-count-rate} gives the desired bound.

We next show that this upper bound is attained on a
residual set of heights. The idea is to reproduce the
finite-scale configurations attaining $Z_n$ inside
arbitrarily small subintervals of $J$. 

For each sufficiently large $n$, choose $\omega=\omega^{(n)}$ and
$v=v_n$ attaining $Z_n$. Put $\delta=Ca^n$. For every counted
$I\in\mathscr D_n$, the interval $h_\omega(I)$ meets
$[v-\delta,v+\delta]$ and, by Lemmas~\ref{lem:states}
and~\ref{lem:local-box},
\[
 \osc_I h_\omega\ge ca^n-\kappa b^{-n}
 \ge \frac12 ca^n=8\delta .
\]
The last inequality holds uniformly once $\kappa q^{-n}\le c/2$.
Choose a point in the intersection of $h_\omega(I)$ with the band.
At least one endpoint of $h_\omega(I)$ lies at distance at least
$4\delta$ from this point.
It follows that $h_\omega(I)$ contains either
$[v+\delta,v+3\delta]$ or $[v-3\delta,v-\delta]$.
At least $Z_n/2$ cells have the same choice of sign
$\sigma\in\{-1,1\}$. If $\widetilde H$ is continuous and
$\|\widetilde H-h_\omega\|_\infty<\delta/2$, then on each of these
cells the minimum and maximum change by less than $\delta/2$.
Therefore, the intermediate value theorem gives
\begin{equation}\label{eq:common-level-band}
 B_n:=\left\{v+\sigma t:\frac32\delta<t<\frac52\delta\right\}
 \subset \widetilde H(I)
\end{equation}
simultaneously for all the selected cells.

Keep $n$ fixed. Given any nonempty open interval $U\subset V$,
continuity gives a cell $P\in\mathscr D_p$ with $P\subset J$ and
$G(P)\subset U$. Indeed, $G^{-1}(U)\cap J$ is a nonempty relatively
open subset of $J$, hence contains a full cell of sufficiently high
level. Write $P=[ib^{-p},(i+1)b^{-p}]$. For $m>p$ set
\[
 j=i b^{m-p}+j_{m-p}(\omega) \quad\text{and}\quad
 Q=[jb^{-m},(j+1)b^{-m}]\subset P.
\]
The leading $p$ digits place $Q$ inside $P$ and the remaining digits
imply the congruence in \eqref{eq:level-cell-approx} with $l=m-p$.
We may choose $m\ge n$ so large that
$2\kappa q^{-(m-p)}+Kq^{-m}<\delta/2$. By
\eqref{eq:common-level-band} with $\widetilde H=H_Q$, the open interval
$d_Q+a^m B_n$ lies in $G(Q)\subset U$.

For every $y$ in this open interval, at least $Z_n/2$ descendants of
$Q$ of length $r=b^{-m-n}$ meet $L_y$. Choose $x\in L_y\cap Q$ and
put $R=b^{-m}$. The closed ball of radius $R$ about $x$ contains $Q$.
A ball of radius $r$ meets at most four of these closed descendants,
including possible endpoint contacts. Consequently,
\[
 N_r(L_y\cap B(x,R))\ge \frac18Z_n
 \ge \frac18 \left(\frac Rr\right)^{A-1},\quad R\le b^{-n} \quad\text{and}\quad \frac Rr=b^n .
\]
Here we use closed balls, which yield the same dimensions as open balls
by changing radii by a fixed factor.
For this $n$, let $O_n$ be the union of the intervals $d_Q+a^m B_n$
constructed as $U$ varies. Each nonempty open subinterval of $V$
contains one of these intervals, so $O_n$ is open and dense in $V$.
By the Baire category theorem, the intersection of the sets $O_n$
over all sufficiently large $n$ is a dense $G_\delta$ subset of $V$.
For each height in this intersection, the preceding estimate holds
along scales with $R\to0$ and $R/r\to\infty$. This rules out every Assouad exponent below $A-1$.
Together with the upper bound proved above, this gives
$\dimA L_y=A-1$ on a dense $G_\delta$ subset of $V$.

It remains to establish the upper bound for the lower
box dimension on a residual subset of $V$.
For $n\ge1$, put
\[
 M_n(y)=\#\{I\in\mathscr D_n:y\in G(I\cap J)\}.
\]
Since each $G(I\cap J)$ is compact, $M_n$ is upper semicontinuous.
By Lemma~\ref{lem:local-box}, $G$ has a finite $\alpha$-H\"older
constant $H_G$. Then, summing the lengths of the images yields
\[
 \int_{\mathbb R} M_n(y)\,dy
 \le b^n H_G b^{-n\alpha}=H_G b^{n(1-\alpha)} .
\]
For $\varepsilon>0$ the relatively open set
$$U_{n,\varepsilon}=\{y\in V:M_n(y)<b^{n(1-\alpha+\varepsilon)}\}$$
has complement in $V$ of length at most $H_G b^{-n\varepsilon}$.
Thus $\bigcup_{n\ge N}U_{n,\varepsilon}$ meets every open subinterval
of $V$ for every $N\ge1$. Intersect these open dense sets over all
$N\ge1$ and $\varepsilon=1/j$ with $j\ge1$, and intersect once more
with the dense $G_\delta$ obtained above. The resulting set $\mathscr R$
is dense in $V$. For $y\in\mathscr R$ and every $j$, there are arbitrarily large
$n$ with $N_{b^{-n}}(L_y)\le M_n(y)<b^{n(1-\alpha+1/j)}$. Therefore,
\[
 \dimH L_y\le\underline{\dim}_{\mathrm B} L_y
 =\liminf_{r\downarrow0}\frac{\log N_r(L_y)}{-\log r}
 \le 1-\alpha+\frac 1j.
\]
Letting $j\to\infty$ gives
$\dimH L_y\le 1-\alpha=D-1$.
In particular, if $A>D$, then
\[
 \dimH L_y\le D-1<A-1=\dimA L_y,
\]
as required.
\end{proof}

For the original Takagi function, taking $J=[0,1]$ and $g=0$ in
Proposition~\ref{prop:residual-levels} and using
Theorem~\ref{thm:slices} gives
\[
 \max_{y\in T_{a,b}([0,1])}\dimA T_{a,b}^{-1}(y)
 =\max_\ell\dimH(\Gamma_T\cap\ell)
 =\dimA\Gamma_T-1 ,
\]
where the inverse images are taken in $[0,1]$.

\section{Exact Weierstrass dimensions}\label{sec:large-W}

For the Weierstrass graph, Theorems~\ref{thm:large-W}
and~\ref{thm:near-one-W} both reduce to proving $Q(r)\le Cr$
in the notation of Section~\ref{sec:concentration}.
Indeed, this bound gives $\dimA\Gamma_W\le D$ by
\eqref{eq:height-pressure}, and the reverse inequality follows
from the box dimension. For large bases we use Fourier decay
uniform in the integer mode to obtain a common density bound
for Lipschitz perturbations. For a fixed base and amplitudes
close to $1$, we estimate the perturbed integrals directly.

\begin{lemma}\label{lem:fourier-perturbation}
Let $W:[0,1]\to\mathbb R$ be continuous with $W(1-x)=W(x)$. Suppose that there are $C>0$ and $\beta>3/2$ such that, for every $t\in\mathbb R$,
\begin{equation}\label{eq:mode-decay}
 \sup_{j\in\mathbb Z}\left|\int_0^1e^{itW(x)}e^{2\pi ijx}\,dx\right|
 \le C(1+|t|)^{-\beta}.
\end{equation}
For each $K\ge0$, the image measures $(W+g)_*(\mathscr L^1|_{[0,1]})$, with $g:[0,1]\to\mathbb R$ Lipschitz and $\Lip(g)\le K$, have bounded continuous densities with a common finite bound on their supremum norms.
\end{lemma}
\begin{proof}
Fix $t\in\mathbb R$ and put $h_t(x)=e^{itg(x)}$. Subtracting its affine endpoint interpolant yields
\[
 L_t(x)=(1-x)h_t(0)+xh_t(1)\quad\text{and}\quad r_t=h_t-L_t.
\]
Since \(r_t(0)=r_t(1)=0\), the periodic extension of \(r_t\) belongs
to the Sobolev space \(H^1(\mathbb T)\), where
\(\mathbb T=\mathbb R/\mathbb Z\). Moreover, $\|r_t\|_2\le2$ and $\|r_t'\|_2\le |t|K+2$. With $\widehat r_t(j)=\int_0^1r_t(x)e^{-2\pi ijx}\,dx$, the Cauchy--Schwarz inequality and Parseval's identity give, for every $N\ge1$,
\begin{align*}
 \sum_{j\in\mathbb Z}|\widehat r_t(j)|
 \le(2N+1)^{1/2}\|r_t\|_2
 +\left(\sum_{|j|>N}(2\pi j)^{-2}\right)^{1/2}\|r_t'\|_2
 \le C_0[N^{1/2}+(|t|K+2)N^{-1/2}],
\end{align*}
where \(C_0\) depends only on \(\pi\). Choose $N=\lceil |t|K+2\rceil$. Then the previous estimate gives
\[
 \sum_{j\in\mathbb Z}|\widehat r_t(j)|\le C_1(1+|t|K)^{1/2},
\]
where \(C_1\) depends only on \(C_0\). Thus the Fourier series of \(r_t\) is absolutely
convergent.
By termwise integration and \eqref{eq:mode-decay}, 
\[
 \left|\int_0^1e^{itW(x)}r_t(x)\,dx\right|
 \le CC_1(1+|t|K)^{1/2}(1+|t|)^{-\beta}.
\]
Using reflection symmetry
\[
 \int_0^1x e^{itW(x)}\,dx=\frac12\int_0^1e^{itW(x)}\,dx,
\]
we obtain
\[
 \int_0^1L_t(x)e^{itW(x)}\,dx
 =\frac{h_t(0)+h_t(1)}2\int_0^1e^{itW(x)}\,dx.
\]
Consequently,
\[
 \left|\int_0^1e^{it(W(x)+g(x))}\,dx\right|
 \le C_K(1+|t|)^{-\beta+1/2},
\]
where \(C_K\) depends only on \(K,C,\beta\), and is independent
of \(g\). Let
\[
\mu=(W+g)_*(\mathscr L^1|_{[0,1]})
\quad \mathrm{and} \quad
\widehat\mu(t)=\int_0^1e^{it(W(x)+g(x))}\,dx
\]
be the Fourier transform with this normalisation. Since
\(\beta-1/2>1\), the estimate above shows that
\(\widehat\mu\in L^1(\mathbb R)\). By Fourier inversion, \(\mu\)
has a continuous density \(p_g\), and
\[
\|p_g\|_\infty
\le\frac1{2\pi}\int_{\mathbb R}|\widehat\mu(t)|\,dt
\le\frac{C_K}{2\pi}
\int_{\mathbb R}(1+|t|)^{-\beta+1/2}\,dt
=:M_K<\infty,
\]
where \(M_K\) depends only on \(C_K\) and \(\beta\), and is
independent of \(g\). In particular, for all \(y\in\mathbb R\) and \(r>0\),
\begin{equation}\label{eq:uniform-density}
 \mathscr L^1\{x\in[0,1]:|W(x)+g(x)-y|\le r\}\le2M_Kr.\qedhere
\end{equation}
\end{proof}

\begin{proof}[Proof of Theorem~\ref{thm:large-W}]
Fix $a\in(0,1)$. By \cite[Theorem~1.2(2)]{LSS}, applied to $\varphi(x)=\cos(2\pi x)$, there is an integer $B(a)>1/a$ such that \eqref{eq:mode-decay} holds with $\beta>3/2$ for every integer $b\ge B(a)$. Fix such a $b$ and put $A=\dimA\Gamma_W$. Since $b$ is an integer, $W_{a,b}(1-x)=W_{a,b}(x)$. By Lemma~\ref{lem:states}, every $g_\omega$ has Lipschitz constant at most $K=2\pi/(q-1)$. Lemma~\ref{lem:fourier-perturbation} therefore applies to all
\(W+g_\omega\), and \eqref{eq:uniform-density} implies 
$Q(r)\le2M_Kr$ for every $r>0$,
where \(M_K\) is independent of \(\omega\) and \(r\).

Since $\log r<0$ for $0<r<1$, it follows from Theorem~\ref{thm:concentration} that
\[
 A=2-\alpha\lim_{r\to0}\frac{\log Q(r)}{\log r}\le2-\alpha.
\]
From Lemma~\ref{lem:local-box} and the comparison
\eqref{eq:comparison}, $A\ge D=2-\alpha$, so $A=D$. The formula in Theorem~\ref{thm:original} gives
\(\dim_{\mathrm A}^{\theta}\Gamma_W
=\overline{\dim}_{\mathrm A}^{\theta}\Gamma_W=D\)
for every \(0<\theta<1\), and then \(\dimqA\Gamma_W=D\).
\end{proof}

\subsection{Amplitudes near one}\label{subsec:near-one}

For a fixed base, we need estimates that remain uniform as $a$
approaches $1$.
The key estimate is a bound on the number of branches with
nearly equal second derivatives after rescaling. We first use this
bound to prove $L^2$ decay, then obtain a contraction that can
be iterated as the frequency decreases.

Fix $b\ge2$, put $\varphi(x)=\cos(2\pi x)$, and define
\[
 d_b=\cos\frac{2\pi}{b^3}-\cos\left(\frac{2\pi}{b}-\frac{2\pi}{b^3}\right)\quad\text{and}\quad
 N_b=\max\left\{3,\left\lceil\log_2\frac{16b^6}{d_b}\right\rceil\right\}.
\]
Since \(0<2\pi/b^3<\pi/b\), we have $d_b>0$. Let
\[
 \gamma_b=\frac{-\log(1-b^{-N_b})}{2N_b\log b},
 \quad \rho_b=(1-b^{-N_b})^{1/N_b}\quad\text{and}\quad \delta_b=\frac{1}{32}\gamma_b.
\]
Constants denoted by $C_b$ depend only on $b$ and may increase from one occurrence to the next.
The first derivative involves the factor $q=ab$. For the second
derivative the corresponding factor is $Q_2=ab^2=bq$, with $b<Q_2<b^2$.

\begin{lemma}\label{lem:fixed-tree}
For $b^{-1}<a<1$, $n\ge1$, $0\le j<b^n$, and $x\in[0,1]$, define
\[
 \ell_{n,j}(x)=\sum_{l=1}^n\frac{\varphi''((j+x)b^{-l})}{Q_2^l}.
\]
There is $C_b<\infty$, independent of $a,x,n,I$, such that every real interval $I$ satisfies
\begin{equation}\label{eq:fixed-tree}
 b^{-n}\#\{0\le j<b^n:\ell_{n,j}(x)\in I\}
 \le C_b\bigl(|I|^{\gamma_b}+\rho_b^n\bigr).
\end{equation}
\end{lemma}
\begin{proof}
We follow the induction in \cite[proof of Lemma~2.4]{LSS}, with constants independent of $a$. Set $j_*=(b-1)b^2$. For $n\ge3$, the first two terms of $\ell_{n,0}(x)$ and $\ell_{n,j_*}(x)$ coincide. Since \(\pi b^{-1}-2\pi xb^{-3}\in(0,\pi b^{-1}]\subset(0,\pi/2]\) and sine is increasing on \([0,\pi/2]\),
\[
 \cos\frac{2\pi x}{b^3}-\cos\left(\frac{2\pi}{b}-\frac{2\pi x}{b^3}\right)
 =2\sin\frac{\pi}{b}\cdot\sin\left(\frac{\pi}{b}-\frac{2\pi x}{b^3}\right)
 \ge2\sin\frac{\pi}{b}\cdot\sin\left(\frac{\pi}{b}-\frac{2\pi}{b^3}\right)=d_b.
\]
For \(l\ge4\), the arguments \(2\pi xb^{-l}\) and
\(2\pi(j_*+x)b^{-l}\) lie in \([0,\pi]\), with the latter larger.
Indeed, \((j_*+x)b^{-l}\le((b-1)b^2+1)b^{-4}<1/2\) for \(b\ge2\).
Thus
\[
\cos\frac{2\pi x}{b^l}\ge\cos\frac{2\pi(j_*+x)}{b^l}.
\]
Since \(\varphi''=-(2\pi)^2\cos(2\pi\,\cdot)\), every summand of
\(\ell_{n,0}(x)-\ell_{n,j_*}(x)\) with \(3\le l\le n\) is nonpositive,
and the \(l=3\) summand is at most \(-(2\pi)^2d_bQ_2^{-3}\). Therefore,
\[
|\ell_{n,0}(x)-\ell_{n,j_*}(x)|
\ge (2\pi)^2d_bQ_2^{-3}\ge (2\pi)^2d_bb^{-6}=:c_b.
\]

Choose $C_b\ge\max\{\rho_b^{-N_b},(c_b/4)^{-\gamma_b}\}$. This proves \eqref{eq:fixed-tree} when $n\le N_b$ or $|I|\ge c_b/4$. We proceed by strong induction, assuming $n>N_b$ and $|I|<c_b/4$. For $0\le j<b^{N_b}$, put $x_j=(j+x)b^{-N_b}$. By periodicity, for $0\le k<b^{n-N_b}$,
\[
 \ell_{n,j+b^{N_b}k}(x)
 =\ell_{N_b,j}(x)+Q_2^{-N_b}\ell_{n-N_b,k}(x_j).
\]
Since $Q_2>b\ge2$, the choice of $N_b$ gives
\[
 |Q_2^{-N_b}\ell_{n-N_b,k}(x_j)|
 \le(2\pi)^2\sum_{l=N_b+1}^{\infty}Q_2^{-l}
 \le (2\pi)^2 2^{-N_b}\le \frac{1}{16}c_b.
\]
Since \(|I|<c_b/4\) and
\(|\ell_{N_b,0}(x)-\ell_{N_b,j_*}(x)|\ge c_b\), the two points
\(\ell_{N_b,0}(x)\) and \(\ell_{N_b,j_*}(x)\) cannot both lie within
distance \(c_b/4\) of \(I\). Hence, there is $j_0\in\{0,j_*\}$ such that
$\dist(\ell_{N_b,j_0}(x),I)\ge c_b/4$. The tail estimate then implies
$\ell_{n,j_0+b^{N_b}k}(x)\notin I$ for every $0\le k<b^{n-N_b}$.

For $0\le j<b^{N_b}$ with $j\ne j_0$, the condition $\ell_{n,j+b^{N_b}k}(x)\in I$ is equivalent to
\[
 \ell_{n-N_b,k}(x_j)\in I_j\quad\text{and}\quad I_j=Q_2^{N_b}\bigl(I-\ell_{N_b,j}(x)\bigr).
\]
Since \(n-N_b\ge1\), the induction
hypothesis applies to the intervals \(I_j\), which yields
\begin{align*}
 b^{-n}\#\{0\le j<b^n:\ell_{n,j}(x)\in I\}
 &\le b^{-N_b}\sum_{\substack{0\le j<b^{N_b}\\j\ne j_0}}
 C_b\bigl(|I_j|^{\gamma_b}+\rho_b^{n-N_b}\bigr)\\
 &\le C_b(1-b^{-N_b})
 \bigl(Q_2^{N_b\gamma_b}|I|^{\gamma_b}+\rho_b^{n-N_b}\bigr)\\
 &\le C_b\bigl(|I|^{\gamma_b}+\rho_b^n\bigr).
\end{align*}
The last inequality follows from $Q_2<b^2$ and the definitions of $\gamma_b$ and $\rho_b$, giving
\[
 (1-b^{-N_b})b^{2N_b\gamma_b}=1\quad\text{and}\quad (1-b^{-N_b})\rho_b^{-N_b}=1.
\]
This completes the induction.
\end{proof}

For $t>0$, $n\ge0$, and $h\in C^1([0,1],\mathbb C)$, define the twisted transfer operators
\[
 \mathscr T_t^nh(x)=b^{-n}\sum_{j=0}^{b^n-1}
 e^{itP_n((j+x)b^{-n})}h\left(\frac{j+x}{b^n}\right),
\]
where \(P_n(x)=\sum_{j=0}^{n-1}a^j\varphi(b^jx)\) and \(P_0\equiv0\). 
Let $$\mathscr U^nh(x)=b^{-n}\sum_{j=0}^{b^n-1}h\left(\frac{j+x}{b^n}\right)$$ be the untwisted averaging operator. Put
 $\|h\|_{1,t}=\|h\|_\infty+t^{-1}\|h'\|_\infty$. For integers $n,r\ge0$ and \(0\le k<b^{n+r}\), write $k=b^ri+j$ with $0\le i<b^n$ and $0\le j<b^r$. Then $z=(k+x)b^{-n-r}$ satisfies
\[
  b^nz=i+\frac{j+x}{b^r}.
\]
Substituting this relation into
\(P_{n+r}(z)=P_n(z)+a^nP_r(b^nz)\) gives
\[
P_{n+r}(z)=P_n(z)+a^nP_r\left(i+\frac{j+x}{b^r}\right)
=P_n(z)+a^nP_r\left(\frac{j+x}{b^r}\right),
\]
where we used the \(1\)-periodicity of \(P_r\). Summing first over
\(i\) and then over \(j\) yields
\begin{equation}\label{eq:fixed-composition}
\mathscr T_t^{n+r}=\mathscr T_{ta^n}^r\mathscr T_t^n.
\end{equation}
The triangle and Cauchy--Schwarz inequalities give
\begin{equation}\label{eq:fixed-operators}
 \|\mathscr T_t^nh\|_\infty\le\|h\|_\infty\quad\text{and}\quad |\mathscr T_t^nh(x)|^2\le\mathscr U^n(|h|^2)(x)
\ \text{for every }x\in[0,1].
\end{equation}
By reindexing the derivative of $P_n$,
\[
 \frac{d}{dx}\left(tP_n\left(\frac{j+x}{b^n}\right)\right)
 =ta^n\sum_{l=1}^n q^{-l}\varphi'\left(\frac{j+x}{b^l}\right).
\]
Since $\|\varphi'\|_\infty=2\pi$ and $\sum_{l=1}^nq^{-l}\le(q-1)^{-1}$, differentiating $\mathscr T_t^nh$ yields
\begin{equation}\label{eq:fixed-derivative}
 \|(\mathscr T_t^nh)'\|_\infty
 \le \frac{2\pi}{q-1}ta^n\|h\|_\infty+b^{-n}\|h'\|_\infty.
\end{equation}
For a Lipschitz function $F$, comparison with its integral on each grid interval gives
\begin{equation}\label{eq:fixed-averaging}
\left|\mathscr U^rF(x)-\int_0^1F(u)\,du\right|
\le\max_{0\le j<b^r}\left|F\left(\frac{j+x}{b^r}\right)
-b^r\int_{jb^{-r}}^{(j+1)b^{-r}}F(u)\,du\right|
\le b^{-r}\Lip(F).
\end{equation}

\begin{lemma}\label{lem:fixed-L2}
Suppose that $0<\alpha=-\log_ba\le1/6$, $2\alpha\le\lambda\le1/2$, and $n=\lfloor\lambda\log t/|\log a|\rfloor$. For sufficiently large $t$, 
\begin{equation}\label{eq:fixed-L2}
 \|\mathscr T_t^nh\|_2^2\le C_b t^{-2\delta_b}\|h\|_{1,t}^2,
\end{equation}
where \(C_b\) and the lower threshold for \(t\) depend only on \(b\).
\end{lemma}
\begin{proof}
Set $H=\|h\|_{1,t}$, $m=\lfloor\log t/(16\log b)\rfloor$, $B_i(x)=(i+x)b^{-n}$ and $z_c(u)=(c+u)b^{-2m}$. For $0\le i,j<b^n$ and $0\le c<b^{2m}$, define
\[
 \Psi_{i,j,c}(u)=t\bigl(P_n(B_i(z_c(u)))-P_n(B_j(z_c(u)))\bigr),
\]
and write
\[
 A_{i,j,c}(u)=h(B_i(z_c(u)))\overline{h(B_j(z_c(u)))}.
\]
Expanding the square and subdividing the integral gives
\[
 \|\mathscr T_t^nh\|_2^2
 =b^{-2n-2m}\sum_{i,j=0}^{b^n-1}\sum_{c=0}^{b^{2m}-1}
 \int_0^1 e^{i\Psi_{i,j,c}(u)}A_{i,j,c}(u)\,du.
\]
Since \(\|h\|_\infty\le H\) and \(\|h'\|_\infty\le tH\), we have
\(\|A_{i,j,c}\|_\infty\le H^2\). Also,
\[
\left|\frac{d}{du}B_i(z_c(u))\right|=b^{-n-2m}.
\]
Hence,
\[
\|A_{i,j,c}-A_{i,j,c}(0)\|_\infty
\le2H^2t\,b^{-n-2m}\le C_bH^2t^{1-\lambda/\alpha-1/8}
\le C_bH^2t^{-9/8}.
\]
The weights $b^{-2n-2m}$ sum to $1$. Replacing each $A_{i,j,c}(u)$ by $A_{i,j,c}(0)$ therefore changes the weighted sum of integrals by at most $C_bH^2t^{-9/8}$.

Set $T=ta^nb^{-5m}$ and, for each triple, let
$\psi=\Psi_{i,j,c}/T$. This is a real phase. By periodicity,
\[
 P_n(B_i(x))=\sum_{l=1}^n a^{n-l}\varphi((i+x)b^{-l}).
\]
Differentiating twice gives
\[
 (P_n\circ B_i)''(x)
 =\sum_{l=1}^n a^{n-l}b^{-2l}\varphi''((i+x)b^{-l})
 =a^n\sum_{l=1}^n\frac{\varphi''((i+x)b^{-l})}{Q_2^l}
 =a^n\ell_{n,i}(x).
\]
Since \(z_c'(u)=b^{-2m}\) and \(z_c''=0\), we obtain
\[
\Psi_{i,j,c}''(u)
=tb^{-4m}\bigl((P_n\circ B_i)''(z_c(u))
-(P_n\circ B_j)''(z_c(u))\bigr).
\]
Then, using \(ta^nb^{-4m}/T=b^m\) yields
\[
\psi''(u)=b^m\bigl(\ell_{n,i}(z_c(u))-\ell_{n,j}(z_c(u))\bigr).
\]
Since $bQ_2=ab^3$, we have $\|\ell_{n,j}'\|_\infty\le(2\pi)^3/(ab^3-1)$. Consequently,
\[
 \|\psi''-\psi''(0)\|_\infty
 \le\frac{2(2\pi)^3}{ab^3-1}b^{-m}\le C_bb^{-m}.
\]
Because $a\ge b^{-1/6}$, one can choose \(C_b\) and a threshold above which the bound is at most $1$, both independently of $a$. If
$|\ell_{n,i}(z_c(0))-\ell_{n,j}(z_c(0))|>2b^{-m}$, then $|\psi''(0)|>2$, and thus $|\psi''(u)|\ge1$ on $[0,1]$. Moreover,
\[
 T\ge t^{1-\lambda-5/16}\ge t^{3/16}.
\]
Therefore, the second-derivative van der Corput estimate gives
\[
\left|\int_0^1e^{i\Psi_{i,j,c}(u)}\,du\right|
\le C_bT^{-1/2}\le C_bt^{-3/32}
\]
for each such triple.

Let $\mathscr B$ consist of the remaining triples, for which
$|\ell_{n,i}(z_c(0))-\ell_{n,j}(z_c(0))|\le2b^{-m}$. For fixed \(j,c\), apply \eqref{eq:fixed-tree} to the interval
\[
I=\bigl[\ell_{n,j}(z_c(0))-2b^{-m},\ 
\ell_{n,j}(z_c(0))+2b^{-m}\bigr]
\]
of length \(4b^{-m}\). Since \(4^{\gamma_b}\) is absorbed into
\(C_b\), we obtain
\[
\#\{0\le i<b^n:(i,j,c)\in\mathscr B\}
\le C_bb^n(b^{-m\gamma_b}+\rho_b^n).
\]
Summing over $0\le j<b^n$ and $0\le c<b^{2m}$ yields
\[
 b^{-2n-2m}\#\mathscr B\le C_b(b^{-m\gamma_b}+\rho_b^n).
\]
For these triples, $\left|\int_0^1e^{i\Psi_{i,j,c}(u)}\,du\right|\le1$. Multiplying by $|A_{i,j,c}(0)|\le H^2$ and adding the replacement error gives
\[
 \|\mathscr T_t^nh\|_2^2
 \le C_bH^2\left(t^{-3/32}+t^{-\gamma_b/16}
       +t^{-\lambda|\log\rho_b|/|\log a|}+t^{-9/8}\right),
\]
where $|\log\rho_b|=2\gamma_b\log b$ and $\lambda\ge2\alpha$, so the third term decays at least as fast as $t^{-4\gamma_b}$. Since $\gamma_b<1$ and $2\delta_b=\gamma_b/16$, this proves \eqref{eq:fixed-L2}. Since \(a\ge b^{-1/6}\), the constants arising from the floor functions are bounded in terms
of \(b\).
\end{proof}

The iteration in the proof of Theorem~\ref{thm:near-one-W}
requires control of both the supremum norm and the derivative. We split the iterates into
three blocks. The first gives $L^2$ decay, the second converts
it into a supremum bound by averaging, and the third controls
the derivative at the new frequency.

\begin{lemma}\label{lem:fixed-C1}
There is $T_b\ge1$ such that, if $0<\alpha\le1/6$, $6\alpha\le\beta\le1$, and $t\ge T_b$, then $n_\beta(t)=\lfloor\beta\log t/|\log a|\rfloor$ satisfies
\begin{equation}\label{eq:fixed-C1}
 \|\mathscr T_t^{n_\beta(t)}h\|_{1,ta^{n_\beta(t)}}
 \le t^{-\delta_b/2}\|h\|_{1,t}.
\end{equation}
\end{lemma}
\begin{proof}
Set $K=2\pi/(q-1)$.
Let $n_j=\lfloor j\beta\log t/(3|\log a|)\rfloor$
for $j=1,2,3$, and put $u=\mathscr T_t^{n_1}h$,
$v=\mathscr T_t^{n_2}h$, and $H=\|h\|_{1,t}$. By Lemma~\ref{lem:fixed-L2} with $\lambda=\beta/3$, we have $\|u\|_2^2\le C_bt^{-2\delta_b}H^2$. Since \(\|u\|_\infty\le H\), it follows from \eqref{eq:fixed-derivative} that
\[
\|u'\|_\infty
\le Kt a^{n_1}\|h\|_\infty+b^{-n_1}\|h'\|_\infty
\le (K+1)tH.
\]
Hence,
\[
\Lip(|u|^2)\le2\|u\|_\infty\|u'\|_\infty\le2(K+1)tH^2.
\]
Since $v=\mathscr T_{ta^{n_1}}^{n_2-n_1}u$, $b^{-(n_2-n_1)}\le b t^{-\beta/(3\alpha)}$ and $\beta\ge6\alpha$, by \eqref{eq:fixed-operators} and \eqref{eq:fixed-averaging} we can estimate
\begin{align*}
 \|v\|_\infty^2
 \le\|\mathscr U^{n_2-n_1}(|u|^2)\|_\infty
 \le\|u\|_2^2+2(K+1)t b^{-(n_2-n_1)}H^2
 \le C_bt^{-2\delta_b}H^2.
\end{align*}
For $r=n_3-n_2$, one has $\mathscr T_t^{n_3}h=\mathscr T_{ta^{n_2}}^rv$. Applying \eqref{eq:fixed-derivative} to \(v=\mathscr T_t^{n_2}h\)
gives
\[
\|v'\|_\infty
\le Kt a^{n_2}\|h\|_\infty+b^{-n_2}\|h'\|_\infty
\le t a^{n_2}H(K+q^{-n_2}).
\] 
Then, applying \eqref{eq:fixed-derivative} to
\(\mathscr T_{ta^{n_2}}^rv\) yields
\[
\|\mathscr T_t^{n_3}h\|_{1,ta^{n_3}}
\le(1+K)\|v\|_\infty
+\frac{b^{-r}\|v'\|_\infty}{ta^{n_3}}\le (1+K)\|v\|_\infty+Kq^{-r}H+q^{-n_3}H.
\]
The floor inequalities imply
\[
 q^{-r}\le q t^{-\beta(1/\alpha-1)/3}\le q t^{-5/3}\quad\text{and}\quad q^{-n_3}\le q t^{-5}.
\]
Since \(\delta_b<1/16\), both \(t^{-5/3}\) and \(t^{-5}\) are smaller
than \(t^{-\delta_b}\) for large \(t\), so these terms are absorbed
into \(C_b t^{-\delta_b}H\). Because $K=(2\pi)/(q-1)\le2\pi/(b^{5/6}-1)$, we can enlarge \(C_b\) if necessary and
raise the threshold \(T_b\), still depending only on $b$, to absorb \(C_b t^{-\delta_b}\) into \(t^{-\delta_b/2}\) and obtain \eqref{eq:fixed-C1}.
\end{proof}

\begin{proof}[Proof of Theorem~\ref{thm:near-one-W}]
Let $J\ge1$ satisfy $6\alpha J\le1$, and take $t\ge T_b^J$. Put $t_0=t$. For $j=0,\ldots,J-1$, define
\[
 \beta_j=(J-j)^{-1},\quad
 s_j=\left\lfloor\frac{\beta_j\log t_j}{|\log a|}\right\rfloor\quad\text{and}\quad t_{j+1}=t_j a^{s_j}.
\]
By the definition of \(s_j\),
\[
a^{s_j}\ge a^{\beta_j\log t_j/|\log a|}
=t_j^{-\beta_j},
\]
which implies \(t_{j+1}=t_j a^{s_j}\ge t_j^{1-\beta_j}\). Hence, induction yields
\(t_j\ge t^{1-j/J}\). Thus $t_j\ge t^{1/J}\ge T_b$ for $j<J$, and $6\alpha\le1/J\le\beta_j\le1$. Lemma~\ref{lem:fixed-C1} therefore applies with $t=t_j$ for every $0\le j<J$.

For $0\le j\le J$, set $S_j=\sum_{i=0}^{j-1}s_i$, with $S_0=0$, and write $S=S_J$. Then $t_j=ta^{S_j}$, and \eqref{eq:fixed-composition} gives $\mathscr T_t^{S_{j+1}}=\mathscr T_{t_j}^{s_j}\mathscr T_t^{S_j}$. Consequently, for $0\le j<J$ and $h\in C^1([0,1],\mathbb C)$,
\[
 \|\mathscr T_t^{S_{j+1}}h\|_{1,t_{j+1}}
 \le t_j^{-\delta_b/2}\|\mathscr T_t^{S_j}h\|_{1,t_j}.
\]
Iterating this inequality yields
\begin{align*}
 \|\mathscr T_t^Sh\|_\infty
 \le\prod_{j=0}^{J-1}t_j^{-\delta_b/2}\|h\|_{1,t}
 \le t^{-\frac{\delta_b}{2}\sum_{j=0}^{J-1}(1-j/J)}\|h\|_{1,t}
 =t^{-p_J}\|h\|_{1,t},
\end{align*}
where $p_J=\delta_b(J+1)/4$.

Write $W=W_{a,b}$. For every integer $S\ge0$, it follows from \eqref{eq:cell} that
\[
 \int_0^1e^{itW(x)}h(x)\,dx
 =\int_0^1 e^{ita^SW(x)}\mathscr T_t^Sh(x)\,dx.
\]
For a smooth real function $g$ with $\Lip(g)\le K_0$, take $h=e^{itg}$, so that $\|h\|_{1,t}\le1+K_0$. Since
\(|e^{ita^SW(x)}|=1\), the identity above and the bound on
\(\mathscr T_t^Sh\) give
\[
\left|\int_0^1e^{it(W(x)+g(x))}\,dx\right|
\le\|\mathscr T_t^Sh\|_\infty
\le t^{-p_J}(1+K_0).
\]
For a real Lipschitz function $g$ with $\Lip(g)\le K_0$,
extend \(g\) to \(\mathbb R\) by setting \(g(x)=g(0)\) for \(x<0\)
and \(g(x)=g(1)\) for \(x>1\). For \(\varepsilon>0\), convolve this
extension with a nonnegative smooth mollifier supported in
\([-\varepsilon,\varepsilon]\). The resulting smooth functions
\(g_\varepsilon\) satisfy \(\Lip(g_\varepsilon)\le K_0\) and
\(\|g_\varepsilon-g\|_\infty\le K_0\varepsilon\). Hence,
\[
\left|e^{it(W+g_\varepsilon)}-e^{it(W+g)}\right|
\le|t|\,|g_\varepsilon-g|
\le|t|K_0\varepsilon\to0
\]
uniformly, so the bound for \(g_\varepsilon\) passes to the limit
and gives the same decay for \(g\).
The case \(t<0\) follows by taking complex conjugates, since the
absolute value of the integral is unchanged. On the remaining bounded range of frequencies the integral has
modulus at most $1$, so increasing the constant gives the same
estimate with $(1+|t|)^{-p_J}$ for all $t\in\mathbb R$.
Therefore, there is a constant $C_{a,b,J,K_0}$ independent of $t$, $g$, and
\(\varepsilon\) such that
\begin{equation}\label{eq:near-one-decay}
 \left|\int_0^1 e^{it(W(x)+g(x))}\,dx\right|
 \le C_{a,b,J,K_0}(1+|t|)^{-p_J}.
\end{equation}

Set
 $J_b=\left\lceil8/\delta_b\right\rceil$ and $\alpha_b=(6J_b)^{-1}$.
If \(0<\alpha\le\alpha_b=(6J_b)^{-1}\), then
\(6\alpha J_b\le1\). Also, we have
\[
p_{J_b}
\ge\frac{\delta_b(8/\delta_b+1)}4
=2+\frac{\delta_b}{4}>2.
\]
By Lemma~\ref{lem:states}, every $g_\omega$ has Lipschitz constant at most $K_0=2\pi/(q-1)$. Fourier inversion applied to \eqref{eq:near-one-decay}, with $J=J_b$, gives bounded continuous densities $p_\omega$ for the image measures $(W+g_\omega)_*(\mathscr L^1|_{[0,1]})$, with
\[
 \|p_\omega\|_\infty
 \le\frac{C_{a,b,J_b,K_0}}{2\pi}
 \int_{\mathbb R}(1+|t|)^{-p_{J_b}}\,dt=:M<\infty.
\]
Hence, $Q(r)\le2Mr$, and $\lim_{r\to0}\log Q(r)/\log r\ge1$. By Theorem~\ref{thm:concentration}, $\dimA\Gamma_W\le2-\alpha$. Together with Lemma~\ref{lem:local-box}, this proves equality.

For $b=2$, we have $d_2=\sqrt2$ and $N_2=10$, giving
\[
 \delta_2=\frac{-\log(1023/1024)}{320\log4}>2\cdot10^{-6}.
\]
Indeed, $-\log(1-1/1024)>1/1024$ and $\log4<1.4$. Taking $J=2000000$ gives $6\alpha J\le1$ and $p_J>1$ whenever $0<\alpha\le1/12000000$. Thus the bound in \eqref{eq:near-one-decay} is again integrable, and the same density and dimension estimates prove the conclusion for $b=2$ and $2^{-1/12000000}\le a<1$. The conclusions for both Assouad spectra and quasi-Assouad dimension follow from Theorem~\ref{thm:original}.
\end{proof}

\section{An affine representation and the slice formula}\label{sec:affine}
In this section, write $T=T_{a,b}$ and
 $K=\{(x,T(x)):0\le x\le1/2\}$.
The evenness and periodicity of $T$ give
\begin{equation}\label{eq:reflection}
 \Gamma_T=K\cup J(K)\quad\text{and}\quad J(x,y)=(1-x,y).
\end{equation}

Reflection preserves dimensions and maps lines to lines, so
it suffices to establish the slice formula for $K$. To apply
\cite[Theorem~4.1]{ABK}, we first verify the geometric conditions
on an iterate of the affine system and then identify its
Furstenberg directions.

For $0\le j<b$, put $\epsilon_j=(-1)^j$ and $c_j=\lceil j/2\rceil/b$, and define $F_j:\mathbb R^2\to\mathbb R^2$ and its linear part $A_j$ by
\begin{equation}\label{eq:maps}
 F_j(u,v)=\left(c_j+\frac{\epsilon_j u}{b},
 c_j+\frac{\epsilon_j u}{b}+av\right)\quad\text{and}\quad
 A_j=\begin{pmatrix}\epsilon_jb^{-1} &0\\ \epsilon_jb^{-1}&a\end{pmatrix}.
\end{equation}
For a finite word $w=w_1\cdots w_n$ over $\{0,\ldots,b-1\}$, let $F_w=F_{w_1}\circ\cdots\circ F_{w_n}$ and $A_w=A_{w_1}\cdots A_{w_n}$.

\begin{lemma}\label{lem:geometry}
The maps in \eqref{eq:maps} satisfy $K=\bigcup_{j=0}^{b-1}F_j(K)$. For every \(n\ge1\), the horizontal projections of the pieces
\(F_w(K)\), \(|w|=n\), partition \([0,1/2]\) into \(b^n\)
intervals of length \(b^{-n}/2\) with disjoint interiors. There is $C\ge1$ such that the singular values $\sigma_1(A_w)\ge\sigma_2(A_w)$ satisfy
\begin{equation}\label{eq:singular}
 a^n\le\sigma_1(A_w)\le Ca^n\quad\text{and}\quad
 C^{-1}b^{-n}\le\sigma_2(A_w)\le b^{-n}
\end{equation}
for every word of length $n$. There exists \(m\ge1\) such that the level-\(m\) maps
\(\{F_w:|w|=m\}\) form a contractive affine iterated function
system with attractor \(K\) and satisfy the bounded neighborhood
condition.
\end{lemma}
\begin{proof}
For $u\in[0,1/2]$, the point $x=c_j+\epsilon_j u/b$ ranges over $[(2b)^{-1}j,(2b)^{-1}(j+1)]$. Since $bc_j\in\mathbb Z$ and $T$ is even and periodic, $T(bx)=T(u)$. Also, $\dist(x,\mathbb Z)=x$ for $[0,1/2]$, so
\[
 T\left(c_j+\frac{\epsilon_j u}{b}\right)
 =c_j+\frac{\epsilon_j u}{b}+aT(u).
\]
This proves the graph identity \(K=\bigcup_{j=0}^{b-1}F_j(K)\).
By iterating the identity,
\[
K=\bigcup_{|w|=n}F_w(K).
\]
Since each \(F_j\) maps the horizontal coordinate \(u\) to
\(c_j+\epsilon_j ub^{-1}\), induction on \(n\) shows that the
horizontal projections of \(F_w(K)\), \(|w|=n\), are intervals of
length \(b^{-n}/2\) with disjoint interiors and union
\([0,1/2]\).

Write $\eta_w=\prod_{j=1}^n\epsilon_{w_j}$. Induction on \(n\)
yields
\begin{equation}\label{eq:products}
 A_w=\begin{pmatrix}\eta_w b^{-n}&0\\ s_w&a^n\end{pmatrix}\quad\text{and}\quad
 \frac{s_w}{a^n}=\sum_{k=1}^n q^{-k}\prod_{j=n-k+1}^{n}\epsilon_{w_j}.
\end{equation}
In particular, $|s_w|\le (q-1)^{-1}a^n$. Since $b^{-n}\le a^n$, the operator norm satisfies
\[
 a^{2n}\le\|A_w\|^2\le b^{-2n}+s_w^2+a^{2n}
 \le((q-1)^{-2}+2)a^{2n}.
\]
Together with $|\det A_w|=a^nb^{-n}$ and $\sigma_1(A_w)\sigma_2(A_w)=|\det A_w|$, this proves \eqref{eq:singular} with $C=((q-1)^{-2}+2)^{1/2}$. This also gives domination since
\[
\frac{\sigma_2(A_w)}{\sigma_1(A_w)}
=\frac{a^nb^{-n}}{\sigma_1(A_w)^2}
\le\frac{a^nb^{-n}}{a^{2n}}
=q^{-n}.
\] Choose $m\ge1$ with $Ca^m<1$. The level-$m$ maps are Euclidean contractions and have the same invariant compact set $K$.

We verify the bounded neighborhood condition of \cite[Section~2.5]{ABK} for this iterate. For a nonempty word $w$ whose length is divisible by $m$, let $w^-$ be obtained by deleting its last $m$ letters, and put $A_{\varnothing}=I$. For $z\in K$ and $r>0$, set
\[
 \Phi(z,r)=\{F_w:|w|\in m\mathbb N,\ \sigma_2(A_w)\le r<\sigma_2(A_{w^-}),\ F_w(K)\cap B(z,r)\ne\varnothing\}.
\]
If $F_w\in\Phi(z,r)$ and $n=|w|$, then \eqref{eq:singular} implies
\[
 C^{-1}b^{-n}\le r<b^{-n+m}\quad\text{and}\quad
 \log_br^{-1}-\log_b C\le n<\log_br^{-1}+m.
\]
For each such length \(n\), the horizontal projection of \(B(z,r)\)
is an interval of length \(2r\). By the partition property proved above, it
meets at most \(4rb^n+2\) of the level-\(n\) intervals of length
\(b^{-n}/2\). Since \(r<b^{-n+m}\), this is less than
\(4b^m+2\). Consequently,
\[
 \#\Phi(z,r)\le(\lceil\log_b C\rceil+m+1)(4b^m+2).
\]
Distinct words, including words of different lengths, have distinct horizontal projection intervals and hence define distinct affine maps. Thus the level-$m$ system satisfies the bounded neighborhood condition.
\end{proof}

We write $V_t=\operatorname{span}(1,t)$ and $V_\infty=\operatorname{span}(0,1)$. Define the compact set
\[
 \widehat E=\left\{\sum_{k=1}^{\infty}d_kq^{-k}:d_k\in\{-1,1\}\right\}.
\]
The forward and backward Furstenberg directions of a dominated matrix system are defined as the images of rank-one limits of scalar multiples of products of the matrices and their inverses, respectively, as in \cite[Section~2.4]{ABK}.

\begin{lemma}\label{lem:directions}
For the system in Lemma~\ref{lem:geometry}, the forward directions form $\{V_\infty\}$ and the backward directions form $\{V_t:t\in \widehat E\}$. For every $t\in \widehat E$ and $n\ge1$, there is a word $w$ of length $n$ such that
\[
 \left|t+s_wa^{-n}\right|\le (q-1)^{-1}q^{-n}.
\]
Every orthogonal projection of $K$ onto a line is a nondegenerate interval.
\end{lemma}
\begin{proof}
By \eqref{eq:products},
\[
 a^{-n}A_w=\begin{pmatrix}\eta_wq^{-n}&0\\ s_wa^{-n}&1\end{pmatrix}\quad\text{and}\quad |s_w|a^{-n}\le (q-1)^{-1}.
\]
These matrices have norms between $1$ and $C$, where \(C\) is the
constant from Lemma~\ref{lem:geometry}. Since \(q^{-n}\to0\), the first row of \(a^{-n}A_w\) tends to zero,
so every accumulation point has rank one and vertical image.
Therefore, every nonzero rank-one limit of scalar multiples of the
\(A_w\) has image \(V_\infty\). Since these normalised matrices are bounded, at least one such limit exists.

For inverse products,
\[
 \eta_wb^{-n}A_w^{-1}
 =\begin{pmatrix}1&0\\ -s_wa^{-n}&\eta_wq^{-n}\end{pmatrix}.
\]
Both signs occur among the \(\epsilon_j\). Given
\(d_1,\ldots,d_n\in\{-1,1\}\), choose each digit \(w_r\)
independently so that
$\epsilon_{w_n}=-d_1$ and 
$\epsilon_{w_{n-k+1}}=d_{k-1}d_k$ for $2\le k\le n$.
Since \(\epsilon_j=(-1)^j\) and each constraint prescribes only the
parity of \(w_r\), such a choice is possible. Then \eqref{eq:products} gives $-s_wa^{-n}=\sum_{k=1}^n d_kq^{-k}$. Every such finite sum extends to an element of $\widehat E$, and, conversely, for $t=\sum_{k=1}^{\infty}d_kq^{-k}\in \widehat E$, this choice gives
\[
 \left|t+s_wa^{-n}\right|
 \le\sum_{k=n+1}^{\infty}q^{-k}=(q-1)^{-1}q^{-n}.
\]
Thus the accumulation points of $-s_wa^{-n}$ are exactly $\widehat E$. The inverse matrix formula therefore gives the backward directions $\{V_t:t\in \widehat E\}$. The same argument applies when $n$ is restricted to multiples of the fixed iterate length, so the iterate has the same forward and backward directions.

The set $K$ is connected. If it were contained in a line, then $T(0)=0$ and $T\ge0$ would imply $T(x)=cx$ on $[0,1/2]$ for some $c\ge0$. The first branch identity $T(u/b)=u/b+aT(u)$ would give $c(1-q)=1$, which is impossible. A linear projection of a connected compact set is a compact interval. A constant projection would put $K$ inside a line, so every orthogonal projection is a nondegenerate interval.
\end{proof}

\begin{proof}[Proof of Theorem~\ref{thm:slices}]
By Lemma~\ref{lem:geometry}, the maps defining $K$ have a fixed contractive iterate that is dominated and satisfies the bounded neighborhood condition, and hence the weak bounded neighborhood condition. The horizontal projection of $K$ is $[0,1/2]$, so $\dimH K\ge1$. By Lemma~\ref{lem:directions}, the forward and backward Furstenberg directions are $\{V_\infty\}$ and $\{V_t:t\in \widehat E\}$, respectively. For every $t\in \widehat E$, the orthogonal projection of $K$ onto $V_t^\perp$ is a nondegenerate interval and therefore has Hausdorff dimension $1$. Thus, \cite[Theorem~4.1]{ABK} gives
\begin{equation}\label{eq:slice-K}
 \begin{aligned}
 \dimA K&=1+\max_{p\in K,\,t\in \widehat E}\dimH(K\cap(p+V_t))
 =1+\max_{p\in K,\,V\in\RP\setminus\{V_\infty\}}\dimA(K\cap(p+V)).
 \end{aligned}
\end{equation}
If a nonvertical line $\ell$ meets $K$, write $\ell=p+V$ for $p\in K$ and $V\ne V_\infty$. Then
\eqref{eq:slice-K} yields
\[
\dimH(K\cap\ell)\le\dimA(K\cap\ell)\le\dimA K-1.
\]
Lines missing $K$ give the empty slice. If \(\ell\) is vertical, the slice is empty or a singleton, hence has dimension
\(0\), and the same bound holds because \(\dimA K\ge1\).

With \eqref{eq:reflection}, the finite stability and reflection
invariance of the Assouad dimension give
\(\dimA\Gamma_T=\dimA K\). Moreover, for every affine line \(\ell\),
\[
 \Gamma_T\cap\ell=(K\cap\ell)\cup J(K\cap J(\ell)),
\]
so the same two properties imply
\begin{equation}\label{eq:slice-Gamma-upper}
 \dimH(\Gamma_T\cap\ell)\le\dimA(\Gamma_T\cap\ell)\le\dimA K-1.
\end{equation}
Choose \(\ell_0\) attaining the first maximum in \eqref{eq:slice-K},
so \(\dimH(K\cap\ell_0)=\dimA K-1\). Since
\(K\cap\ell_0\subset\Gamma_T\cap\ell_0\), monotonicity yields
\[
 \dimH(\Gamma_T\cap\ell_0)
 \le\dimA(\Gamma_T\cap\ell_0)
 \le\dimA K-1
 =\dimH(K\cap\ell_0)
 \le\dimH(\Gamma_T\cap\ell_0),
\]
so all terms are equal. Therefore,
\[
 \dimH(\Gamma_T\cap\ell_0)=\dimA(\Gamma_T\cap\ell_0)=\dimA K-1.
\]
Since \(\dimA\Gamma_T=\dimA K\), the line \(\ell_0\)
attains both maxima in~\eqref{eq:slice-main}.
\end{proof}

\section{Takagi dimensions for large amplitudes
and critical Hausdorff measures}\label{sec:near-one-T}

To prove Theorem~\ref{thm:near-one-T}, we use the slice formula
from Section~\ref{sec:affine} to reduce the upper bound for
$\dimA\Gamma_T$ to a bound on the dimensions of line slices.
For this purpose it suffices to control occupation densities
under linear perturbations of the rescaled Takagi function.
We obtain a density estimate that holds uniformly over all
perturbations with a prescribed Lipschitz bound. Combining this
estimate with the corresponding results of Section~\ref{sec:large-W},
we derive the critical Hausdorff measure estimates for both families
of graphs in Proposition~\ref{prop:critical-measures}.

Let $b\ge2$ be an integer and $b^{-1}<a<1$. Write $\alpha=-\log_ba$. For $0\le v\le1$, define
\[
 F(v)=2T_{a,b}\left(\frac{v}{2}\right).
\]
The dilation $(x,y)\mapsto(2x,2y)$ maps the graph $K$ defined in Section~\ref{sec:affine} onto the graph of $F$ and preserves the slopes of lines.
For $0\le j<b$, define $S_b(v)=bv-j$ on $[jb^{-1},(j+1)b^{-1}]$ when $j$ is even, and $S_b(v)=j+1-bv$ there when $j$ is odd. Its inverse branches are
\[
 \tau_j(v)=\begin{cases}(j+v)b^{-1},&j \ \text{is even},\\(j+1-v)b^{-1},&j\ \text{is odd}.\end{cases}
\]
Evenness and periodicity of $T_{a,b}$ give
\begin{equation}\label{eq:folded-T}
 F(v)=v+aF(S_b(v)).
\end{equation}
For $n\ge1$, put $Q_n=\sum_{k=0}^{n-1}a^kS_b^k$, and set $Q_0=0$. For a word $w=j_1\cdots j_n$ over $\{0,\ldots,b-1\}$, write $\tau_w=\tau_{j_1}\circ\cdots\circ\tau_{j_n}$ and $\varepsilon_j=(-1)^j$. Since $S_b^k\circ\tau_w=\tau_{j_{k+1}}\circ\cdots\circ\tau_{j_n}$ for $0\le k<n$, the function $Q_n\circ\tau_w$ is affine and
\begin{equation}\label{eq:folded-slopes}
 \zeta_w=a^{-n}(Q_n\circ\tau_w)'
 =\sum_{l=1}^n q^{-l}\prod_{r=n-l+1}^n\varepsilon_{j_r}
 \quad\text{and}\quad |\zeta_w|\le (q-1)^{-1}.
\end{equation}
For $r>0$, define the proportion of close pairs by
\[
 P_n(r)=b^{-2n}\#\{(w,z):|w|=|z|=n,\ |\zeta_w-\zeta_z|\le r\}.
\]

\begin{lemma}\label{lem:folded-tree}
Suppose either $b=2$ and $8/9\le a<1$, or $b\ge3$ and $6/7\le a<1$. Put $p_b=\lceil b/2\rceil/b$,
\[
 c_b=\begin{cases}2\log2/3,&b=2,\\-\log\bigl(p_b^2+(1-p_b)^2\bigr),&b\ge3,\end{cases}
\]
and $\gamma=c_b/\log q$. Then $0<\gamma<1$, and there is a constant $C>0$ such that, for every $n\ge1$ and $r>0$,
\begin{equation}\label{eq:folded-tree}
 P_n(r)\le C(r^\gamma+q^{-\gamma n}).
\end{equation}
\end{lemma}
\begin{proof}
For \(w=j_1\cdots j_n\), set \(\sigma_0(w)=1\) and
\[
\sigma_l(w)=\prod_{r=n-l+1}^{n}\varepsilon_{j_r},
\quad 1\le l\le n,
\]
so that \(\varepsilon_{j_{n-l+1}}=\sigma_{l-1}(w)\sigma_l(w)\).
Thus the \(l\)-th entry of the cumulative sign sequence is
\(\sigma_l(w)\).

Suppose first that \(b\ge3\), so that \(q\ge18/7>2\). If two
cumulative sign sequences first differ at index \(l\), the
corresponding sums in \eqref{eq:folded-slopes} differ by at least
\[
2q^{-l}-2\sum_{k=l+1}^{\infty}q^{-k}
=\mathscr{K} q^{-l},
\]
where $\mathscr{K}=2(q-2)/(q-1)>0$. For \(0<r<\mathscr{K}/2\), choose
\(m=\min\{n,\lfloor\log_{q}(\mathscr{K}/(2r))\rfloor\}\). If two sums
differ by at most \(r\), then their cumulative signs agree in the
first \(m\) entries. Agreement of these \(m\) cumulative signs is
equivalent to agreement of the parities of the corresponding \(m\)
digits.
Put \(\chi_b=p_b^2+(1-p_b)^2=q^{-\gamma}\). 
If \(m<n\), then
\(q^{-m}\le2qr/\mathscr{K}\);
if \(m=n\), then \(\chi_b^m=q^{-\gamma n}\). At a single position, the number of ordered pairs of equal parity
is \(b^2\chi_b\), so 
\[
P_n(r)\le \chi_b^m\le C(r^\gamma+q^{-\gamma n}).
\]
For \(r\ge\mathscr{K}/2\), \(P_n(r)\le1\) and
\(r^\gamma\ge(\mathscr{K}/2)^\gamma\), so the bound holds after enlarging
\(C\) to \(\max\{C,(\mathscr{K}/2)^{-\gamma}\}\). Since $0<c_b\le\log2<\log(18/7)$, we have $0<\gamma<1$.

For $b=2$, the map $w\mapsto(\sigma_1(w),\ldots,\sigma_n(w))$ is a bijection onto $\{-1,1\}^n$. In this case, $q\ge16/9$, $(q-1)^{-1}\le9/7$, and we employ the enlarged interval $[-R,R]$ where $R=13/10$. In the inverse recursion $x\mapsto qx\pm1$, a point has two children in this interval only if
$
 |x|\le\delta=(R-1)q^{-1}\le27/160
$.
Both children of such a point have absolute value at least $2-R=7/10$. For either of these two points, every child that remains in $[-R,R]$ has the same sign as its parent and absolute value at least
$
 q(7/10)-1>27/160
$.
Thus a branching vertex is followed by two levels without branching. For $x\in\mathbb R$ and $m\ge0$, let
\[
 \mathscr B_m(x)=\left\{(\sigma_1,\ldots,\sigma_m)\in\{-1,1\}^m:
 \left|q^kx-\sum_{l=1}^kq^{k-l}\sigma_l\right|\le R\text{ for }0\le k\le m\right\}.
\]
In every block of three consecutive levels there are at most
two choices, so
$\#\mathscr B_m(x)\le2^{\lceil m/3\rceil}$.
Fix $0<r<1/70$, and choose $m=\min\{n,\lfloor\log_{q}(1/(70r))\rfloor\}$. If $|\zeta_w-x|\le r$, then, for $0\le k\le m$,
\[
 \left|q^kx-\sum_{l=1}^kq^{k-l}\sigma_l(w)\right|
 \le q^kr+\left|\sum_{l=k+1}^nq^{k-l}\sigma_l(w)\right|
 \le\frac{1}{70}+(q-1)^{-1}\le R.
\]
Therefore, the first $m$ signs of $w$ belong to $\mathscr B_m(x)$. Since each sign prefix has $2^{n-m}$ extensions, we obtain
\[
 2^{-n}\#\{w:|w|=n,\ |\zeta_w-x|\le r\}
 \le2^{-m}\#\mathscr B_m(x)
 \le2^{2/3}2^{-2m/3}.
\]
With $\gamma=2\log2/(3\log q)$, one has $2^{-2m/3}=q^{-\gamma m}$. If $m<n$, then $q^{-m}\le70qr$; if $m=n$, retain $q^{-\gamma n}$. Averaging the interval estimate over $x=\zeta_z$ yields
\[
 \begin{aligned}
 P_n(r)=2^{-n}\sum_{|z|=n}2^{-n}\#\{w:|w|=n,\ |\zeta_w-\zeta_z|\le r\}
 \le C(r^\gamma+q^{-\gamma n}).
 \end{aligned}
\]
For \(r\ge1/70\), \(P_n(r)\le1\) and
\(r^\gamma\ge70^{-\gamma}\), so the bound holds after enlarging
\(C\) to \(\max\{C,70^\gamma\}\). Finally, $(16/9)^3>4$ gives $0<\gamma<1$.
\end{proof}

For $t>0$, $h\in C^1([0,1],\mathbb C)$ and $n\ge0$, define
\[
 \mathscr A_t^nh(v)=b^{-n}\sum_{|w|=n}e^{itQ_n(\tau_w(v))}h(\tau_w(v))\quad\text{and}\quad \mathscr V^nh(v)=b^{-n}\sum_{|w|=n}h(\tau_w(v)).
\]
The images $\tau_w([0,1])$ are the grid intervals of length $b^{-n}$, and $|\tau_w'|=b^{-n}$. For $n,r\ge0$, the identity $Q_{n+r}=Q_n+a^nQ_r\circ S_b^n$, direct substitution and the Cauchy--Schwarz inequality give \eqref{eq:fixed-composition} and \eqref{eq:fixed-operators} with $\mathscr T,\mathscr U$ replaced by $\mathscr A,\mathscr V$. Moreover, by \eqref{eq:folded-slopes} we have
\begin{equation}\label{eq:folded-derivative}
 \|(\mathscr A_t^nh)'\|_\infty
 \le (q-1)^{-1}ta^n\|h\|_\infty+b^{-n}\|h'\|_\infty.
\end{equation}

Expanding $|\mathscr A_t^n h|^2$ produces an affine phase for
each pair of branches, with frequency $ta^n(\zeta_w-\zeta_z)$.
Lemma~\ref{lem:folded-tree} controls the proportion of pairs
with small frequency. For the remaining pairs we exploit
cancellation in the average over inverse branches.

\begin{lemma}\label{lem:folded-averaging}
For an integer $r\ge0$, set $M=b^r$. For $A\in C^1([0,1],\mathbb C)$ and $|\xi|\le M/4$, there is an absolute constant $C>0$ such that
\begin{equation}\label{eq:folded-averaging}
 \|\mathscr V^r(e^{i\xi(\cdot)}A)\|_\infty
 \le C\left(\|A\|_\infty+\int_0^1|A'|\right)\min\{1,|\xi|^{-1}\}.
\end{equation}
At $\xi=0$, the last factor is interpreted as $1$.
\end{lemma}
\begin{proof}
For $\xi=0$, the result follows from $\|\mathscr V^rA\|_\infty\le\|A\|_\infty$. Suppose that $0<|\xi|\le M/4$. The map \(S_b^r\) is continuous; its first branch increases from
\(0\) to \(1\), and adjacent branches have opposite orientations. In grid order, its inverse branches are $(j+v)/M$ for even $j$, and $(j+1-v)/M$ for odd $j$.

Fix $v\in[0,1]$ and choose a nonempty parity class. List the values of the corresponding inverse branches at $v$ as $x_0<\cdots<x_{N-1}$, so $x_{l+1}-x_l=2/M$. For $0\le k<N$, put $S_k=\sum_{l=0}^ke^{i\xi x_l}$. The geometric-sum formula gives
\[
 \max_{0\le k<N}|S_k|
 \le\min\left\{M,\frac{2}{|1-e^{2i\xi/M}|}\right\}
 \le CM\min\{1,|\xi|^{-1}\}.
\]
By summation by parts,
\[
\sum_{l=0}^{N-1}e^{i\xi x_l}A(x_l)
=S_{N-1}A(x_{N-1})
+\sum_{k=0}^{N-2}S_k\bigl(A(x_k)-A(x_{k+1})\bigr),
\]
which yields
\[
\begin{aligned}
\left|\sum_{l=0}^{N-1}e^{i\xi x_l}A(x_l)\right|
\le \max_{0\le k<N}|S_k|
\left(\|A\|_\infty+\sum_{l=0}^{N-2}|A(x_{l+1})-A(x_l)|\right).
\end{aligned}
\]
Adding the bounds for the two parity classes and dividing by $M$ proves \eqref{eq:folded-averaging}. Since the bound is independent of the sizes of the parity classes, it also holds when $M$ is odd.
\end{proof}

\begin{lemma}\label{lem:folded-Fourier}
Suppose \eqref{eq:folded-tree} holds with $0<\gamma<1$, and put $d=\gamma(1-\alpha)/2$. If
\begin{equation}\label{eq:folded-criterion}
 \alpha(2-\alpha)<d,
\end{equation}
then, for each $0\le K_0<\infty$, there exist $p>1$ and
$C_{K_0}>0$ such that every real Lipschitz function $g$ on
$[0,1]$ with $\Lip(g)\le K_0$ satisfies
\[
 \left|\int_0^1 e^{it(F(v)+g(v))}\,dv\right|
 \le C_{K_0}(1+|t|)^{-p},
 \quad t\in\mathbb R.
\]
\end{lemma}
\begin{proof}
Choose $\eta>0$ so that $\beta=\alpha(2-\alpha+\eta)<d$.
In the operator estimates below, $C$ denotes a positive
constant depending only on $a,b,\alpha,\gamma,\eta$ and
may change from line to line. The final constant $C_{K_0}$
may also depend on $K_0$. Let $t>0$ be large and $h\in C^1([0,1],\mathbb C)$. Set
\[
 n=\lfloor\log_bt\rfloor\quad\text{and}\quad r=\lfloor(1-\alpha+\eta)\log_bt\rfloor,
\]
and write $t_1=ta^n$, $t_2=ta^{n+r}$, $u=\mathscr A_t^nh$ and $H=\|h\|_{1,t}$.
Expanding the square and applying $\mathscr V^r$ yields
\[
 \mathscr V^r(|u|^2)=b^{-2n}\sum_{|w|=|z|=n}
 \mathscr V^r\left(e^{it(Q_n\circ\tau_w-Q_n\circ\tau_z)}
 (h\circ\tau_w)\overline{h\circ\tau_z}\right).
\]
Each phase is affine with frequency
\(\xi_{w,z}=t_1(\zeta_w-\zeta_z)\), and
\(|\xi_{w,z}|\le2(q-1)^{-1}t_1\le b^r/4\) whenever
\(t^\eta\ge8b(q-1)^{-1}/a\). The amplitude has supremum norm at
most \(H^2\), and its derivative has \(L^1\) norm at most
\(2bH^2\). Hence, Lemma~\ref{lem:folded-averaging} applies with
\(M=b^r\) and \(\xi=\xi_{w,z}\), giving
\[
 \|\mathscr V^r(|u|^2)\|_\infty
 \le CH^2b^{-2n}\sum_{|w|=|z|=n}
 \min\{1,|\xi_{w,z}|^{-1}\}.
\]
Group the pairs into those with $|\zeta_w-\zeta_z|\le t_1^{-1}$ and those with $2^kt_1^{-1}<|\zeta_w-\zeta_z|\le2^{k+1}t_1^{-1}$ for $k\ge0$. By \eqref{eq:folded-tree},
\[
 \begin{aligned}
 b^{-2n}\sum_{|w|=|z|=n}\min\{1,|\xi_{w,z}|^{-1}\}
 &\le P_n(t_1^{-1})+\sum_{k=0}^{\infty}2^{-k}P_n(2^{k+1}t_1^{-1})\\
 &\le C t_1^{-\gamma}\sum_{k=0}^{\infty}2^{-k(1-\gamma)}
      +Cq^{-\gamma n}\sum_{k=0}^{\infty}2^{-k}\\
 &\le C'(t_1^{-\gamma}+q^{-\gamma n}).
 \end{aligned}
\]
Both series converge because $\gamma<1$. Thus
\begin{equation}\label{eq:folded-positive-average}
 \|\mathscr V^r(|u|^2)\|_\infty
 \le CH^2(t_1^{-\gamma}+q^{-\gamma n})\le Ct^{-2d}H^2,
\end{equation}
where $t_1\ge t^{1-\alpha}$ and $q^{-\gamma n}\le q^\gamma t^{-2d}$.

Let $v=\mathscr A_{t_1}^ru$. Differentiating this expression and
applying~\eqref{eq:folded-slopes} and the Cauchy--Schwarz inequality
pointwise gives
\[
 |v|\le\sqrt{\mathscr V^r(|u|^2)}\quad\text{and}\quad
 t_2^{-1}|v'|\le (q-1)^{-1}\sqrt{\mathscr V^r(|u|^2)}
       +t_1^{-1}q^{-r}\|u'\|_\infty.
\]
By \eqref{eq:folded-derivative}, we have $t_1^{-1}\|u'\|_\infty\le((q-1)^{-1}+1)H$. Then, condition \eqref{eq:folded-criterion} implies $\alpha<1/2$, so
\[
 q^{-r}\le qt^{-(1-\alpha)(1-\alpha+\eta)}\quad\text{and}\quad
 (1-\alpha)^2>(1-\alpha)/2>d.
\]
Together with \eqref{eq:folded-positive-average}, this proves
\begin{equation}\label{eq:folded-contraction}
 \|\mathscr A_t^{n+r}h\|_{1,ta^{n+r}}
 \le Ct^{-d}\|h\|_{1,t}\quad\text{and}\quad ta^{n+r}\ge t^{1-\beta},
\end{equation}
where we used that $n+r\le(2-\alpha+\eta)\log_bt$.

Choose $e\in(\beta,d)$ and $T\ge1$ such that $Ct^{-d}\le t^{-e}$ for $t\ge T$. Choose $J\ge1$ with
\[
 p=e\frac{1-(1-\beta)^J}{\beta}>1.
\]
Let $t_0=t$ and define $n_j=\lfloor\log_bt_j\rfloor$, $r_j=\lfloor(1-\alpha+\eta)\log_bt_j\rfloor$ and $t_{j+1}=t_ja^{n_j+r_j}$ for $0\le j<J$. Indeed, \(t_{j+1}=t_ja^{n_j+r_j}\ge t_j^{1-\beta}\) by
\eqref{eq:folded-contraction}, so induction gives
\(t_j\ge t^{(1-\beta)^j}\). For sufficiently large $t$, we have $t_j>T$ for every $0\le j<J$. For $0\le j\le J$, put $N_j=\sum_{i=0}^{j-1}(n_i+r_i)$, with $N_0=0$. Then $t_j=ta^{N_j}$. By the composition identity in \eqref{eq:fixed-composition} for $\mathscr A$ and the bound \eqref{eq:folded-contraction}, we obtain
\[
 \mathscr A_t^{N_{j+1}}=\mathscr A_{t_j}^{n_j+r_j}\mathscr A_t^{N_j}\quad\text{and}\quad
 \|\mathscr A_t^{N_{j+1}}h\|_{1,t_{j+1}}
 \le t_j^{-e}\|\mathscr A_t^{N_j}h\|_{1,t_j}
\]
for $0\le j<J$. Iterating this bound and putting $N=N_J$ gives
\[
 \|\mathscr A_t^Nh\|_\infty
 \le\prod_{j=0}^{J-1}t_j^{-e}\|h\|_{1,t}
 \le t^{-p}\|h\|_{1,t}.
\]
Then, iterating \eqref{eq:folded-T} and substituting on the inverse branches yields
\[
 \int_0^1e^{itF(x)}h(x)\,dx
 =\int_0^1e^{ita^NF(x)}\mathscr A_t^Nh(x)\,dx.
\]
Fix $T_*\ge1$ large enough that the preceding iterated
estimate holds for all $t\ge T_*$ and all
$h\in C^1([0,1],\mathbb C)$.
For a smooth real function $g$ with $\Lip(g)\le K_0$,
take $h=e^{itg}$.
Since $\|h\|_{1,t}=1+\|g'\|_\infty\le1+K_0$,
we obtain, for $t\ge T_*$,
\[
 \left|\int_0^1 e^{it(F(v)+g(v))}\,dv\right|
 \le \|\mathscr A_t^N h\|_\infty
 \le (1+K_0)t^{-p}.
\] For a real Lipschitz function \(g\) with \(\Lip(g)\le K_0\), extend
\(g\) to \(\mathbb R\) by setting \(g(x)=g(0)\) for \(x<0\) and
\(g(x)=g(1)\) for \(x>1\). For \(\varepsilon>0\), convolve this
extension with a nonnegative smooth mollifier supported in
\([-\varepsilon,\varepsilon]\). The resulting functions
\(g_\varepsilon\) satisfy \(\Lip(g_\varepsilon)\le K_0\) and
\(\|g_\varepsilon-g\|_\infty\le K_0\varepsilon\). Since
\[
\left|e^{it(F(v)+g_\varepsilon(v))}-e^{it(F(v)+g(v))}\right|
\le |t|\,|g_\varepsilon(v)-g(v)|
\le |t|K_0\varepsilon\to0
\]
uniformly in \(v\), letting \(\varepsilon\to0\) in the integral
proves the same bound for \(g\). For \(t<0\), take complex conjugates and the absolute value is unchanged.
For $|t|\ge T_*$, we have
$|t|^{-p}\le 2^p(1+|t|)^{-p}$.
For $|t|<T_*$, the integral has modulus at most $1$.
Thus the asserted estimate holds for every $t\in\mathbb R$ with
$ C_{K_0}=\max\{2^p(1+K_0),(1+T_*)^p\}$.
\end{proof}

\begin{proof}[Proof of Theorem~\ref{thm:near-one-T}]
Put \(L=-\log a\) and \(B=\log b\), so that
\(\alpha=-\log_ba=L/B\) and
\(1-\alpha=(\log q)/B\). With $\gamma=c_b/\log q$ from Lemma~\ref{lem:folded-tree}, this gives $d=\gamma(1-\alpha)/2=c_b/(2B)$, so \eqref{eq:folded-criterion} is equivalent to
$
 L(2-L/B)<c_b/2
$.
For $b=2$ and $a\ge8/9$, we have $d=1/3$. Since $\log(9/8)<3/25$ and $\log2>2/3$, we have $\alpha<9/50$, and
\[
 \alpha(2-\alpha)<\frac9{50}\left(2-\frac9{50}\right)
 =\frac{819}{2500}<\frac13=d.
\]
For $b\ge3$ and $a\ge6/7$, we have $L\le\log(7/6)$. If $b=3$, then $c_b=\log(9/5)$. For \(0<L<B\), the function
\((L,B)\mapsto L(2-L/B)\) has partial derivatives
$
\partial_L=2-2L/B>0
$ and
$\partial_B=L^2/B^2>0
$,
so it is increasing in both variables. Using
\(L<31/200\), \(B<11/10\), and \(c_b>29/50\), we obtain
\[
L\left(2-\frac{L}{B}\right)<\frac{31}{200}\left(2-\frac{31}{220}\right)
=\frac{12679}{44000}<\frac{29}{100}<\frac{c_b}{2}.
\]
If $b\ge4$, then $p_b\in[1/2,3/5]$, so $p_b^2+(1-p_b)^2\le13/25$. Since $(7/6)^4<25/13$,
\[
L\left(2-\frac{L}{B}\right)<2\log\frac{7}{6}<\frac12\log\frac{25}{13}\le \frac{c_b}{2}.
\]
Thus \eqref{eq:folded-criterion} holds throughout the stated ranges. The elementary logarithm bounds above follow, for example, by using the positive series $\log x=2\sum_{k=0}^{\infty}z^{2k+1}/(2k+1)$ with $z=(x-1)/(x+1)$ and bounding the remainder by a geometric series.

Lemma~\ref{lem:folded-Fourier} and Fourier inversion give bounded continuous densities for $(F+g)_*(\mathscr L^1|_{[0,1]})$, with a common bound when $\Lip(g)$ is bounded. Apply this to $g(v)=-sv$ with $|s|\le (q-1)^{-1}$. For $y\in\mathbb R$, put $E_{s,y}=\{(v,F(v)):v\in[0,1],\ F(v)-sv=y\}$. Define
\[
 \mathscr C_n(s,y)=\{I\in\mathscr D_n:E_{s,y}\cap(I\times\mathbb R)\ne\varnothing\}\quad\text{and}\quad N_n(s,y)=\#\mathscr C_n(s,y).
\]
For every \(I\in\mathscr C_n(s,y)\), choose \(v_0\in I\) with
\(F(v_0)-sv_0=y\). For \(v\in I\), the H\"older bound and
\(|s|\le(q-1)^{-1}\) give
\[
|F(v)-sv-y|
\le H|v-v_0|^\alpha+(q-1)^{-1}|v-v_0|
\le Ca^n,
\]
with $C=H+(q-1)^{-1}$, where $H=2^{1-\alpha}H_T$ and
$H_T$ is a H\"older constant for $T$ from Lemma~\ref{lem:local-box}.
Consequently,
\[
I\subset B_{n,s,y}:=\{v\in[0,1]:|F(v)-sv-y|\le Ca^n\}.
\]
Let $M$ bound the densities of $(F-s\,\mathrm{id})_*(\mathscr L^1|_{[0,1]})$
uniformly for $|s|\le(q-1)^{-1}$, as obtained above.
Since the cell interiors are disjoint,
\[
 N_n(s,y)b^{-n}\le\mathscr L^1(B_{n,s,y})
 \le M\,\mathscr L^1([y-Ca^n,y+Ca^n])=2MCa^n=C'a^n,
\]
where $C'=2MC$ depends only on $a,b$. Thus
\(N_n(s,y)\le C'q^n\).
The sets $E_{s,y}\cap(I\times\mathbb R)$, with $I\in\mathscr C_n(s,y)$, cover $E_{s,y}$. Each has diameter at most $\sqrt{1+s^2}\,b^{-n}$. For $\delta>1-\alpha$, the total cost of this cover satisfies
\[
 \sum_{I\in\mathscr C_n(s,y)}\operatorname{diam}(E_{s,y}\cap(I\times\mathbb R))^\delta
 \le C_\delta N_n(s,y)b^{-n\delta}
 \le C'_\delta q^nb^{-n\delta},
\]
where \(C_\delta\) and \(C'_\delta\) depend only on
\(a,b,\delta\). With $q<b^{\delta}$, letting $n\to\infty$ gives $\dimH E_{s,y}\le1-\alpha$. The dilation \((x,y)\mapsto(2x,2y)\) maps \(K\) onto
\(\operatorname{graph}(F)\) and preserves slopes. Because
\(\widehat E\subset[-(q-1)^{-1},(q-1)^{-1}]\) and the bound
\(\dimH E_{s,y}\le1-\alpha\) holds for every \(|s|\le (q-1)^{-1}\), one has
\[
\max_{p\in K,\,t\in \widehat E}\dimH(K\cap(p+V_t))\le1-\alpha.
\]
By \eqref{eq:reflection} and \eqref{eq:slice-K},
we conclude that \(\dimA\Gamma_T\le2-\alpha\). The reverse inequality
follows from Lemma~\ref{lem:local-box} and~\eqref{eq:comparison}.
Theorem~\ref{thm:original} now gives the assertions about the
quasi-Assouad dimension and both spectra.
\end{proof}

In the proofs of Theorems~\ref{thm:large-W},
\ref{thm:near-one-W} and~\ref{thm:near-one-T},
Fourier decay yields continuous occupation densities
that are uniformly bounded whenever the perturbations
have a common Lipschitz bound. We now use this density
estimate in the general setting of Section~\ref{sec:states}
to prove that the graph has positive finite Hausdorff
measure at dimension $D$ and to estimate the
$(1-\alpha)$-dimensional Hausdorff measure of each level set.

\begin{proposition}\label{prop:critical-measures}
Let $f$ be the series of Section~\ref{sec:states} and put
$d=1-\alpha$ and $D=1+d$. Suppose that for every $K\ge0$ there is
$M_K<\infty$ such that for each real Lipschitz function $g$ on
$[0,1]$ with $\Lip(g)\le K$, the measure
\[
 (f+g)_*(\mathscr L^1|_{[0,1]})
\]
has a continuous density $p_g$ on $\mathbb R$ with
$\|p_g\|_\infty\le M_K$. Write $G=f+g$ and
$\Gamma_G=\{(x,G(x)):0\le x\le1\}$. For each $K$ there are
constants $0<c_K\le C_K<\infty$, independent of $g$ and $y$, such that
\[
 c_K p_g(y)\le \mathscr H^d(G^{-1}(y))\le C_K p_g(y),\quad  y\in\mathbb R,
\]
where $\Lip(g)\le K$. In particular, the level sets have positive finite $d$-dimensional
Hausdorff measure on a relatively open dense subset of $G([0,1])$.
Moreover,
\[
 0<\mathscr H^D(\Gamma_G)<\infty .
\]
The density hypothesis holds for $f=W_{a,b}$ in the ranges of
Theorems~\ref{thm:large-W} and~\ref{thm:near-one-W}, and for
$f=T_{a,b}$ in the range of Theorem~\ref{thm:near-one-T}.
\end{proposition}

\begin{proof}
Fix $K\ge0$ and let $g$ be a Lipschitz function with
$\Lip(g)\le K$. We first assume that the density hypothesis
holds and derive a local estimate for the Lebesgue measure
of horizontal bands. This estimate will be used to establish
the Hausdorff measure bounds for both the level sets and
the graph.

We use the Hausdorff measure defined by sums of powers of diameters.
A different fixed normalisation changes only the constants.
The H\"older bound in the proof of Lemma~\ref{lem:local-box},
which uses only the Lipschitz property of $\varphi$ and the bounds
on $a$ and $b$, gives a common
$\alpha$-H\"older constant $H_0>0$ for $G$ when $\Lip(g)\le K$,
since $K|x-x'|\le K|x-x'|^\alpha$ on $[0,1]$.

Let $Q=[jb^{-m},(j+1)b^{-m}]$ have length $\ell=b^{-m}$, where
$m\ge1$. By \eqref{eq:cell},
\[
 G((j+u)b^{-m})=d_Q+a^m[f(u)+w_Q(u)],\quad 0\le u\le1,
\]
where
\[
 d_Q=P_m(jb^{-m})+g(jb^{-m})\]
 and
 \[
 w_Q(u)=g_{m,j}(u)
       +a^{-m}\big[g((j+u)b^{-m})-g(jb^{-m})\big].
\]
The finite sum defining $g_{m,j}$ has Lipschitz constant at most
$\kappa$ by Lemma~\ref{lem:states} and its proof. Consequently,
$\Lip(w_Q)\le\kappa+Kq^{-m}\le\kappa+K$. After changing variables,
the density hypothesis for $f+w_Q$ gives, for $t>0$,
\[
 \begin{aligned}
 \mathscr L^1\{x\in Q:|G(x)-y|\le t\}
 =\ell\int_{(y-d_Q-t)a^{-m}}^{(y-d_Q+t)a^{-m}} p_{w_Q}(v)\,dv
 \le 2M_{\kappa+K}t\,\ell a^{-m}
 =2M_{\kappa+K}t\,\ell^d .
 \end{aligned}
\]
The same bound holds for $Q=[0,1]$ by applying the hypothesis to
$g$ itself with Lipschitz bound $\kappa+K$. For an interval $I$ of
length $0<\rho\le1$, choose $m\ge0$ with
$b^{-(m+1)}<\rho\le b^{-m}$. At most three level-$m$ cells cover
$I\cap[0,1]$, and each has length less than $b\rho$.
Thus with $B_K=6b^d M_{\kappa+K}$,
\begin{equation}\label{eq:local-critical-band}
 \mathscr L^1\{x\in I\cap[0,1]:|G(x)-y|\le t\}
 \le B_K t\,|I|^d .
\end{equation}
For $|I|>1$ the estimate follows from the bound on $[0,1]$.

We now use \eqref{eq:local-critical-band} to establish
the lower bound for the Hausdorff measure of a level set.
Fix $y\in\mathbb R$ and put $E=G^{-1}(y)$.
Since $p_g$ is continuous,
\begin{equation}\label{eq:occupation-value}
 p_g(y)=\lim_{t\downarrow0}\frac{1}{2t}
 \mathscr L^1\{x\in[0,1]:|G(x)-y|\le t\}.
\end{equation}
If $E$ is empty, compactness of $G([0,1])$ implies $p_g(y)=0$.
Otherwise, take any countable cover of $E$ by bounded nonempty sets
$U_i$, $i\ge1$. For any $\varepsilon>0$, enclose each $U_i$ in an
open interval $I_i$ such that
$|I_i|^d\le(\operatorname{diam}U_i)^d+\varepsilon 2^{-i}$.
On the compact complement of $\bigcup_i I_i$ in $[0,1]$, if nonempty,
the function $|G-y|$ has a strictly positive minimum. Hence, the
whole band in \eqref{eq:occupation-value} lies in $\bigcup_i I_i$
for all sufficiently small $t$. By \eqref{eq:local-critical-band},
\[
 p_g(y)\le \frac{B_K}{2}\sum_i |I_i|^d
 \le \frac{B_K}{2}
 \left(\sum_i(\operatorname{diam}U_i)^d+\varepsilon\right).
\]
Letting $\varepsilon\downarrow0$ and taking the infimum over covers
at any prescribed diameter bound yields
$$\mathscr H^d(E)\ge 2B^{-1}_Kp_g(y).$$

For the reverse inequality, let $k_m$ be the number of
closed level-$m$ cells meeting $E$ and put $\ell=b^{-m}$. Every such cell lies in the band
$|G-y|\le H_0\ell^\alpha$. Its length is $\ell$ and the cell interiors
are disjoint. Using $d=1-\alpha$ gives
\[
 k_m\ell^d\le
 \ell^{-\alpha}\int_{y-H_0\ell^\alpha}^{y+H_0\ell^\alpha}p_g(v)\,dv .
\]
The right-hand side tends to $2H_0p_g(y)$ by continuity. Since the
cells cover $E$ and $\ell\to0$, this proves
$$\mathscr H^d(E)\le2H_0p_g(y).$$
Both constants are uniform for
$\Lip(g)\le K$.
The support of $G_*(\mathscr L^1|_{[0,1]})$ is $G([0,1])$. Indeed,
the inverse image of each open interval meeting the range is a
nonempty relatively open subset of $[0,1]$ and has positive length.
The density is continuous and nonnegative, so its positivity set is
open and dense relative to the range. The two inequalities just proved
give positive finite $\mathscr H^d$ on every corresponding level set.

We next turn to the Hausdorff measure of the graph. Let $\nu$ be the image of $\mathscr L^1|_{[0,1]}$ under
$x\mapsto(x,G(x))$. For $z=(x_0,y_0)$ and $0<R<1$,
\eqref{eq:local-critical-band} applied with
$I=[x_0-R,x_0+R]$, $y=y_0$ and $t=R$ yields
\[
 \nu(B(z,R))\le B_K R(2R)^d=2^d B_K R^D .
\]
The mass distribution principle~\cite{Falconer} now gives
a positive lower bound for $\mathscr H^D(\Gamma_G)$.
Indeed, a set of positive diameter less than one meeting the graph is
contained in a closed ball of that diameter centred at one of its
points, and singletons have zero $\nu$-mass. Summing the bound over
a cover and using $\nu(\Gamma_G)=1$ gives
$$\mathscr H^D(\Gamma_G)\ge (2^dB_K)^{-1}.$$
To prove finiteness, divide $[0,1]$ into at most $2/r$ intervals of
length at most $r$, where $0<r<1$. Above each one the oscillation
is at most $H_0r^\alpha$, so at most $2+H_0r^{\alpha-1}$ squares of
side $r$ suffice. The sum of the $D$-th powers of their diameters is
bounded by
\[
 \frac{2}{r}(2+H_0r^{\alpha-1})(\sqrt{2}r)^D ,
\]
which stays bounded as $r\downarrow0$ since $D=2-\alpha$.

It remains to verify the density hypothesis in the three
parameter ranges stated in the proposition. For the cosine series in Theorem~\ref{thm:large-W}, the estimate
\eqref{eq:mode-decay} with $\beta>3/2$ established in its proof
and Lemma~\ref{lem:fourier-perturbation} give the hypothesis for every
$K$. In the range of Theorem~\ref{thm:near-one-W}, apply
\eqref{eq:near-one-decay} with $K_0=K$. The estimate there was
proved for arbitrary Lipschitz perturbations with that bound.
When $\alpha\le (6J_b)^{-1}$, taking $J=J_b$ gives $p_J>1$
and $6\alpha J\le1$. For the explicit
interval at $b=2$ take $J=2000000$ as in the same proof, again with $p_J>1$ and $6\alpha J\le1$.
The Fourier transforms are therefore bounded by a common integrable
function. Fourier inversion gives continuous densities with a common
supremum bound, since the absolute value of the inverse Fourier
integral is bounded by $(2\pi)^{-1}$ times this common $L^1$ bound.

For $T=T_{a,b}$ in Theorem~\ref{thm:near-one-T}, recall that
$F(v)=2T(v/2)$. Put
\[
 g_0(v)=2g\left(\frac{v}{2}\right) \quad\text{and}\quad g_1(v)=2g\left(1-\frac{v}{2}\right),\quad 0\le v\le1 .
\]
Both Lipschitz constants are at most $K$. The proof of
Theorem~\ref{thm:near-one-T} verifies the hypotheses of
Lemma~\ref{lem:folded-Fourier}. Applying it with $K_0=K$ and using
Fourier inversion as above gives continuous densities $p_0,p_1$
for the images of Lebesgue measure under $F+g_0,F+g_1$ with a
common bound depending only on $a,b,K$. By $T(1-x)=T(x)$, changing
variables on each half of $[0,1]$ gives, for every bounded continuous
function $\psi$ on $\mathbb R$,
\[
 \begin{aligned}
 \int_0^1\psi(T(x)+g(x))\,dx
 &=\frac12\sum_{i=0}^1\int_0^1
     \psi\left(\frac{F(v)+g_i(v)}{2}\right)\,dv\\
 &=\frac12\sum_{i=0}^1\int_{\mathbb R}\psi\left(\frac{w}{2}\right)p_i(w)\,dw\\
 &=\int_{\mathbb R}\psi(y)\big[p_0(2y)+p_1(2y)\big]\,dy .
 \end{aligned}
\]
Thus $p_g(y)=p_0(2y)+p_1(2y)$ is a continuous density with the
required uniform bound. This proves the assertion in all three
parameter ranges.
\end{proof}

Together, Propositions~\ref{prop:residual-levels}
and~\ref{prop:critical-measures} determine the dimensions of the
level sets at every height where the occupation density is positive.
In the ranges of Theorems~\ref{thm:large-W}, \ref{thm:near-one-W}
and~\ref{thm:near-one-T}, we have $\dimA\Gamma_f=D=2-\alpha$.
Let $g$ be a real Lipschitz function on $[0,1]$
and put $G=f+g$. For every $y$ such that $p_g(y)>0$,
Proposition~\ref{prop:critical-measures} gives
\[
 0<\mathscr H^{1-\alpha}(G^{-1}(y))<\infty.
\]
On the other hand, Proposition~\ref{prop:residual-levels},
applied with $J=[0,1]$, yields
\[
 \dimA G^{-1}(y)\le \dimA\Gamma_f-1=1-\alpha.
\]
The positive finite measure gives $\dimH G^{-1}(y)=1-\alpha$.
The inequalities between Hausdorff, box and Assouad dimensions
therefore give
\[
 \begin{aligned}
 \dimH G^{-1}(y)
 =\underline{\dim}_{\mathrm B}G^{-1}(y)
 =\overline{\dim}_{\mathrm B}G^{-1}(y)
 =\dimA G^{-1}(y)=1-\alpha.
 \end{aligned}
\]
In particular, these equalities hold on a relatively
open dense subset of $G([0,1])$.

\section{Takagi graphs with rational binary exponents}\label{sec:base-four}
To prove Theorem~\ref{thm:base-four-T}, we leave a periodic
selection of binary coordinates free and condition on the others.
The free coordinates are independent, and their conditional sums
give a compact family of convolution measures. In
Proposition~\ref{prop:uniform-convolution} we use Shmerkin's inverse
theorem for $L^p$ norms under convolution~\cite[Theorem~2.1]{Shmerkin2019}
to bound the mass of an interval uniformly over this family.
Averaging over the coordinates on which we conditioned then gives
the required bound on $Q$ in Theorem~\ref{thm:concentration}.

\subsection{A uniform convolution estimate}
Let $X$ be a nonempty compact metric space, $F:X\to X$ continuous, and $\Delta:X\to\mathscr M(\mathbb R)$ a weakly continuous family of Borel probability measures. Assume that each $\Delta(x)$ assigns equal weights to two points, which may coincide, and that all these points lie in $[-M_0,M_0]$ for some $M_0<\infty$. For $c>0$, let $S_c\nu$ denote the image of $\nu$ under multiplication by $c$. For $x\in X$ and $n\ge1$, define
\begin{equation}\label{eq:conv-model}
 \mu_x=\mathop{*}_{j=0}^{\infty}S_{2^{-j}}\Delta(F^jx)\quad\text{and}\quad
 \mu_{x,n}=\mathop{*}_{j=0}^{n-1}S_{2^{-j}}\Delta(F^jx).
\end{equation}
Since $\sum_{j=n}^{\infty}2^{-j}M_0=2^{1-n}M_0$, the infinite convolution converges uniformly in $x$. For each $n$, the finite convolution $\mu_{x,n}$ depends weakly continuously on $x$, so $x\mapsto\mu_x$ is weakly continuous. Replacing each point $t$ of $\Delta(x)$ by $ct+d$, with fixed $c>0,d\in\mathbb R$, changes $\mu_x$ to $S_c\mu_x*\delta_{2d}$ and $\mu_{x,n}$ to $S_c\mu_{x,n}*\delta_{2d(1-2^{-n})}$. Thus a common affine change allows us to suppose that $\operatorname{supp}\mu_x\subset[1/3,2/3]$
for every $x$, by taking $d=1/4$ and $c$ sufficiently small.
This normalisation preserves the interval estimates below up to
fixed constants and an increase of the separation exponent $L$ if
necessary. We have
\begin{equation}\label{eq:conv-tail}
 \mu_x=\mu_{x,n}*S_{2^{-n}}\mu_{F^nx}.
\end{equation}
In this subsection, $\mathscr E_n$ is the half-open dyadic grid on $\mathbb R$, and $\mathscr E_n(A)=\{I\in\mathscr E_n:I\cap A\ne\varnothing\}$. We use the same notation for a specified translate of this grid. For $n\ge0$, a Borel probability measure $\nu$ and $p>1$, define
\[
 Q_n(\nu,p)=\sum_{I\in\mathscr E_n}\nu(I)^p.
\]
The level-$n$ discretisation of $\nu$ is defined by
\[
 \nu^{(n)}=\sum_{k\in\mathbb Z}\nu([k2^{-n},(k+1)2^{-n}))\delta_{k2^{-n}}.
\]
For a finitely supported measure $\eta$, we use the discrete norm
\[
 \|\eta\|_p^p=\sum_{t\in\operatorname{supp}\eta}\eta(\{t\})^p.
\]
We suppress $p$ in $Q_n$ when it is fixed. All logarithms in this subsection have base $2$.

\begin{lemma}\label{lem:conv-spectrum}
There is a nondecreasing concave function $\tau:[1,\infty)\to[0,\infty)$ with $\tau(1)=0$ and $\tau(p)\le p-1$ such that, for every $p>1$ and $\delta>0$,
\begin{equation}\label{eq:conv-uniform}
 Q_n(\mu_x,p)\le2^{-(\tau(p)-\delta)n}
\end{equation}
holds for every $x\in X$ and all sufficiently large $n$. For each $p>1$ there is $x\in X$ for which
\begin{equation}\label{eq:conv-attainment}
 \lim_{n\to\infty}-\frac1n\log Q_n(\mu_x,p)=\tau(p).
\end{equation}
Moreover, $\tau(p)/p$ is nondecreasing.
\end{lemma}
\begin{proof}
In the proof, \(C_p,C'_p,C''_p\) denote constants depending only
on \(p\), which may increase from line to line. As in \cite[Lemmas~4.1--4.4 and proof of Proposition~4.6]{Shmerkin2019}, partition comparison and convexity give
\begin{align}
 Q_n(\nu*\rho)&\asymp_p\|\nu^{(n)}*\rho^{(n)}\|_p^p,\label{eq:conv-discretize}\\
 Q_n(\mu_{x,n})&\asymp_p Q_n(\mu_x),\label{eq:conv-prefix}\\
 Q_{n+m}(\mu_x)&\le C_p Q_n(\mu_x)Q_m(\mu_{F^nx}).\label{eq:conv-submult}
\end{align}
For the first comparison, rounding both summands changes their sum by less than two grid lengths. For the second, couple the finite and infinite sums in \eqref{eq:conv-tail}, whose difference is in $[0,2^{-n}]$. In either case the corresponding partitions have bounded overlap, and
\[
 \left(\sum_{i=1}^N a_i\right)^p\le N^{p-1}\sum_{i=1}^N a_i^p
 \quad\text{for every }a_1,\ldots,a_N\ge0
\]
gives both bounds. For \eqref{eq:conv-submult}, restrict $\mu_{x,n}$ to each $I\in\mathscr E_n$. Its convolution with the tail is supported in $I+[0,2^{-n}]$, so these measures have bounded overlap. Using Young's inequality at the fine scale,
\[
 Q_{n+m}\bigl((\mu_{x,n}|_I)*S_{2^{-n}}\mu_{F^nx}\bigr)
 \le C_p\mu_{x,n}(I)^pQ_m(\mu_{F^nx}).
\]
Summing over $I$ and applying \eqref{eq:conv-prefix} proves \eqref{eq:conv-submult}.

Now, choose a continuous $\psi:\mathbb R\to[0,1]$ equal to $1$ on $[-1,1]$ and zero outside $[-2,2]$. Put
\[
 E_n(x,p)=\sum_{k\in\mathbb Z}
 \left(\int\psi(2^nt-k)\,d\mu_x(t)\right)^p.
\]
For each $n$, only finitely many summands are nonzero, uniformly in $x$. Thus $E_n$ is continuous in $x$, and by partition comparison,
\[
 Q_n(\mu_x,p)\le E_n(x,p)\le C'_pQ_n(\mu_x,p).
\]
Combining this comparison with~\eqref{eq:conv-submult} gives
\[
 E_{n+m}(x,p)\le C''_pE_n(x,p)E_m(F^nx,p).
\]
We may therefore choose \(c_p\ge0\) so large that
\[
\log E_{n+m}(x,p)
\le \log E_n(x,p)+\log E_m(F^nx,p)+c_p
\]
for all \(n,m\ge1\) and \(x\in X\). Define
\[
f_n(x)=\log E_n(x,p)+c_p,
\quad n\ge1,
\]
and set $f_0=0$. Then \(f_{n+m}(x)\le f_n(x)+f_m(F^nx)\) for all
\(n,m\ge0\). The support bound gives a constant $B_p$ such that
$f_n(x)\ge-(p-1)n-B_p$ for all $x$ and $n$. Since the sequence $\max_{x\in X} f_n(x)$ is subadditive,
the normalised sequence
$n^{-1}\max_{x\in X} f_n(x)$ has a finite limit.
Thus we can define
\begin{equation}\label{eq:conv-tau}
 \tau(p)=-\lim_{n\to\infty}\frac1n\max_{x\in X}\log E_n(x,p).
\end{equation}
Combined with $Q_n\le E_n$, this proves \eqref{eq:conv-uniform}.

For fixed $n$, the function $p\mapsto\max_x\log E_n(x,p)$ is convex, so \eqref{eq:conv-tau} shows that $\tau$ is concave. Since the integrals defining $E_n$ lie in $[0,1]$, $\tau$ is nondecreasing. The common support bound gives $0\le\tau(p)\le p-1$ and $\tau(1)=0$. For $1<p_1<p_2$, monotonicity of the norm of a finite vector yields
\[
 E_n(x,p_2)^{1/p_2}\le E_n(x,p_1)^{1/p_1}.
\]
Taking maxima, negative logarithms and the limit in \eqref{eq:conv-tau} proves that $\tau(p)/p$ is nondecreasing.

Fix $p>1$ and put $\beta=-\tau(p)$. Choose $x_j$ with $f_j(x_j)=\max_xf_j(x)$ and take a weakly convergent subsequence of
\[
 P_j=\frac1j\sum_{i=0}^{j-1}\delta_{F^ix_j}.
\]
Let $P$ be its limit. For every continuous $\phi:X\to\mathbb R$,
\[
 \left|\int\phi\circ F\,dP_j-\int\phi\,dP_j\right|
 =\frac{|\phi(F^jx_j)-\phi(x_j)|}{j}\le\frac{2\|\phi\|_\infty}{j}.
\]
Letting $j\to\infty$ shows that $P$ is $F$-invariant.

Fix $k\ge1$ and set $M_k=\max_{0\le l\le k}\|f_l\|_\infty$. For $j\ge k$ and $0\le r<k$, write $j=r+q_rk+s_r$, where $q_r\ge0$ and $0\le s_r<k$. By subadditivity, 
\[
 f_j(x)\le f_r(x)+\sum_{l=0}^{q_r-1}f_k(F^{r+lk}x)
              +f_{s_r}(F^{r+q_rk}x).
\]
Summing over $r$, each starting index from $0$ to $j-k$ occurs once. Therefore,
\[
 kf_j(x)\le\sum_{i=0}^{j-k}f_k(F^ix)+2kM_k
 \le\sum_{i=0}^{j-1}f_k(F^ix)+3kM_k.
\]
At the chosen maximising point, this yields
\[
 \frac{f_j(x_j)}{j}\le\frac1k\int f_k\,dP_j+\frac{3M_k}{j}.
\]
Passing to the limit along the chosen subsequence and using the continuity of $f_k$ gives $\beta\le k^{-1}\int f_k\,dP$. Conversely, $\int f_j\,dP\le\max_xf_j(x)$, so
\[
 \beta\le\inf_{k\ge1}\frac1k\int f_k\,dP
 \le\lim_{j\to\infty}\frac1j\max_xf_j(x)=\beta.
\]
From Kingman's subadditive ergodic theorem, we obtain
\[
 \ell(x)=\lim_{n\to\infty}\frac{f_n(x)}n
 \quad\text{for }P\text{-almost every }x\quad\text{and}\quad
 \int\ell\,dP=\beta.
\]
Since \(f_n(x)\le\max_xf_n(x)\), we have \(\ell\le\beta\) wherever
this limit exists. Hence, \(\ell(x)=\beta\) for \(P\)-almost every \(x\in X\). Finally, $E_n(x,p)$ and $Q_n(\mu_x,p)$ differ by at most the fixed factor $C'_p$, so every such $x$ satisfies \eqref{eq:conv-attainment}.
\end{proof}

Our aim is to prove that $\tau(p)=p-1$ under the separation
hypothesis of Proposition~\ref{prop:uniform-convolution}.
We first examine what happens if $\tau(p)<p-1$ at a point of
differentiability. In that case, convolution with a measure of small
discrete $L^p$ norm improves the exponent uniformly in $x$.

\begin{lemma}\label{lem:conv-flattening}
Suppose that $\tau$ is differentiable at $p>1$ and $\tau(p)<p-1$, and put $p'=p/(p-1)$. For every $\sigma>0$ there is $\varepsilon>0$ such that the following holds for all sufficiently large $m$ and every $x\in X$. If $\nu$ is a probability measure on $2^{-m}\mathbb Z$ supported in an interval of length at most $1$ and $\|\nu\|_p^{p'}\le2^{-\sigma m}$, then
\begin{equation}\label{eq:conv-flatten}
 \|\nu*\mu_x^{(m)}\|_p^p\le2^{-(\tau(p)+\varepsilon)m},
\end{equation}
where the threshold is independent of $x$ and of the location of the support of $\nu$.
\end{lemma}
\begin{proof}
We follow \cite[proof of Theorem~5.1]{Shmerkin2019}, using \eqref{eq:conv-uniform} in place of its uniquely ergodic estimate. It suffices to consider $0<\sigma\le1$. Write $\alpha=\tau'(p)$ and $H=p\alpha-\tau(p)$. By Lemma~\ref{lem:conv-spectrum} and concavity,
\[
 0\le H\le\alpha\le\frac{\tau(p)}{p-1}<1.
\]

For every $e>0$, there is $v>0$ such that the following holds for large $m$, uniformly in $x$. If $\mathscr A\subset\mathscr E_m$, $2^{-am}\le\mu_x(I)\le2^{1-am}$ for some $a\ge0$ and every $I\in\mathscr A$, and
\[
 \sum_{I\in\mathscr A}\mu_x(I)^p\ge2^{-(\tau(p)+v)m},
\]
then
\begin{equation}\label{eq:conv-cardinality}
 \#\mathscr A\le2^{(H+e)m}.
\end{equation}
Indeed, choose $h>0$ with $p-h>1$ and
\[
 \tau(p)-\tau(p-h)\le h\left(\alpha+\frac e{4p}\right).
\]
The assumed lower bound and \eqref{eq:conv-uniform} at $p-h$ imply
\[
 2^{(ap-\tau(p)-2v)m}
 \le\#\mathscr A
 \le2^{(a(p-h)-\tau(p-h)+v)m}.
\]
Choose $v<e/2$ with $3v/h<e/(4p)$. Comparing the two exponents yields $a\le\alpha+e/(2p)$. Then, the lower mass bound on each interval and \eqref{eq:conv-uniform} at $p$ give
\[
 \#\mathscr A\le2^{(ap-\tau(p)+v)m}
 \le2^{(H+e/2+v)m}\le2^{(H+e)m}.
\]

For every $\kappa>0$, there is $\eta>0$ such that, for large $m$ and every $x\in X$, if $\mathscr A\subset\mathscr E_m$ has $\#\mathscr A\le2^{(H-\kappa)m}$, then
\begin{equation}\label{eq:conv-small-family}
 \sum_{I\in\mathscr A}\mu_x(I)^p\le2^{-(\tau(p)+\eta)m}.
\end{equation}
Choose $h>0$ with $\tau(p+h)\ge\tau(p)+h\alpha-\kappa h/(4p)$. For $\delta>0$, by H\"older's inequality and \eqref{eq:conv-uniform},
\begin{align*}
 \sum_{I\in\mathscr A}\mu_x(I)^p
 \le(\#\mathscr A)^{h/(p+h)}Q_m(\mu_x,p+h)^{p/(p+h)}
 \le2^{-\tau(p)m}
 2^{(-3\kappa h/4+p\delta)m/(p+h)}.
\end{align*}
Take $\delta<\kappa h/(4p)$. Both estimates also hold for translated dyadic grids, because comparison with the original grid changes each sum by at most a fixed factor, absorbed by the errors.

To obtain local forms of \eqref{eq:conv-uniform} and
\eqref{eq:conv-small-family}, fix a translate of the dyadic grid and
let \(I\in\mathscr E_s\) be one of its intervals. Denote by \(2I\)
the concentric interval of twice the length. Take $n=s+2$ in \eqref{eq:conv-tail}. Let \(y_1,\ldots,y_N\) be the atoms of \(\mu_{x,n}\) whose tails
\([y_j,y_j+2^{-n}]\) meet \(I\), and write \(w_j\) for the mass of
\(y_j\). The tails lie in \(2I\), so
\(w=\sum_{j=1}^Nw_j\le\mu_x(2I)\). For any family $\mathscr A\subset\mathscr E_{s+m}(I)$, convexity gives
\begin{equation}\label{eq:conv-local-convexity}
 \sum_{J\in\mathscr A}\mu_x(J)^p
 \le w^{p-1}\sum_{j=1}^Nw_j
       \sum_{J\in\mathscr A}\mu_{F^nx}(2^n(J-y_j))^p.
\end{equation}
The inner intervals form part of a translated grid of scale \(m-2\).
Since \eqref{eq:conv-uniform} holds uniformly over translates of the
dyadic grid, applying
it to \eqref{eq:conv-local-convexity} yields, for every $d>0$ and large $m$,
\begin{equation}\label{eq:conv-local-all}
 \sum_{J\in\mathscr E_{s+m}(I)}\mu_x(J)^p
 \le2^{-(\tau(p)-d)m}\mu_x(2I)^p.
\end{equation}
If $\#\mathscr A\le2^{(H-\kappa)m}$, apply \eqref{eq:conv-small-family} with $\kappa/2$ at scale $m-2$. For large $m$, we have
\begin{equation}\label{eq:conv-local-small}
 \sum_{J\in\mathscr A}\mu_x(J)^p
 \le2^{-(\tau(p)+\eta)m}\mu_x(2I)^p
\end{equation}
for some $\eta>0$ depending on $p,\kappa$. Decreasing \(\eta\) absorbs the factor lost in passing from scale
\(m\) to \(m-2\), and the resulting estimates hold uniformly over
translated grids and all \(s\ge0\).

We first treat $m=\ell D$. We record precisely the consequence of
\cite[Theorem~2.1]{Shmerkin2019} that we use, including the grid
translation. Given $p>1$, $u>0$ and $D_0$, apply that theorem
with parameter $u/2$, obtaining $D\ge D_0$ and $\varepsilon_0>0$.
For all sufficiently large $\ell$, suppose that
$\|\nu\|_p^{p'}\le2^{-\sigma m}$ and that
\[
 \|\nu*\mu_x^{(m)}\|_p\ge2^{-\varepsilon_0m}\|\mu_x^{(m)}\|_p.
\]
Reduce the two measures modulo $1$. The atoms of $\mu_x^{(m)}$
remain distinct by our normalisation. At most two atoms of $\nu$
can merge at any point, so the resulting measure $\bar\nu$ satisfies
\[
 \|\bar\nu\|_p^{p'}\le 2\|\nu\|_p^{p'}\le2^{1-\sigma m}.
\]
Here we used $(a+b)^p\le2^{p-1}(a^p+b^p)$ and $p'/p=1/(p-1)$.
Reduction modulo $1$ cannot decrease the discrete norm of the
convolution, since all masses are nonnegative. The hypothesis of
the inverse theorem therefore holds on the circle.

Pull the selected atoms of the first measure back to the real line,
undoing the translation in that theorem, and call their set $A$.
By (A-i) and (A-ii) we have
\begin{equation}\label{eq:conv-inverse-mass}
 \|\mu_x^{(m)}|_A\|_p\ge2^{-um}\|\mu_x^{(m)}\|_p,\qquad
 \max_{z\in A}\mu_x^{(m)}(\{z\})
 \le2\min_{z\in A}\mu_x^{(m)}(\{z\}).
\end{equation}
Use the translated dyadic grid obtained by pulling back the grid
under the same translation. Its shift is a multiple of $2^{-m}$,
so at level $m$ the intervals and their masses are unchanged.
By (A-iv), each selected point lies in the middle half of its
level-$sD$ interval for $0\le s<\ell$. In particular, all selected
points lie in a single translated level-zero interval on the real
line. Indeed, $\operatorname{diam} A\le 1/3+2^{-m}<1/2$ for large
$m$, and the middle halves of distinct unit intervals are at least
$1/2$ apart. This single lift preserves the full tree from the circle.
By (A-iii), for each $s$ there is an integer $R_s$ such that
\[
 \#\mathscr E_{(s+1)D}(A\cap I)=R_s
 \quad(I\in\mathscr E_{sD}(A)).
\]
All grids involving $A$ below are taken with this same shift.
By (vi) the number of indices with $R_s\ge 2^{(1-u/2)D}$ is at least
$((\sigma-u/2)m-1)/D$. In particular, for large $m$,
\[
 \#\{0\le s<\ell:R_s\ge2^{(1-u)D}\}\ge(\sigma-u)\ell.
\]

Suppose that \eqref{eq:conv-flatten} fails for \(\varepsilon>0\), to be
chosen below, so that
\(\|\nu*\mu_x^{(m)}\|_p^p>2^{-(\tau(p)+\varepsilon)m}\).
Since $\nu$ is a probability measure, Young's inequality gives
\[
 \|\nu*\mu_x^{(m)}\|_p\le \|\nu\|_1\|\mu_x^{(m)}\|_p
 =\|\mu_x^{(m)}\|_p .
\]
Thus $Q_m(\mu_x)=\|\mu_x^{(m)}\|_p^p>2^{-(\tau(p)+\varepsilon)m}$.
Applying \eqref{eq:conv-uniform} with error $\varepsilon$ yields
\[
 \frac{\|\nu*\mu_x^{(m)}\|_p}{\|\mu_x^{(m)}\|_p}
 \ge2^{-2\varepsilon m/p}\ge2^{-\varepsilon_0m}
\]
whenever $2\varepsilon/p\le\varepsilon_0$. The inverse theorem therefore applies, and by \eqref{eq:conv-inverse-mass},
\begin{equation}\label{eq:conv-A-lower}
 \sum_{I\in\mathscr E_m(A)}\mu_x(I)^p
 \ge2^{-(\tau(p)+\varepsilon+pu)m}.
\end{equation}
Taking $2^{-am}=\min_{z\in A}\mu_x^{(m)}(\{z\})$,
the second assertion of \eqref{eq:conv-inverse-mass} ensures the
required two-sided mass bounds for \eqref{eq:conv-cardinality}.
If $H=0$, take $e=\sigma/8$ and let $v>0$ be given by
\eqref{eq:conv-cardinality}. Choose
$0<u<\min\{\sigma/2,1/2,v/(4p)\}$.
After obtaining $D$ and $\varepsilon_0$ from the inverse
theorem with parameter $u/2$, choose
$ 0<\varepsilon<\min\{v/4,p\varepsilon_0/2\}$.
Then $2\varepsilon/p<\varepsilon_0$ and $\varepsilon+pu<v$.
Hence \eqref{eq:conv-A-lower} and \eqref{eq:conv-cardinality}
give $\#A\le2^{em}$, whereas the branching bound gives
\[
 \#A\ge\prod_{s=0}^{\ell-1}R_s
 \ge2^{(1-u)(\sigma-u)m},
\]
which is a contradiction since $(1-u)(\sigma-u)>\sigma/4>e$. Suppose now that $H>0$. Choose
\[
 0<\kappa\le\min\left\{\frac H4,\frac{\sigma(1-H)}{16}\right\}\quad\text{and}\quad\gamma=\frac\kappa H.
\]
Take $u\le\min\{\sigma/2,(1-H)/4\}$ and $\varepsilon+pu$ small enough that \eqref{eq:conv-cardinality}, with $e=\kappa$, gives $\#A\le2^{(H+\kappa)m}$. Put
\[
 \mathscr L=\{0\le s<\ell:R_s\le2^{(H-\kappa)D}\}\quad\text{and}\quad t=\frac{\#\mathscr L}{\ell}.
\]
At least \(\sigma\ell/2\) indices satisfy
\(R_s\ge2^{(1-u)D}\), and none of them belongs to
\(\mathscr L\) since \(1-u>H-\kappa\). For the remaining indices outside $\mathscr L$, we have $D^{-1}\log R_s>H-\kappa$. Consequently,
\begin{align*}
 H+\kappa
 \ge\frac{\log\#A}{m}
 \ge H-\kappa+\frac\sigma2(1-u-H+\kappa)-t(H-\kappa)
 \ge H+3\kappa-tH.
\end{align*}
Thus $\#\mathscr L\ge\gamma\ell$.

For $0\le s\le\ell$, set $K_s=\sum_{I\in\mathscr E_{sD}(A)}\mu_x(I)^p$. In particular, $K_0\le1$. To iterate the local bounds, partition each occupied $sD$-interval $I$ into eighths. If an eighth $J$ meets $A$, then the middle-half condition implies $\overline{2J}\subset I$. Note that there are at most eight such eighths per parent. Apply \eqref{eq:conv-local-all} inside each of them, over $D-3$ scales, to get
\[
 K_{s+1}\le8\,2^{-(\tau(p)-d)(D-3)}K_s.
\]
For $s\in\mathscr L$, each eighth has at most $R_s$ occupied children and, for large $D$,
\[
 R_s\le2^{(H-\kappa)D}\le2^{(H-\kappa/2)(D-3)}.
\]
Therefore, \eqref{eq:conv-local-small} with $\kappa/2$ gives
\[
 K_{s+1}\le8\,2^{-(\tau(p)+\eta)(D-3)}K_s,
\]
with $\eta>0$ independent of $D,x,s$. Choose $0<d<\eta\gamma/4$, and choose $D_0$ beyond the thresholds of the local estimates so that
\[
 D_0\ge\frac{12(\tau(p)+\eta\gamma+1)}{\eta\gamma}
\]
and $2^{(H-\kappa)D}\le2^{(H-\kappa/2)(D-3)}$ for all $D\ge D_0$. By multiplying the local bounds and using $\#\mathscr L\ge\gamma\ell$, we obtain
\begin{align*}
 K_\ell
 \le8^\ell2^{-(D-3)\{(\tau(p)+\eta)\#\mathscr L
                     +(\tau(p)-d)(\ell-\#\mathscr L)\}}
 \le2^{-\{(\tau(p)+\eta\gamma-d)(1-3/D)-3/D\}m}
 \le2^{-(\tau(p)+\eta\gamma/2)m},
\end{align*}
which contradicts \eqref{eq:conv-A-lower} when $\varepsilon+pu<\eta\gamma/4$.

In the case $H>0$, the parameters can be chosen in the
following order. Fix $\kappa$ and $\gamma$ as above.
Let $v>0$ be given by \eqref{eq:conv-cardinality} with
$e=\kappa$, and let $\eta>0$ be given by
\eqref{eq:conv-local-small} with $\kappa/2$ in place of $\kappa$.
Choose $0<d<\eta\gamma/4$ and
\[
 0<u<\min\left\{\frac{\sigma}{2},\,\frac{1-H}{4},\, \frac{v}{2p},\,\frac{\eta\gamma}{8p}\right\}.
\]
Choose $D_0$ large enough for all the preceding local estimates
and inequalities to hold for every $D\ge D_0$.
Apply \cite[Theorem~2.1]{Shmerkin2019} with parameter $u/2$
to obtain $D\ge D_0$ and $\varepsilon_0>0$.
Finally, choose
\[
 0<\varepsilon<\min\left\{\frac{p\varepsilon_0}{2},\, \frac{v}{2},\,\frac{\eta\gamma}{8}\right\}.
\]
Then $2\varepsilon/p<\varepsilon_0$ and
$\varepsilon+pu<\min\{v,\eta\gamma/4\}$, as required.
To remove the restriction $D\mid m$, choose $D$ and $\varepsilon_*>0$ by the preceding argument with $\sigma/2$ in place of $\sigma$, and put $m_0=D\lfloor m/D\rfloor$. By coarsening $\nu$,
\[
 \|\nu^{(m_0)}\|_p^{p'}\le2^{m-m_0}\|\nu\|_p^{p'}
 \le2^{-\sigma m_0/2}
\]
for large $m$. Refinement and \eqref{eq:conv-discretize} give
\begin{align*}
 \|\nu*\mu_x^{(m)}\|_p^p
 \le Q_{m_0}(\nu*\mu_x^{(m)},p)
 \le C_p\|\nu^{(m_0)}*\mu_x^{(m_0)}\|_p^p
 \le C_p2^{-(\tau(p)+\varepsilon_*)m_0},
\end{align*}
where $(\mu_x^{(m)})^{(m_0)}=\mu_x^{(m_0)}$. Since $0\le m-m_0<D$, the last bound is at most $2^{-(\tau(p)+\varepsilon_*/2)m}$ for all sufficiently large $m$. Taking $\varepsilon=\varepsilon_*/2$ proves \eqref{eq:conv-flatten}.
\end{proof}

We now impose a condition on the finite convolutions $\mu_{x,n}$
at a scale $2^{-Ln}$ with $L\ge1$. The decomposition~\eqref{eq:conv-tail}
allows us to use Lemma~\ref{lem:conv-flattening} to turn this
condition into an interval estimate for the full measures $\mu_x$.

\begin{proposition}\label{prop:uniform-convolution}
Suppose that there are an integer $L\ge1$ and $M\ge1$ such that
\begin{equation}\label{eq:conv-separation}
 \mu_{x,n}(I)\le 2^{-n}M
\end{equation}
whenever $x\in X,\ n\ge1$ and $|I|=2^{-Ln}$. Then for every $\varepsilon>0$ there is $C_\varepsilon$ such that, for every $x\in X$ and every interval $I$ with $0<|I|\le1$,
\[
 \mu_x(I)\le C_\varepsilon|I|^{1-\varepsilon}.
\]
\end{proposition}
\begin{proof}
We prove $\tau(p)=p-1$ for all $p>1$. Suppose first that $\tau$ is differentiable at $p$ and $\tau(p)<p-1$, and put $p'=p/(p-1)$. Choose $x$ as in \eqref{eq:conv-attainment}. Using the fine-scale argument of \cite[Proposition~5.2]{Shmerkin2019}
with this \(x\) and the uniform estimate of
Lemma~\ref{lem:conv-flattening}, we prove that, for every integer
\(R\ge1\),
\begin{equation}\label{eq:conv-fine-prefix}
 \lim_{n\to\infty}-\frac1n\log Q_{Rn}(\mu_{x,n})=\tau(p).
\end{equation}
The case $R=1$ follows from \eqref{eq:conv-attainment} and \eqref{eq:conv-prefix}. Now fix $R\ge1$, and let $\mathscr I_n=\{I\in\mathscr E_n:\mu_{x,n}(I)>0\}$. For each $I\in\mathscr I_n$, put
\[
 w_I=\mu_{x,n}(I)\quad\text{and}\quad
 \rho_I=S_{2^n}(\mu_{x,n}|_I/w_I).
\]
Each $\rho_I$ is supported in an interval of length $1$. The restricted convolutions in \eqref{eq:conv-tail} are supported in $I+[0,2^{-n}]$, so they have bounded overlap. Then, scaling by $2^n$ and applying \eqref{eq:conv-discretize} yield
\begin{equation}\label{eq:conv-fine-full}
 Q_{(R+1)n}(\mu_x)
 \le C_p\sum_{I\in\mathscr I_n}w_I^p
 \|\rho_I^{(Rn)}*\mu_{F^nx}^{(Rn)}\|_p^p
 \end{equation}
 and
 \begin{equation}\label{eq:conv-fine-prefix-sum}
 Q_{(R+1)n}(\mu_{x,n})
 \ge c_p\sum_{I\in\mathscr I_n}w_I^pQ_{Rn}(\rho_I).
\end{equation}
Fix $a>0$ and set $\mathscr G=\{I\in\mathscr I_n:Q_{Rn}(\rho_I)\le2^{-an}\}$ and $\mathscr H=\mathscr I_n\setminus\mathscr G$. For $I\in\mathscr G$,
\[
 \|\rho_I^{(Rn)}\|_p^{p'}
 =Q_{Rn}(\rho_I)^{1/(p-1)}
 \le2^{-an/(p-1)}.
\]
Thus Lemma~\ref{lem:conv-flattening} applies at scale $Rn$ with
$\sigma=a/[R(p-1)]$. For $I\in\mathscr H$, Young's inequality gives
\[
 \|\rho_I^{(Rn)}*\mu_{F^nx}^{(Rn)}\|_p^p
 \le\|\rho_I^{(Rn)}\|_1^p\|\mu_{F^nx}^{(Rn)}\|_p^p
 =Q_{Rn}(\mu_{F^nx}).
\]
It follows from \eqref{eq:conv-fine-full} that
\begin{align*}
 Q_{(R+1)n}(\mu_x)
 \le C_p2^{-(\tau(p)+e)Rn}Q_n(\mu_{x,n})+C_pQ_{Rn}(\mu_{F^nx})\sum_{I\in\mathscr H}w_I^p
\end{align*}
for some $e>0$.

Choose
\[
 0<\delta<\min\left\{\frac{eR}{2(R+2)},\frac{a}{2(2R+1)}\right\}.
\]
With \eqref{eq:conv-attainment} and \eqref{eq:conv-prefix}, for large $n$ the ratio of the first term to the left-hand side is at most
\[
 \frac{C_p2^{-(\tau(p)+e)Rn}Q_n(\mu_{x,n})}{Q_{(R+1)n}(\mu_x)}
 \le C'_p2^{-\{eR-(R+2)\delta\}n}.
\]
Since the exponent is positive, this term is at most half the left-hand side for large $n$. By applying \eqref{eq:conv-uniform} at $F^nx$ and \eqref{eq:conv-attainment} at $(R+1)n$, we obtain
\[
 \sum_{I\in\mathscr H}w_I^p
 \ge c'_p\frac{Q_{(R+1)n}(\mu_x)}{Q_{Rn}(\mu_{F^nx})}
 \ge c'_p2^{-\{\tau(p)+(2R+1)\delta\}n}
 \ge2^{-(\tau(p)+a)n}
\]
for large $n$. Hence, \eqref{eq:conv-fine-prefix-sum} yields
\[
 Q_{(R+1)n}(\mu_{x,n})\ge c_p2^{-(\tau(p)+2a)n}.
\]
Conversely, refinement, \eqref{eq:conv-prefix} and \eqref{eq:conv-uniform} give $Q_{(R+1)n}(\mu_{x,n})\le2^{-(\tau(p)-a)n}$ for large $n$. Letting $a\to0$ proves \eqref{eq:conv-fine-prefix} at $R+1$, and hence for every integer $R\ge1$.

At $R=L$, assumption \eqref{eq:conv-separation} implies
\[
 Q_{Ln}(\mu_{x,n})\le(2^{-n}M)^{p-1},
\]
which contradicts \eqref{eq:conv-fine-prefix} and $\tau(p)<p-1$. Thus $\tau(p)=p-1$ at every differentiability point. Concavity makes these points dense and $\tau$ continuous on $(1,\infty)$, so the equality holds for every $p>1$.

By \eqref{eq:conv-uniform}, the largest mass of a dyadic interval at level $n$ is at most $2^{-((p-1-\delta)/p)n}$ for large $n$, uniformly in $x$. Given \(\varepsilon>0\), first choose \(p>1/\varepsilon\), then
\(\delta>0\) so small that \((p-1-\delta)/p>1-\varepsilon\). If $2^{-n-1}<|I|\le2^{-n}$, then $I$ is covered by at most two level-$n$ dyadic intervals. Therefore, for large $n$,
\[
 \mu_x(I)\le2\cdot2^{-((p-1-\delta)/p)n}
 \le C_\varepsilon|I|^{1-\varepsilon}.
\]
Enlarging the constant for the finitely many earlier scales proves the assertion.
\end{proof}

\subsection{Conditional measures from the base-\texorpdfstring{$b$}{b} expansion}

We now return to the notation of Theorem~\ref{thm:base-four-T}.
Here $p$ is the numerator of $h+\log_2 a=p/r$ in lowest terms.
Since $a^r=2^{-(hr-p)}$, a block of $r$ base-$b$ digits corresponds
to $hr-p$ dyadic scales. We select $hr-p$ binary coordinates in
each block so that the resulting finite convolutions satisfy the
separation hypothesis of Proposition~\ref{prop:uniform-convolution}.

Fix positive integers $B,h,p,r$ with $B$ odd and $h\ge2$ such that $\gcd(p,r)=1$ and $r\le p<hr$. Put $q=2^{p/r}B$ and $k=hr-p$. Let $b=2^hB$ and $a=q/b$. Choose \(k\) pairs \((i,t)\) with \(1\le i\le r\) and
\(0\le t\le h-2\) such that the residues
$rt-ki \pmod{kr}$
are pairwise distinct. Since $\gcd(k,r)=1$, equality of two residues gives $r\mid(i-i')$, hence $i=i'$, and then $k\mid(t-t')$. Thus
\[
 \#\{rt-ki+kr\mathbb Z:1\le i\le r,\ 0\le t\le h-2\}
 =r\min\{h-1,k\}\ge k,
\]
where the last inequality uses $k\le r(h-1)$. Fix a set $E$ of $k$ such pairs and repeat it with period $r$. For $n\ge1$, let
\[
 E_n=\{t:(i,t)\in E,\ n\equiv i\pmod r\}.
\]
Set $\Omega_E=\{0,1\}^{\{(n,t):n\ge1,\ t\in E_n\}}$, with its fair Bernoulli product measure $\gamma$. For $\omega=(\omega_{n,t})\in\Omega_E$, put $d_n=\sum_{t\in E_n}2^t\omega_{n,t}$. For a sign sequence $\sigma\in\{-1,1\}^{\mathbb N}$, let $S_0=0$ and $S_n=\sum_{i=1}^n\sigma_iq^{i-1}$. For $s\in[-(q-1)^{-1},(q-1)^{-1}]$, define
\begin{equation}\label{eq:conditional-law}
 \eta_{s,\sigma}
 =\left(\omega\mapsto\sum_{n\ge1}(S_n-s)b^{-n}d_n\right)_*\gamma.
\end{equation}
Since $|S_n-s|\le (q-1)^{-1}q^n$ and $0\le d_n\le2^{h-1}-1$, for every $N\ge0$ we have
\[
 \sum_{n=N+1}^{\infty}|(S_n-s)b^{-n}d_n|
 \le (q-1)^{-1}(2^{h-1}-1)\frac{a^{N+1}}{1-a}.
\]
Thus the series converges absolutely and uniformly in $s,\sigma,\omega$.

To verify~\eqref{eq:conv-separation} for the conditional measures,
we need to bound the number of digit words whose partial sums
lie in a short interval. Distinct words may give the same sum,
so the count must include multiplicities and be uniform in both
$s$ and $\sigma$.

\begin{lemma}\label{lem:conditional-separation}
There is $c>0$, depending only on $B,h,p,r$, such that, for every $N\ge1$, every real $s$ and every sign sequence $\sigma$, an interval of length $cb^{-2rN}$ contains at most $M=2^{h-1}$ of the numbers
\[
 P_w(s)=\sum_{n=1}^N(S_n-s)b^{-n}w_n,
\]
counted with their word multiplicities, where each $w_n$ ranges over $\{\sum_{t\in E_n}2^t\omega_t:\omega_t\in\{0,1\}\}$.
\end{lemma}
\begin{proof}
Since $q^r=2^pB^r$, the number $q$ is an algebraic integer.
Let $d\le r$ be its degree over $\mathbb Q$.
Every conjugate of $q$ has the form $q\zeta$ with $\zeta^r=1$.
Hence, the absolute value of the constant term of its minimal
polynomial is $u=q^d\in\mathbb N$.
Let $v_2$ denote the $2$-adic valuation on $\mathbb Q$.
Since $B$ is odd,
 $u^r=2^{pd}B^{rd}$ gives $ r v_2(u)=pd$.
Thus $r\mid pd$.
Since $\gcd(p,r)=1$ and $1\le d\le r$,
we obtain $d=r$.

Every $x\in\mathbb Q(q)$ has a unique expansion
$x=\sum_{j=0}^{r-1}a_jq^j$ with $a_j\in\mathbb Q$.
Set $v(0)=+\infty$ and, for $x\ne0$, define
\[
 v(x)=\min_{\substack{0\le j<r\\ a_j\ne0}}
       \left\{v_2(a_j)+\frac{jp}{r}\right\}.
\]
Since $v_2(a_j)\in\mathbb Z$ for $a_j\ne0$
and $\gcd(p,r)=1$,
the values in this minimum have distinct fractional parts.
Thus the minimising index is unique.
The corresponding property of $v_2$ gives
$v(x+y)\ge\min\{v(x),v(y)\}$,
with equality when $v(x)\ne v(y)$.
For $x,y\ne0$, the product of their two minimising terms is
the unique term of least valuation in the expanded product.
Reducing powers via $q^r=2^pB^r$ preserves the valuation of
each term since $B$ is odd.
On collecting like powers, the unique term of least valuation
cannot be cancelled by terms of strictly larger valuation.
Therefore, $v(xy)=v(x)+v(y)$.
In particular, $v(q)=p/r$, $v(b)=h$ and $v(2)=1$.

For each word \(w=(w_1,\ldots,w_N)\) with
\(w_n\in\{\sum_{t\in E_n}2^t\omega_t:\omega_t\in\{0,1\}\}\), put
\[
 D_w=\sum_{n=1}^Nw_nb^{N-n}\quad\text{and}\quad
 N_w=\sum_{n=1}^NS_nw_nb^{N-n},
\]
where the $D_w$ are distinct integers, $0\le D_w<b^N$, and $N_w\in\mathbb Z[q]$. Since $b^NP_w(s)=N_w-sD_w$, a collision between distinct words yields
\[
 s=\frac{N_w-N_{w'}}{D_w-D_{w'}}\in\mathbb Q(q).
\]
Thus it suffices to bound exact multiplicities for
$s\in\mathbb Q(q)$.
Set $u_n=S_n-s$.
If $v(u_n)\ne pn/r$ for some $1\le n\le N$,
let $n_0$ be the first such index.
If $n_0<N$, the two terms in
$u_{n_0+1}=u_{n_0}+\sigma_{n_0+1}q^{n_0}$
have different valuations, and all subsequent increments
have strictly larger valuation than $pn_0/r$.
Thus, also allowing the empty range when $n_0=N$, we have
\[
 v(u_n)=c_*:=\min\left\{v(u_{n_0}),\frac{pn_0}{r}\right\}\le \frac{pn_0}{r}
\]
for every $n_0<n\le N$. For the selected binary coefficients,
\[
 v((S_n-s)b^{-n}2^t)=
 \begin{cases}
 t-kr^{-1} n,&n<n_0,\\
 c_*-hn+t,&n>n_0.
 \end{cases}
\]
For $n=i+lr$, the first expression is $(t-kr^{-1}i)-kl$. By the choice of \(E\), the values \(t-kr^{-1} n\) with \(n<n_0\)
are distinct. After $n_0$, the values are distinct because increasing $n$ by $1$ decreases $c_*-hn$ by $h$, while $0\le t\le h-2$. Moreover, every value after $n_0$ is at most $-kr^{-1} n_0-2$, whereas every value before $n_0$ is greater than $-kr^{-1} n_0$.

Fix the selected bits in digit $n_0$. In the difference of two sums with these bits fixed, all remaining nonzero binary terms have distinct valuations. Their coefficients belong to $\{-1,1\}$, so the unique term of least valuation cannot cancel. Thus the remaining bits are uniquely determined by the value of $P_w(s)$, and, for every $z\in\mathbb R$,
\[
 \#\{w:P_w(s)=z\}\le2^{\#E_{n_0}}\le2^{h-1}=M.
\]
If no such index exists, the selected coefficients have the distinct valuations $t-kr^{-1} n$, so two distinct words give different values of $P_w(s)$. This proves the exact multiplicity bound for every real $s$.

For the interval bound, note that $|\iota(q)|=q$ for every embedding $\iota:\mathbb Q(q)\to\mathbb C$. Consequently,
\[
 |\iota(N_w)|
 \le(b-1)(q-1)^{-1} b^N\sum_{n=1}^N\left(\frac{q}{b}\right)^n\le Cb^N,
\]
with a constant $C$ independent of $N,w$, since $q/b=a<1$. No \(M+1\) of the points \((D_w,N_w)\) are collinear. Indeed,
their first coordinates are distinct, and a nonvertical line
through \(M+1\) of them would have a slope \(s\) for which
\(P_w(s)\) takes the same value at \(M+1\) distinct words.

Suppose that \(M+1\) projected values lie in an interval of length
\(\delta\). Among the corresponding points \((D_w,N_w)\), choose a
noncollinear triple \(w_1,w_2,w_3\), which exists because no
\(M+1\) of the points are collinear, and put
\[
 H=\det\begin{pmatrix}
 1&D_{w_1}&N_{w_1}\\
 1&D_{w_2}&N_{w_2}\\
 1&D_{w_3}&N_{w_3}
 \end{pmatrix}\ne0.
\]
This is an algebraic integer in $\mathbb Q(q)$, and the preceding bounds give $|\iota(H)|\le C_1b^{2N}$ for every embedding. In the real embedding, subtract $s$ times the second column from the third and then subtract the first row from the other two. With $N_w-sD_w=b^NP_w(s)$, 
\[
 \begin{aligned}
 H=b^N\bigl[&(D_{w_2}-D_{w_1})(P_{w_3}(s)-P_{w_1}(s))
 -(D_{w_3}-D_{w_1})(P_{w_2}(s)-P_{w_1}(s))\bigr].
 \end{aligned}
\]
The differences of the projected values have modulus at most $\delta$, so $|H|\le C_2b^{2N}\delta$. Since the norm of $H$ is a nonzero integer, we obtain
\[
 1\le\left|\operatorname{Norm}_{\mathbb Q(q)/\mathbb Q}(H)\right|
 \le C_2C_1^{r-1}b^{2rN}\delta.
\]
Choosing $c<(C_2C_1^{r-1})^{-1}$ gives a contradiction for $\delta=cb^{-2rN}$.
\end{proof}

\begin{proof}[Proof of Theorem~\ref{thm:base-four-T}]
To apply Proposition~\ref{prop:uniform-convolution} to $\eta_{s,\sigma}$, list $E$ as $(i_j,t_j)$, $0\le j<k$, in increasing order of $i_j$ and then of $t_j$. On the compact space
\[
 X=[-(q-1)^{-1},(q-1)^{-1}]\times\{-1,1\}^{\mathbb N}\times\{0,\ldots,k-1\},
\]
define
\[
 F(s,\sigma,j)=
 \begin{cases}
 (s,\sigma,j+1),&j<k-1,\\
 ((s-S_r)q^{-r},\operatorname{shift}^r\sigma,0),&j=k-1,
 \end{cases}
\]
where $\operatorname{shift}\sigma=(\sigma_{n+1})_{n\ge1}$ and
\(S_r=\sum_{i=1}^r\sigma_iq^{i-1}\). Define
\[
 \Delta(s,\sigma,j)=\frac12\left(\delta_0+
 \delta_{2^j(S_{i_j}-s)b^{-i_j}2^{t_j}}\right).
\]
The slope update preserves $[-(q-1)^{-1},(q-1)^{-1}]$ because $|S_r|\le (q-1)^{-1}(q^r-1)$. The map $F$ is continuous, and $\Delta$ is weakly continuous with uniformly bounded support. At the end of \(\ell\ge0\) complete blocks, the state starting from
\((s,\sigma,0)\) is \((s_\ell,\sigma^{(\ell)},0)\), where
\(s_\ell=(s-S_{\ell r})q^{-\ell r}\) and
\(\sigma^{(\ell)}=\operatorname{shift}^{\ell r}\sigma\). Since $S_{\ell r+i}=S_{\ell r}+q^{\ell r}S_i(\sigma^{(\ell)})$ for $1\le i\le r$ and $2^{-k}=a^r=q^r/b^r$, the coefficient at position \(\ell k+j\) in
\eqref{eq:conv-model} equals
\[
 2^{-\ell k-j}\,2^j
 (S_{i_j}(\sigma^{(\ell)})-s_\ell)b^{-i_j}2^{t_j}
 =(S_{\ell r+i_j}-s)b^{-\ell r-i_j}2^{t_j}.
\]
Thus \eqref{eq:conditional-law} gives $\mu_{(s,\sigma,0)}=\eta_{s,\sigma}$.

We check \eqref{eq:conv-separation} for every initial state $(s,\sigma,j)\in X$. Number the selected bits \(0,1,2,\ldots\), block by block, in the
order fixed above. Fix $0\le j<k$ and $n\ge1$, and put $R=\lceil(n+j)/k\rceil$ and $N=rR$. Then $R\le n$ and $N\le rn$. Let \(\mathscr W_{j,n}\) be the set of length-\(N\) words for which
the selected bits with serial indices \(j,\ldots,j+n-1\) are
allowed to vary, while all other selected bits are set to \(0\). Since \(F^j(s,\sigma,0)=(s,\sigma,j)\), the first \(n\) coefficients
generated from the initial state \((s,\sigma,j)\) equal \(2^j\)
times the coefficients at serial indices \(j,\ldots,j+n-1\)
generated from \((s,\sigma,0)\). Therefore,
\[
 \mu_{(s,\sigma,j),n}
 =2^{-n}\sum_{w\in\mathscr W_{j,n}}\delta_{2^jP_w(s)}.
\]
Lemma~\ref{lem:conditional-separation} gives $\mu_{(s,\sigma,j),n}(I)\le 2^{-n}M$ whenever $|I|\le2^jcb^{-2rN}$.

Choose a fixed $A>0$ such that $Az+1/4\in[1/6,1/3]$ for every $x\in X$ and every $z\in\operatorname{supp}\Delta(x)$. The corresponding infinite and finite convolutions are
 $S_A\mu_x*\delta_{1/2}$ and
 $S_A\mu_{x,n}*\delta_{(1-2^{-n})/2}$.
Choose an integer \(L\ge1\) such that
\[
2^{-L}\le\min\{1,Ac\,b^{-4r^2}\}\,b^{-2r^2}.
\]
Thus for every \(n\ge1\),
$
2^{-Ln}\le Ac\,b^{-4r^2}b^{-2r^2n}
$.
An interval of length \(2^{-Ln}\) for the transformed finite
convolution pulls back, in the \(P_w(s)\) coordinates, to an interval
of length
\[
A^{-1}2^{-j}2^{-Ln}
\le c\,b^{-4r^2}b^{-2r^2n},
\]
where we used \(2^{-j}\le1\). Since \(j<k\) and \(k\ge1\),
\(N=r\lceil(n+j)/k\rceil\le rn+2r\), yielding
\(b^{-2rN}\ge b^{-4r^2}b^{-2r^2n}\). Therefore,
\[
A^{-1}2^{-j}2^{-Ln}\le c\,b^{-2rN}.
\]
Thus \eqref{eq:conv-separation} holds for every initial state
\((s,\sigma,j)\in X\) with this \(L\) and \(M\). Proposition~\ref{prop:uniform-convolution}, followed by the inverse affine change, gives, for every $\varepsilon>0$, every $s\in[-(q-1)^{-1},(q-1)^{-1}]$, every sign sequence $\sigma$ and every interval $I$ with $0<|I|\le1$,
\begin{equation}\label{eq:conditional-Frostman}
 \eta_{s,\sigma}(I)\le C_\varepsilon|I|^{1-\varepsilon}.
\end{equation}
Here the constant $C_\varepsilon$ is independent of $s,\sigma$ because
$\eta_{s,\sigma}=\mu_{(s,\sigma,0)}$ and Proposition~\ref{prop:uniform-convolution}
is uniform over the compact space $X$.

To recover the occupation measures of $T(u)-su$, let
\[
 \Omega_c=\{0,\ldots,2B-1\}^{\mathbb N}
 \times\{0,1\}^{\{(n,t):n\ge1,\ 0\le t\le h-2,\ t\notin E_n\}},
\]
with the product probability measure \(\beta\) uniform on each
coordinate. For \(c\in\Omega_c\), let \((e_n)\) be its first coordinate
sequence and \((c_{n,t})\) the remaining coordinates. Set
\[
 c_n=2^{h-1}e_n+\sum_{\substack{0\le t\le h-2\\t\notin E_n}}2^tc_{n,t}\quad\text{and}\quad j_n=c_n+d_n.
\]
Since the coordinates indexed by \(E_n\) and its complement are
disjoint, the sum defining \(c_n+d_n\) has no carries. Under $\beta\otimes\gamma$, the digits $j_n$ are therefore independent and uniform on $\{0,\ldots,b-1\}$. Both \(c_n\) and \(j_n\) are less than \(b/2\) if and only if
\(e_n<B\). Thus the sign
\[
\sigma_n=
\begin{cases}
1,&e_n<B,\\
-1,&e_n\ge B,
\end{cases}
\]
depends only on \(c\). With $v(c_n)=\min\{c_n,b-c_n\}$, we have
\[
 \min\{j_n,b-j_n\}=v(c_n)+\sigma_nd_n.
\]
Put \(U=\sum_{n\ge1}j_nb^{-n}\) on
\((\Omega_c\times\Omega_E,\beta\otimes\gamma)\). Consequently,
$U_*(\beta\otimes\gamma)=\mathscr L^1|_{[0,1]}$.

For $0\le j<b$, define \(\sigma(j)\) by
$$\sigma(j)=\begin{cases}
    1,& j<b/2,\\
    -1,& j\ge b/2.
\end{cases}$$
For $u\in[0,1]$, the branch identity is
\[
 T((j+u)b^{-1})=(\min\{j,b-j\}+\sigma(j)u)b^{-1}+aT(u).
\]
For $n\ge0$, write $U_n=\sum_{m=n+1}^{\infty}j_mb^{n-m}$. Then $U_0=U$ and $U_{n-1}=(j_n+U_n)b^{-1}$. For every $N\ge1$ and $1\le i\le N$, we have $U_i=\sum_{n=i+1}^Nj_nb^{i-n}+b^{i-N}U_N$. Thus the linear terms in the iteration satisfy
\[
 \sum_{i=1}^N\sigma_iq^{i-1}b^{-i}U_i
 =\sum_{n=1}^NS_{n-1}j_nb^{-n}+S_Nb^{-N}U_N.
\]
Iterating the branch identity and applying this equality gives
\[
 T(U)=\sum_{n=1}^N
 \bigl(q^{n-1}\min\{j_n,b-j_n\}+S_{n-1}j_n\bigr)b^{-n}
 +S_Nb^{-N}U_N+a^NT(U_N).
\]
Since \(|S_N|\le(q-1)^{-1}(q^N-1)\) and \(0\le U_N\le1\),
\[
|S_Nb^{-N}U_N+a^NT(U_N)|
\le\bigl((q-1)^{-1}+\|T\|_\infty\bigr)a^N.
\]
Substituting \(j_n=c_n+d_n\) and subtracting \(sU\), we see that the
coefficient of \(d_n\) is
\((q^{n-1}\sigma_n+S_{n-1}-s)b^{-n}=(S_n-s)b^{-n}\). Put
\[
H(c,s)=\sum_{n\ge1}
\bigl(q^{n-1}v(c_n)+(S_{n-1}-s)c_n\bigr)b^{-n}.
\]
The series defining \(H(c,s)\) and
\(\sum_{n\ge1}(S_n-s)b^{-n}d_n\) converge absolutely since
\(|S_n|\le(q-1)^{-1}(q^n-1)\) and \(q/b=a<1\). Letting
\(N\to\infty\) yields
\[
T(U)-sU=H(c,s)+\sum_{n\ge1}(S_n-s)b^{-n}d_n.
\]
For fixed \(c\), \eqref{eq:conditional-law} gives
\[
\eta_{s,\sigma(c)}
=\bigl(\omega\mapsto T(U(c,\omega))-sU(c,\omega)-H(c,s)\bigr)_*\gamma.
\]
Therefore, for every Borel set \(I\subset\mathbb R\),
\[
((T-s\,\mathrm{id})_*(\mathscr L^1|_{[0,1]}))(I)
=\int_{\Omega_c}\eta_{s,\sigma(c)}(I-H(c,s))\,d\beta(c),
\]
where \(\mathrm{id}\) denotes the identity map on \([0,1]\). By applying \eqref{eq:conditional-Frostman} to the translated interval
in the integral, we obtain, for \(0<\rho\le1/2\),
\[
\sup_{\substack{|s|\le(q-1)^{-1}\\ y\in\mathbb R}}
\mathscr L^1\{u\in[0,1]:|T(u)-su-y|\le\rho\}
\le C_\varepsilon(2\rho)^{1-\varepsilon}.
\]

For $l\ge1$ and $0\le j<b^l$, the interval $[jb^{-l},(j+1)b^{-l}]$ lies in a linear branch of the tent function since $b$ is even. Thus the $l$th summand of \eqref{eq:infinite-state} is $\epsilon_lq^{-l}u$ for some $\epsilon_l\in\{-1,1\}$. Consequently, every $g_\omega$ has the form $g_\omega(u)=tu$ with $|t|\le\sum_{l=1}^{\infty}q^{-l}=(q-1)^{-1}$. Taking $s=-t$ in the preceding estimate gives $Q(\rho)\le C_\varepsilon(2\rho)^{1-\varepsilon}$ for the concentration function $Q$ of Section~\ref{sec:concentration}. Since $\log\rho<0$, it follows from Theorem~\ref{thm:concentration} that, with $\alpha=-\log_ba$,
\[
 \dimA\Gamma_T
 =2-\alpha\lim_{\rho\to0}\frac{\log Q(\rho)}{\log\rho}
 \le2-\alpha+\alpha\varepsilon.
\]
Letting \(\varepsilon\downarrow0\) gives \(\dimA\Gamma_T\le2-\alpha\).
Lemma~\ref{lem:local-box} and~\eqref{eq:comparison} give the
reverse inequality. Thus \(A=D=2-\alpha\), and both branches of
the formula in Theorem~\ref{thm:original} reduce to \(D\). It follows that
$\dimqA\Gamma_T=2-\alpha$ and
$\dim_{\mathrm A}^{\theta}\Gamma_T
=\overline{\dim}_{\mathrm A}^{\theta}\Gamma_T=2-\alpha$
for every \(0<\theta<1\).
\end{proof}

\begin{corollary}\label{cor:residual-T}
Fix \(b=2^hB\) with \(B\) odd and \(h\ge2\). The set of $a\in[2^{1-h},1)$ for which
\[
 \dimA\Gamma_{T_{a,b}}=2+\log_ba
\]
is a dense $G_\delta$ subset of $[2^{1-h},1)$. At each of these parameters, the quasi-Assouad dimension and both spectra have the same value.
\end{corollary}
\begin{proof}
We first show that $A(a)=\dimA\Gamma_{T_{a,b}}$ is upper semicontinuous on $(b^{-1},1)$. For \(a\in(b^{-1},1)\) and \(\omega\in\Omega\), let
\(g_{a,\omega}\) be the function \(g_\omega\) defined in
Section~\ref{sec:states} with parameter \(a\), and write
\(h_{a,\omega}=T_{a,b}+g_{a,\omega}\). On a compact parameter interval \(J\subset(b^{-1},1)\), the series
defining \(T_{a,b}\) and \(g_{a,\omega}\) converge uniformly since
\(\sup J<1\) and \(b\inf J>1\). Each term is continuous in $a$ and depends on only finitely many digits of $\omega$. Hence, $(a,\omega)\mapsto h_{a,\omega}$ is continuous into $C([0,1])$ with its uniform norm.

Write $Z_n(C,a)$ for the count in~\eqref{eq:Z-definition} at
amplitude $a$. Fix $n\ge1$, $C>0$ and a positive integer $m$.
Suppose that $a_i\to a$ and $Z_n(C,a_i)\ge m$. For each $i$,
choose $\omega_i$, $y_i$ and $m$ distinct intervals counted
at this pair. Since $\mathscr D_n$ is finite, we may pass to a
subsequence on which the chosen intervals form a fixed family
$\mathscr I\subset\mathscr D_n$ of size $m$. The bound
$|y_i|\le\|h_{a_i,\omega_i}\|_\infty+Ca_i^n$ is uniform in $i$.
By compactness of $\Omega$, we may pass to a further
subsequence on which $\omega_i\to\omega$ and $y_i\to y$.
For every $I\in\mathscr I$, choose $u_{i,I}\in I$ with
\[
 |h_{a_i,\omega_i}(u_{i,I})-y_i|\le Ca_i^n.
\]
Passing to a further subsequence, we have $u_{i,I}\to u_I\in I$ for every $I\in\mathscr I$. Uniform convergence of $h_{a_i,\omega_i}$ to $h_{a,\omega}$ gives
\[
 |h_{a,\omega}(u_I)-y|
 =\lim_{i\to\infty}|h_{a_i,\omega_i}(u_{i,I})-y_i|\le Ca^n.
\]
Thus \(Z_n(C,a)\ge m\). This proves upper semicontinuity of
\(Z_n(C,\cdot)\). Since
\[
A(a)=1+\inf_{n\ge1}\frac{\log Z_n(C,a)}{n\log b},
\]
and the pointwise infimum of upper semicontinuous functions is
upper semicontinuous, \(A\) is upper semicontinuous on \((b^{-1},1)\).

Put $D(a)=2+\log_ba$ and $J_b=[2^{1-h},1)$. The function $A-D$ is nonnegative and upper semicontinuous. If $a\in J_b$ and $\log_2a$ is rational, write $h+\log_2a=p/r$ with \(\gcd(p,r)=1\). Then $r\le p<hr$ and $a=2^{p/r-h}$, so Theorem~\ref{thm:base-four-T} gives $A(a)=D(a)$. These values of \(a\) are dense in \(J_b\) since
\(\mathbb Q\cap[1-h,0)\) is dense in \([1-h,0)\) and
\(a\mapsto\log_2a\) is a homeomorphism onto \([1-h,0)\). Consequently, for every $j\ge1$, the set
\[
 U_j=\left\{a\in J_b:A(a)-D(a)<\frac{1}{j}\right\}
\]
is relatively open and dense. Since $J_b$ is a Baire space,
\[
 \{a\in J_b:A(a)=D(a)\}=\bigcap_{j=1}^{\infty}U_j
\]
is a dense $G_\delta$ subset of $J_b$. At each \(a\) with \(A(a)=D(a)\), Theorem~\ref{thm:original} gives
\(\dimqA\Gamma_{T_{a,b}}=D(a)\) and
\(\dim_{\mathrm A}^{\theta}\Gamma_{T_{a,b}}
=\overline{\dim}_{\mathrm A}^{\theta}\Gamma_{T_{a,b}}=D(a)\)
for every \(0<\theta<1\).
\end{proof}

\section{Takagi graphs with unequal Assouad and box dimensions}\label{sec:periodic-slices}

By Theorem~\ref{thm:slices}, proving $\dimA\Gamma_T>D$ amounts to
finding a line slice of Hausdorff dimension greater than $D-1$.
For the parameters in Theorem~\ref{thm:resonant-T}, we construct
a self-similar subset of such a slice and compute the dimension
of its horizontal projection using the open set condition~\cite{Falconer}.

Let $b\ge2$ be even, $b^{-1}<a<1$, and $T=T_{a,b}$.
The branch maps of the full graph are given by
\[
 G_j(u,v)=\left(\frac{j+u}{b},\frac{d_j+\sigma_j u}{b}+av\right),
\]
where $d_j=\min(j,b-j)$ and
$$\sigma_j=\begin{cases}
    1,&\quad 0\le j<b/2,\\
    -1,&\quad b/2\le j<b.
\end{cases}$$
These maps satisfy
$G_j(u,T(u))=((j+u)b^{-1},T((j+u)b^{-1}))$.
Set $q=ab$ and $S=-1+q+q^2$. For a three-digit word $w=(j_1,j_2,j_3)$ with signs $(-1,1,1)$, write $G_w=G_{j_1}\circ G_{j_2}\circ G_{j_3}$. Its linear part is
\[
 \begin{pmatrix}b^{-3}&0\\ b^{-3}S&a^3\end{pmatrix}.
\]
Define $t=-S/(q^3-1)$ and $L_t(x,y)=y-tx$. Since $b^{-3}(S-t)=-a^3t$, there is a constant $c_w$ such that
\begin{equation}\label{eq:periodic-projection}
 L_t(G_w(u,v))=a^3L_t(u,v)+c_w.
\end{equation}
For these words, $d_{j_1}=b-j_1$, $d_{j_2}=j_2$ and $d_{j_3}=j_3$. Evaluating $L_t$ at the translation part gives
\[
 c_w=L_t(G_w(0,0))
 =1-\frac{(1+t)j_1}{b}
   +\frac{(q-1-t)j_2}{b^2}
   +\frac{(S-t)j_3}{b^3}.
\]
For $w=(b-1-h_1,h_2,h_3)$ with $0\le h_i<b/2$, put $c_0=(1-t(b-1))/b$. By substituting these three digits, we have
\begin{equation}\label{eq:block-offset}
 c_w=c_0+\frac{(1+t)h_1}{b}
       +\frac{(q-1-t)h_2}{b^2}
       +\frac{(S-t)h_3}{b^3}.
\end{equation}

If several words have the same offset $c_0$, their maps act
on the coordinate $L_t$ by the same contraction
$u\mapsto a^3u+c_0$. Its fixed point $c_0/(1-a^3)$ determines
the line containing the resulting self-similar subset of the graph.

\begin{lemma}\label{lem:periodic-slice}
Suppose that $N\ge2$ distinct words of this sign pattern have the same constant $c_w=c_0$ in \eqref{eq:periodic-projection}, and that their horizontal cylinder intervals are disjoint. Then
\[
 \dimA\Gamma_T\ge1+\frac{\log N}{3\log b}.
\]
\end{lemma}
\begin{proof}
For a selected word \(w=(j_1,j_2,j_3)\), the associated horizontal
map is
\[
x\longmapsto\frac{j_1b^2+j_2b+j_3+x}{b^3},
\]
which has contraction ratio \(b^{-3}\). Let \(\mathscr Q\) be the attractor
of these \(N\) maps. The disjoint cylinder intervals give the open set condition, so $\dimH \mathscr Q=\log N/(3\log b)$. Fix $x\in \mathscr Q$ and choose a coding $w_1w_2\cdots$ by the selected words. Define
\[
 (x_n,T(x_n))=G_{w_1}\cdots G_{w_n}(0,T(0)).
\]
The branch maps preserve the graph, and $|x_n-x|\le b^{-3n}$. Since $T(0)=0$, iterating \eqref{eq:periodic-projection} yields
\[
 T(x_n)-tx_n=c_0\sum_{j=0}^{n-1}a^{3j}
 =\frac{c_0(1-a^{3n})}{1-a^3}.
\]
Letting $n\to\infty$ and using continuity of $T$, we obtain $T(x)-tx=c_0/(1-a^3)$. Consequently,
\[
 \{(x,T(x)):x\in \mathscr Q\}\subset\Gamma_T\cap\ell,
\]
where $\ell=\{(x,y):y=tx+c_0/(1-a^3)\}$.
Since horizontal projection is bi-Lipschitz on \(\ell\), one has
\(\dimH(\Gamma_T\cap\ell)\ge\dimH \mathscr Q\). Then by
Theorem~\ref{thm:slices},
\[
\dimA\Gamma_T
=1+\max_{\ell'}\dimH(\Gamma_T\cap\ell')
\ge1+\dimH(\Gamma_T\cap\ell)
\ge1+\dimH \mathscr Q
=1+\frac{\log N}{3\log b}.
\]
\end{proof}

\begin{proof}[Proof of Theorem~\ref{thm:resonant-T}]
Put $\phi_0=(1+\sqrt5)/2$ and $P_b(q)=q^3+(b-1)q^2-(b-1)q-b$. For $1<q<\phi_0$, define
\[
 R(q)=\frac{1-q+q^2}{1+q-q^2}.
\]
Since $R(q)>0$ and $R'(q)=2(2q-1)/(1+q-q^2)^2>0$, the function $qR(q)$ increases continuously from $1$ to infinity. Therefore, the identity
\[
 P_b(q)=(1+q-q^2)(qR(q)-b)
\]
shows that $P_b$ has a unique root $q_b$ in this interval.

Take $q=q_b$ and $a=q/b\in(b^{-1},1)$. For $r=0,\ldots,b/2-1$, let
\[
 w_r=(b-1-r,r,0).
\]
These words have signs $(-1,1,1)$. Since $t=(1-q-q^2)/(q^3-1)$, \eqref{eq:block-offset} gives
\[
 c_{w_r}-c_0
 =\frac{r}{b^2}\bigl(b(1+t)+q-1-t\bigr)
 =\frac{rqP_b(q)}{b^2(q^3-1)}=0.
\]
Their horizontal cylinder intervals are $[k_rb^{-3},(k_r+1)b^{-3}]$, where $k_r=(b-1-r)b^2+rb$. For $0\le r<b/2-1$, we have $k_r-k_{r+1}=b(b-1)>1$, so these intervals are disjoint. Lemma~\ref{lem:periodic-slice} now gives
\[
 \dimA\Gamma_T\ge1+\frac{\log(b/2)}{3\log b}.
\]

It remains to show $q_b^3<b/2$. For $b=6$, we have $P_6(7/5)=-57/125<0$ and $P_6(36/25)=2406/15625>0$.
Hence, $7/5<q_6<36/25$ and $q_6^3<(36/25)^3<3$. For $b=8$, we have $P_8(3/2)=5/8>0$, so $q_8^3<27/8<4$. For even $b\ge10$,
$q_b^3<\phi_0^3=2+\sqrt5<5\le b/2$.
Since $D=1+\log q_b/\log b$, the strict comparison follows. The assertions about quasi-Assouad dimension and Assouad spectra are direct consequences of Theorem~\ref{thm:original}.
\end{proof}

\begin{figure}[tbp]
\centering
\IfFileExists{figures/three-word-slice.pdf}{\includegraphics[width=\linewidth]{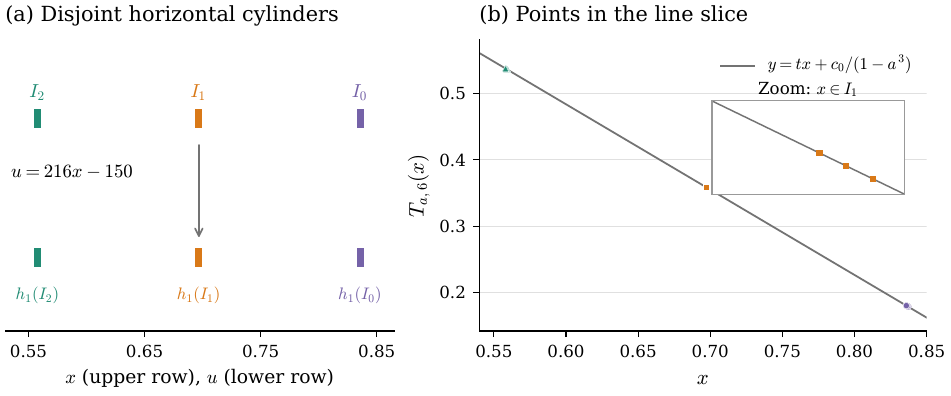}}{\fbox{\small Figure file unavailable in this review copy.}}
\caption{The slice construction for $b=6$ and $a=q_6/6$ in Theorem~\ref{thm:resonant-T}. The selected words are $w_0=(5,0,0)$, $w_1=(4,1,0)$ and $w_2=(3,2,0)$, with horizontal maps $h_r(x)=(k_r+x)/216$ and $(k_0,k_1,k_2)=(180,150,120)$. In (a), the upper row shows $I_r=h_r([0,1])$ and the lower row shows $h_1(I_r)$ in the coordinate $u=216x-150$. Panel (b) shows finitely many points of the self-similar subset of $\Gamma_T\cap\ell$, where $\ell$ is given by $y=tx+c_0/(1-a^3)$. Their horizontal coordinates are the depth-four images of the fixed point $36/43$ of $h_0$. Colours identify the first selected word, and the inset enlarges $I_1$.}
\label{fig:three-word-slice}
\end{figure}

For $b=6$, Figure~\ref{fig:three-word-slice} shows the three horizontal cylinders and a finite selection of points in the resulting line slice.

\begin{example}\label{ex:rational-resonance}
For every integer $s\ge1$, take $b=42s$ and $a=(28s)^{-1}$, so $q=3/2$ and $t=-22/19$. For $r=0,\ldots,5$, let
\[
 w_r=(b-1-r,4sr,0).
\]
These words have signs $(-1,1,1)$ since $20s\le b/2-1$ and $b-6\ge b/2$. Then
\[
 1+t=-\frac{3}{19},\quad q-1-t=\frac{63}{38}\quad\text{and}\quad
 b(1+t)+4s(q-1-t)=0.
\]
Substituting $h_1=r$, $h_2=4sr$ and $h_3=0$ in \eqref{eq:block-offset} yields
\[
 c_{w_r}-c_0=\frac r{b^2}(b(1+t)+4s(q-1-t))=0.
\]
The horizontal cylinder interval of $w_r$ is $[k_rb^{-3},(k_r+1)b^{-3}]$, where $k_r=(b-1-r)b^2+4bsr$. Since $k_r-k_{r+1}=b(b-4s)>1$ for $0\le r<5$, these intervals are disjoint. Therefore, Lemma~\ref{lem:periodic-slice} gives
\[
 \dimA\Gamma_T\ge1+\frac{\log6}{3\log(42s)}
 >1+\frac{\log(3/2)}{\log(42s)}=D.
\]
The value $q=3/2$ does not satisfy the polynomial hypothesis of \cite[Theorem~1.1]{Yu}. Since a Littlewood polynomial has leading and constant coefficients in $\{-1,1\}$, the rational root theorem shows that its only possible rational roots are $\pm1$.
\end{example}

\begin{example}\label{ex:golden}
Let $q=(1+\sqrt5)/2$, $b=8$ and $a=q/8$. Since $q^2-q-1=0$, \cite[Theorem~1.1]{Yu} gives $A=\dimA\Gamma_T\ge4/3$. Since $q^3=2+\sqrt5<8$, we have
\[
 D=1+\log_8q<\frac43\le A.
\]
By Theorem~\ref{thm:original}, $\dimqA\Gamma_T=A$ and both spectra are strictly greater than $D$ for every $0<\theta<1$. More explicitly, if $0<\theta<\alpha=1-\log_8q$, then
\[
 \dim_{\mathrm A}^{\theta}\Gamma_T
 \ge D+\frac{\theta(1-\alpha)}{\alpha(1-\theta)}\left(\frac43-D\right)>D,
\]
and the ordinary spectrum equals $A\ge4/3>D$ for $\alpha\le\theta<1$. Since $1/(2-\alpha)\ge\alpha$, the spectrum parameter $\theta=1/(2-\alpha)$ in \cite[Remark~1.2]{Yu} lies in this plateau.
\end{example}

\section{A positive gap below dimension 2}\label{sec:gap}

We now return to the setting of Theorem~\ref{thm:general}.
Proposition~\ref{prop:gap} follows directly from that theorem
and the bound $A\le2-\theta_\varphi$ of
Chrontsios-Garitsis~\cite[Theorem~4.2]{CG}.
Indeed, take $\delta=\min\{\theta_\varphi,\alpha/2\}$,
with $\theta_\varphi$ as in~\cite[(3.3)]{CG}, and substitute
$A\le2-\delta$ into~\eqref{eq:spectrum-main}.
We give a complementary proof using covering estimates.

\begin{proposition}\label{prop:gap}
Under \eqref{eq:PD}, there is $\delta\in(0,\alpha/2]$ such that $A=\dimA\Gamma_f\le2-\delta$. Consequently, for $0<\theta<\alpha$,
\[
 \dim_{\mathrm A}^{\theta}\Gamma_f
 =\overline{\dim}_{\mathrm A}^{\theta}\Gamma_f
 \le\frac{D-\theta(1+\delta(\alpha^{-1}-1))}{1-\theta}.
\]
\end{proposition}
\begin{proof}
In the proof, \(C\) denotes a constant depending only on
\(a,b,\varphi,\delta\), which may increase from line to line. For $n\ge0$, let $\mathscr D_n=\{[kb^{-n},(k+1)b^{-n}]:k\in\mathbb Z\}$ be the family of closed $b$-adic intervals of level $n$. For $B>0$, $y\in\mathbb R$ and $J\in\mathscr D_m$ with $\dist(y,f(J))\le Ba^m$, we have
\[
 \dist(y,P_m(J))\le\dist(y,f(J))+\|f-P_m\|_\infty
 \le\left(B+\frac{\|\varphi\|_\infty}{1-a}\right)a^m.
\]
Applying \cite[Lemma~3.2]{CG} with band parameter $B+\|\varphi\|_\infty/(1-a)$, we obtain constants
\(\delta_0(B)>0\) and \(C_B<\infty\), depending only on
\(B,a,b,\varphi\), such that
\begin{equation}\label{eq:gap-interval-count}
 \#\{I\in\mathscr D_n:I\subset Q,\ \exists J\in\mathscr D_m,
 J\subset I,\ \dist(y,f(J))\le Ba^m\}
 \le C_B b^{(1-\delta_0(B))(n-p)}
\end{equation}
for \(0\le p\le n\le m\), \(Q\in\mathscr D_p\), and
\(y\in\mathbb R\). Here one may take $\delta_0(B)=\theta_\varphi$.
The infimum distance to the image of a half-open interval under
the continuous function $P_m$ is unchanged on taking its closure.
The parent and child indices are unchanged as well.
In the proof below we apply \eqref{eq:gap-interval-count}
only with \(B=a^{-1}\). Replacing \(\delta_0(a^{-1})\) by
$\delta=\min\{\delta_0(a^{-1}),\alpha/2\}$
preserves \eqref{eq:gap-interval-count} after enlarging \(C_B\).

For $z=(x_0,y_0)\in\Gamma_f$ and $0<r<R<1$, choose $p,m,n\ge0$ with
\[
 b^{-p}\le R<b^{-p+1},\quad a^m\le R<a^{m-1}\quad\text{and}\quad
 b^{-n}\le r<b^{-n+1}.
\]
Then $m,n\ge p$. Since $a=b^{-\alpha}$, the choice of $m$ also gives $b^{-m}\le R^{1/\alpha}<b^{-m+1}$. Let $$\mathscr Q=\{Q\in\mathscr D_p:Q\cap[x_0-R,x_0+R]\ne\varnothing\}.$$ Observe that the interval
\([x_0-R,x_0+R]\) has length \(2R<2bb^{-p}\) and therefore meets
at most \(2b+1\) level-\(p\) intervals, so including endpoints gives
\(\#\mathscr Q\le2b+2\). Define
\[
 \mathscr J=\{J\in\mathscr D_m:J\subset Q\text{ for some }Q\in\mathscr Q,
 \ \dist(y_0,f(J))\le a^{-1}a^m\}.
\]
Every point \((x,f(x))\in\Gamma_f\cap B(z,R)\) has
\(x\in Q\) for some \(Q\in\mathscr Q\) and
\(|f(x)-y_0|\le R<a^{-1}a^m\).
Choose a level-$m$ descendant $J$ of this $Q$ that contains $x$,
using either available descendant if $x$ is a shared endpoint.
Then $\dist(y_0,f(J))\le a^{-1}a^m$, so $J\in\mathscr J$ and
\((x,f(x))\in J\times\mathbb R\). Applying \eqref{eq:gap-interval-count} with $n=m$ in each $Q\in\mathscr Q$ yields
\[
 \#\mathscr J\le\sum_{Q\in\mathscr Q}C_{a^{-1}}b^{(1-\delta)(m-p)}
 \le Cb^{(1-\delta)(m-p)}.
\]

If $n\ge m$, let $\mathscr I$ consist of all level-$n$ descendants of $\mathscr J$. Then $ \#\mathscr I\le b^{n-m}\#\mathscr J$ and
\[
 \Gamma_f\cap B(z,R)\subset\bigcup_{I\in\mathscr I}\operatorname{graph}(f|_{I\cap[0,1]}).
\]

For each $I\in\mathscr I$ with $I\cap[0,1]\ne\varnothing$,
the interval $I\cap[0,1]$ has length at most $b^{-n}\le r$.
The oscillation of $f$ on this interval is at most
$H b^{-n\alpha}\le Hr^\alpha$. Thus we can cover the graph
over this interval by at most $C(1+r^{\alpha-1})$ balls of radius $r$.
Since $0<r<1$, $r<b\,b^{-n}$ and $D=2-\alpha$,
\[
 1+r^{\alpha-1}\le 2r^{\alpha-1}
 =2r\,r^{-D}\le 2b\,b^{-n}r^{-D}.
\]
After increasing $C$, the number of balls is therefore at most
$C\,b^{-n}r^{-D}$. Consequently,
\begin{align*}
 N_r(\Gamma_f\cap B(z,R))
 &\le\sum_{I\in\mathscr I}C\,b^{-n}r^{-D}\\
 &\le C\,b^{-m+(1-\delta)(m-p)}r^{-D}\\
 &=C\,(b^{-m})^\delta(b^{-p})^{1-\delta}r^{-D}\\
 &\le CR^{\delta/\alpha+1-\delta}r^{-D}
 =C R^{1+\delta(1/\alpha-1)}r^{-D}.
\end{align*}
If $r\le R^{1/\alpha}$, then
 $R^{1+\delta(1/\alpha-1)}r^{-D}/(R/r)^{2-\delta}
 = (r/{R^{1/\alpha}})^{\alpha-\delta}\le1$.
If $r>R^{1/\alpha}$, then $r<b^{-n+1}\le b^{-m+1}\le bR^{1/\alpha}$, so the same quotient is at most $b^{\alpha-\delta}$. Consequently, $$N_r(\Gamma_f\cap B(z,R))\le C\left(\frac{R}{r}\right)^{2-\delta}$$ whenever $n\ge m$.

If $n<m$, let $\mathscr I$ consist of the level-$n$ ancestors of $\mathscr J$. With \eqref{eq:gap-interval-count}, $ \#\mathscr I\le Cb^{(1-\delta)(n-p)}$ and
\[
 \Gamma_f\cap B(z,R)\subset\bigcup_{I\in\mathscr I}
 (I\times[y_0-R,y_0+R]).
\]
Since \(r<b^{-n+1}\) and \(R\ge b^{-p}\), we have
$$N_r(\Gamma_f\cap B(z,R))\le Cb^{(1-\delta)(n-p)}\frac{R}{r}\le C\left(\frac{R}{r}\right)^{2-\delta}.$$

Together the two cases give $A\le2-\delta$. Since $0<\alpha<1$,
\[
 A-1+\alpha^{-1}(2-A)
 =1+(2-A)(\alpha^{-1}-1)\ge1+\delta(\alpha^{-1}-1).
\]
Therefore, combining Theorem~\ref{thm:general} and $D=2-\alpha$ gives
\begin{align*}
 \dim_{\mathrm A}^{\theta}\Gamma_f
 =\overline{\dim}_{\mathrm A}^{\theta}\Gamma_f
 =\frac{D-\theta(A-1+\alpha^{-1}(2-A))}{1-\theta}
 \le\frac{D-\theta(1+\delta(\alpha^{-1}-1))}{1-\theta}
\end{align*}
for $0<\theta<\alpha$.
\end{proof}

\section*{Acknowledgments}
We thank E.~K. Chrontsios-Garitsis for helpful discussions and
for his comments and suggestions on Proposition~\ref{prop:gap}.

\section*{Declarations}
\noindent\textbf{Funding.} 
This research was funded in part by the National Natural Science Foundation of China (Grant
No.~12071218), the Young Elite Scientists Sponsorship Program by CAST (Grant No.~156-O-110-
0000085-3), and the Analysis, Probability \& Fractals Laboratory (Grant No.~LR18ES17).

\smallskip
\noindent\textbf{Use of AI tools.} The authors used AI-assisted tools for language editing and typesetting. All mathematical content, proofs, and conclusions are the authors' own. The authors take full responsibility for the content of this paper.

\smallskip
\noindent\textbf{Conflict of interest.} The authors declare that they have no conflict of interest.

\smallskip

\noindent\textbf{Data availability.} No datasets were generated or analyzed during the current study.


\begin{thebibliography}{10}

\bibitem{ABK}
R.~Anttila, B.~B{\'a}r{\'a}ny, and A.~K{\"a}enm{\"a}ki, \emph{Slices of the
  {Takagi} function}, Ergodic Theory Dynam. Systems \textbf{44} (2024),
  2361--2398.

 \bibitem{AR}
R.~Anttila and A.~Rutar, \emph{Fibre stability for dominated self-affine sets},
  2024, Preprint, arXiv:2412.06579.

\bibitem{Assouad1983}
P.~Assouad, \emph{Plongements lipschitziens dans {$\mathbb{R}^n$}}, Bull. Soc.
  Math. France \textbf{111} (1983), 429--448.

\bibitem{BBR}
K.~Bara{\'n}ski, B.~B{\'a}r{\'a}ny, and J.~Romanowska, \emph{On the dimension
  of the graph of the classical {Weierstrass} function}, Adv. Math.
  \textbf{265} (2014), 32--59.

\bibitem{CG}
E.~K. Chrontsios-Garitsis, \emph{On the {Assouad} dimension of {Weierstrass}
  function graphs}, 2026, Preprint, arXiv:2608.11145v2.

\bibitem{CGT}
E.~K. Chrontsios-Garitsis and J.~T. Tyson, \emph{On the {Assouad} spectrum of
  {H\"older} and {Sobolev} graphs}, Math. Proc. Cambridge Philos. Soc.
  \textbf{180} (2026), 105--131.

\bibitem{Falconer}
K.~J. Falconer, \emph{Fractal geometry: Mathematical foundations and
  applications}, 3rd ed., John Wiley \& Sons, Chichester, 2014.

\bibitem{FF}
T.~Y. Feng and J.~M. Fraser, \emph{The {Assouad} spectrum and dimension of typical
  graphs}, 2026, Preprint, arXiv:2601.05439v1.

\bibitem{Fraser}
J.~M. Fraser, \emph{{Assouad} dimension and fractal geometry}, Cambridge Tracts
  in Mathematics, vol. 222, Cambridge University Press, 2020.

\bibitem{FHHTY}
J.~M. Fraser, K.~E. Hare, K.~G. Hare, S.~Troscheit, and H.~Yu, \emph{The
  {Assouad} spectrum and the {quasi-Assouad} dimension: a tale of two spectra},
  Ann. Acad. Sci. Fenn. Math. \textbf{44} (2019), 379--387.

\bibitem{FR}
J.~M. Fraser and A.~Rutar, \emph{{Assouad}-type dimensions of overlapping
  self-affine sets}, Ann. Fenn. Math. \textbf{49} (2024), 3--21.

\bibitem{FY}
J.~M. Fraser and H.~Yu, \emph{New dimension spectra: finer information on
  scaling and homogeneity}, Adv. Math. \textbf{329} (2018), 273--328.

\bibitem{Furstenberg}
H.~Furstenberg, \emph{Ergodic fractal measures and dimension conservation},
  Ergodic Theory Dynam. Systems \textbf{28} (2008), 405--422.

\bibitem{GH}
I.~Garc{\'i}a and K.~Hare, \emph{Properties of {quasi-Assouad} dimension}, Ann.
  Fenn. Math. \textbf{46} (2021), 279--293.

\bibitem{Jiang}
L.~Jiang, \emph{{Assouad} dimension of the graph for {Takagi} function}, 2025,
  Preprint, arXiv:2502.01140v2.

\bibitem{KMPY}
J.~L. Kaplan, J.~Mallet-Paret, and J.~A. Yorke, \emph{The {Lyapunov} dimension
  of a nowhere differentiable attracting torus}, Ergodic Theory Dynam. Systems
  \textbf{4} (1984), 261--281.

\bibitem{LSS}
G.~Leclerc, M.~Sabri, and T.~Sahlsten, \emph{Arbitrarily fast quantum
  dispersion in long-range crystals}, 2026, Preprint, arXiv:2608.27326v2.

\bibitem{LX}
F.~L{\"u} and L.-F. Xi, \emph{{Quasi-Assouad} dimension of fractals}, J.
  Fractal Geom. \textbf{3} (2016), 187--215.

\bibitem{RS}
H.~J. Ren and W.~X. Shen, \emph{A dichotomy for the {Weierstrass}-type functions},
  Invent. Math. \textbf{226} (2021), 1057--1100.

\bibitem{Shen}
W.~X. Shen, \emph{{Hausdorff} dimension of the graphs of the classical
  {Weierstrass} functions}, Math. Z. \textbf{289} (2018), 223--266.

\bibitem{Shmerkin2019}
P.~Shmerkin, \emph{On {Furstenberg}'s intersection conjecture, self-similar
  measures, and the {$L^q$} norms of convolutions}, Ann. Math.
  \textbf{189} (2019), 319--391.

\bibitem{YSLL2026}
B.~Y. Yu, B.~Selmi, J.~Liu, and Y.~S. Liang, \emph{The {Assouad} dimension of graphs:
  an affirmative answer to {Fraser's} question}, 2026, Preprint,
  arXiv:2610.37477v1.

\bibitem{Yu}
H.~Yu, \emph{Weak tangent and level sets of {Takagi} functions}, Monatsh. Math.
  \textbf{192} (2020), 249--264.
\end{thebibliography}
\end{document}